\documentclass[11pt]{amsart}
\usepackage[T1]{fontenc}
\usepackage{lmodern}
\usepackage[a4paper,margin=28mm,footskip=28pt]{geometry}
\usepackage{amsmath,amssymb,mathtools,booktabs,array}
\usepackage{xcolor}
\usepackage[colorlinks=true,linkcolor=blue!45!black,citecolor=blue!45!black,urlcolor=blue!45!black]{hyperref}
\usepackage{microtype}
\hypersetup{pdftitle={The Hitchin Fibration for Twisted Higgs Bundles over the Projective Line},pdfauthor={Steven Rayan},pdfsubject={Twisted Higgs bundles on the projective line}}
\newtheorem{theorem}{Theorem}[section]
\newtheorem{proposition}[theorem]{Proposition}
\newtheorem{corollary}[theorem]{Corollary}
\DeclareMathOperator{\Sym}{Sym}
\DeclareMathOperator{\Pic}{Pic}
\DeclareMathOperator{\End}{End}
\DeclareMathOperator{\Aut}{Aut}
\DeclareMathOperator{\Tot}{Tot}
\DeclareMathOperator{\tr}{tr}
\title[The Hitchin fibration over the projective line]{The Hitchin Fibration for Twisted Higgs Bundles over the Projective Line}
\author{Steven Rayan}
\address{Centre for Quantum Topology and Its Applications (quanTA) and the Department of Mathematics and Statistics, University of Saskatchewan, Saskatoon, Saskatchewan, Canada}
\email{rayan@math.usask.ca}
\date{December 8, 2026.}
\AddToHook{cmd/@settitle/before}{\global\topskip18pt\relax}
\begin{document}
\begin{abstract}
We describe the Hitchin fibration for $\mathcal O(t)$-twisted Higgs bundles on the complex projective line for all ranks, degrees, and $t\geq0$. For $t>0$, the Hitchin map is projective and flat, with connected Cohen--Macaulay fibres. In rank two and odd degree, we identify the relative Hilbert scheme of $t-1$ points on the spectral curves with the blow-up along a determinantal splitting locus in the moduli space. For $t=3$ the centre is a section, and the blow-up commutes with base change on the Hitchin base. In coprime degree, sections give a birational Grassmannian model in every rank.

For $t>0$ and coprime degree, we prove that the closures of the repelling strata of stable line-bundle chains exhaust the irreducible components of the nilpotent cone. We count them by their kernel degrees. In rank two we compute their multiplicities from the completed local rings. From Mozgovoy and O'Gorman's point count we derive the ordinary Poincar\'e polynomial and its independence of the coprime degree. We classify the smooth strictly polystable points for $t>0$ and determine the moduli space at zero twist.

Finally, we link the results and perspectives here to closely related problems in algebraic geometry, number theory, and physics. For $n=t+2\geq3$ punctures, we compare fixed-residue Hitchin maps with relative character varieties. In rank two we identify smooth hyperpolygon fibres with theta complements for suitable weights. The Hitchin coefficients are scalar modular forms, their fixed-residue variations are cusp forms, and Higgs forms are Dolbeault counterparts of vector-valued modular forms. For simple ramification away from the punctures, we compute period variations along the cusp-form directions by twisted topological recursion. At five punctures with weights $1/4$ and $3/4$, evaluation of weight-two Higgs forms detects the Abel blow-up centre on the smooth strongly parabolic locus.
\end{abstract}
\maketitle
\tableofcontents

\section{Introduction}

Let $X=\mathbb P^1_{\mathbb C}$ and $T=\mathcal O_X(t)$ for an integer $t\geq0$. A $T$-twisted Higgs bundle is a vector bundle $E$ together with a field $\Phi:E\to E\otimes T$. On the projective line one can write $E$ as a sum of line bundles and $\Phi$ as a polynomial matrix. Fixing its characteristic polynomial fixes a spectral curve $S$ finite over $X$. When $S$ is smooth and integral, conjugacy classes of polynomial matrices on a fixed bundle $E$ correspond to line bundles on $S$ whose direct images are isomorphic to $E$. To describe the whole Hitchin fibre one must allow the splitting type to vary. The behaviour at the boundary is especially visible when the characteristic polynomial degenerates to $y^r$.

Write $\mathcal M_t(r,d)$ for the coarse moduli space of semistable pairs of rank $r\geq1$ and degree $d\in\mathbb Z$. Stability is tested on proper nonzero $\Phi$-invariant subbundles. Although every bundle of rank greater than one on $X$ fails to be stable, a field can carry its highest-degree summand into another summand and make the pair stable. The closed points of $\mathcal M_t(r,d)$ are $S$-equivalence classes. When $r$ and $d$ are coprime, semistability implies stability. The characteristic coefficients define the Hitchin map
\[
 h:\mathcal M_t(r,d)\longrightarrow B_{r,t}:=\bigoplus_{j=1}^r H^0(X,T^j).
\]
Its scheme-theoretic fibre over the origin is the nilpotent cone, $\mathcal N=h^{-1}(0)$. We also consider the trace-free map, denoted by a superscript $0$. Our pairs carry neither a parabolic structure nor a determinant trivialization. The degree fixes the isomorphism class of $\det E$ on $X$. Section~\ref{sec:betti-character} introduces parabolic weights to compare fixed-residue restrictions of $h$ with punctured-sphere character varieties.

\subsection{Main results and their relation to earlier work}

For $t>0$, write $g=1-r+t\binom r2$ and $e=d+t\binom r2$. The spectral correspondence identifies the Hitchin fibre over a smooth integral curve $S_a$ of genus $g$ with $\Pic^e(S_a)$ \cite{BNR,Beauville}. Two questions arise when $S_a$ degenerates. Does the Abel map from effective divisors to line bundles extend over the entire Hitchin base? When $S_a$ is the $r$-fold zero section, which strata account for the components of the nilpotent cone, and with what multiplicities do they occur in rank two?

Our first main result identifies the Abel map over the entire rank-two Hitchin base as a blow-up (Theorem~\ref{thm:rank-two-global-blowup}). Normalize the odd degree to one and let $\mathcal S\to B_{2,t}$ be the spectral family. We prove that
\[
 \operatorname{Hilb}^{t-1}(\mathcal S/B_{2,t})\longrightarrow\mathcal M_t(2,1)
\]
blows up the locus $h^0(X,E(-1))\geq2$, with its scheme structure defined by maximal minors. The source is smooth and the morphism is semismall. Over the splitting $E=\mathcal O(-m)\oplus\mathcal O(m+1)$ its fibre is the $\mathbb P^m$ of lines of sections of $E(-1)$. The centre is empty for $t=1,2$ and smooth of codimension two for $t=3,4$. For $t\geq5$ it is singular precisely where $h^0(X,E(-1))\geq3$. At twist three the centre is the companion section, and the blow-up description persists after arbitrary base change on the Hitchin base (Theorem~\ref{thm:relative-sextic-blowup}). In particular, it describes the Hilbert square of every singular spectral sextic, including the double zero section.

On a smooth spectral curve the map recovers the classical degree-$g$ Abel blow-up \cite{MunozPorras}. Grandi relates Bradlow--Higgs triples to relative spectral Hilbert schemes \cite{Grandi}, and Li resolves a map to a relative Hilbert scheme by blowing up a space of triples on the trivial rank-two bundle \cite[Proposition~3.3.6]{LiPoincare}. For the relative Hilbert scheme of $t-1$ points, P\u{a}durariu and Toda use twists of the Abel map to construct \'etale charts near stable spectral sheaves, including on the double curve \cite[Lemmas~5.13--5.15]{PTQuasi}. Our theorem identifies the centre on the odd-degree Higgs moduli space itself and gives one blow-up over the full base.

In every rank the relative Hilbert scheme records a section up to scale. More precisely, for $n=e-rk\geq0$, it parametrizes pairs with a projective section of $E(-k)$ that generates the spectral module at the generic point of $X$ (Theorem~\ref{thm:cyclic-hilb}). This description holds in families, including over reducible and nonreduced spectra. In higher rank a stable pair can have sections but no cyclic vector, as a rank-three square-zero example shows.

There is a birational model in all coprime degrees even in the presence of such pairs (Theorem~\ref{thm:global-section-model}). For $t>0$, twist $E$ so that its Euler characteristic $q$ lies between $1$ and $r$. Over the balanced locus the normalized bundle has a $q$-dimensional space of global sections. We prove that the closure of the resulting section of the relative Grassmannian is the blow-up along a Fitting ideal. When $d\equiv1\pmod r$, this closure is the whole incidence scheme of pairs with a line of sections. The map is then semismall and restricts to the degree-$g$ Abel map on each smooth integral spectral curve. For $q>1$, the full incidence scheme can have excess components, as we show in rank five. In rank three at twist one, we recover the universal plane cubic over the open set of cubics avoiding a fixed point \cite[Corollary~6.4]{FreiermuthTrautmann}.

Our second main contribution concerns the components of the nilpotent cone in coprime degree. The author's earlier Morse calculation identifies the line-bundle chains contributing to the top Betti number \cite{RayanThesis,RayanCombinatorics}. For twisted Higgs bundles on higher-genus curves, Gothen and Z\'u\~niga-Rojas recover the scaling limit of a generically regular nilpotent field from its kernel filtration \cite{GothenZuniga}. On a primitive multiple curve, Savarese classifies the components containing stable generalized line bundles \cite[Theorem~5.6]{Savarese}. On the projective line we prove that the repelling strata of the stable line-bundle chains are dense in distinct irreducible components and that their closures exhaust the reduced nilpotent cone (Theorem~\ref{thm:nil-components-general}). The ordered degrees $(e_0,\ldots,e_{r-1})$ of the line-bundle chain label the components. They are the degrees of the successive kernel quotients in reverse order. The general spectral sheaf on each component is a generalized line bundle. For a connected component $F$ of the fixed locus with chain ranks $r_i$, we compute the codimension of its repelling stratum $M_F^-$ in the nilpotent cone as
\[
 g-\dim M_F^-=(t+2)\sum_i\binom{r_i}{2}.
\]
The nonpositive-weight calculation in the proof of Bai and Fang's higher-genus dimension criterion gives this expression upon formal specialization to base genus zero \cite[Proposition~2.2 and its proof]{BaiFang}. At $t=2$ the formula explains the dimension differences divisible by four observed in the author's thesis \cite[Outlook, p.~156]{RayanThesis}. Equidimensionality shows that the smaller strata give no additional components. On $\mathbb P^1$, the arrow degrees and the slopes of the proper tails determine exactly which lists occur. The author previously identified the number of these lists with the top Betti number and related it to Reineke's enumeration for the $(t+1)$-loop quiver \cite[pp.~14--15]{RayanCombinatorics}\,\cite[Theorem~7.1]{Reineke}. Here we give a more economical derivation of the count from the degree labels. Stability selects one rotation in each cyclic orbit of degree lists. Applying a roots-of-unity filter to their cyclic differences gives the divisor sum in Corollary~\ref{cor:nil-component-count} for every coprime degree. For the full ordinary Poincar\'e polynomial, we specialize the point-count formula of Mozgovoy and O'Gorman \cite{MozgovoyOGorman} and apply purity. The resulting polynomial, given in Corollary~\ref{cor:all-betti}, is independent of the coprime degree.

In rank two, normalize to degree one and write $\mathcal O(-m)$ for the kernel of the nilpotent field. Put $b=t-1-2m$. We identify the reduced stratum of this kernel degree with the total space of $\mathcal O_{\mathbb P^b}(1)^{\oplus 2m}$ (Theorem~\ref{thm:nilpotent-strata}). Chen and Kass's ribbon classification gives the component count, and their tangent-space calculation gives dimension $g+b$ at a general point \cite[Theorems~4.6--4.7 and Proposition~4.11]{ChenKass}. Our calculation in polynomial-matrix coordinates gives the completed local ring of the nilpotent cone at such a point as
\[
  \mathbb C[[x_1,\ldots,x_g,u_1,\ldots,u_b]]/(u_1^2,\ldots,u_b^2).
\]
Its length transverse to the reduced component is $2^b$ (Theorem~\ref{thm:nilpotent-multiplicity}). Hitchin obtained the analogous multiplicity for the canonical twist on a higher-genus curve \cite[Proposition~6]{HitchinCritical}.

A bundle $E=\bigoplus_{i=1}^r\mathcal O(d_i)$, with $d_1\leq\cdots\leq d_r$, admits a field $\Phi:E\to E(t)$ making $(E,\Phi)$ stable for $t>0$ precisely when $d_{i+1}-d_i\leq t$ for every $i$. We give a direct construction for each admissible splitting type and compute the codimension of its stratum in the stable locus as
\[
 c_t(\mathbf d)=\sum_{i<j}\min\{t,\max(d_j-d_i-1,0)\}.
\]
The balanced splitting stratum is dense. On a general smooth spectral curve, Nollau obtains this codimension for a nonempty splitting locus \cite{Nollau}, and Larson and Vemulapalli determine which splitting types occur \cite[Theorem~1.5 and Remark~1.7]{LV}. On a smooth spectral double cover, we describe the closed splitting loci as Abel images of symmetric products.

Compactifying $\Tot(T)$ by its section at infinity gives a Hirzebruch surface. Applying the spectral construction \cite{BalajiBarikNagaraj} with $C$ the zero section, we realize $\mathcal M_t(r,d)$ as the open locus of pure semistable sheaves of class $rC$ and Euler characteristic $d+r$ whose support avoids infinity (Theorem~\ref{thm:global-surface}). The zeroth Fitting divisor recovers the characteristic polynomial even on a multiple spectral curve.

For every $d$ and $t>0$, the stable locus is smooth and irreducible of dimension $1+r^2t$. In coprime degree, projectivity, connectedness of the fibres, and pure fibre dimension follow from results recorded by Chaudouard and Laumon \cite[Theorem~4.3 and Corollary~8.2]{ChaudouardLaumon}. We give a proof of flatness on the projective line that also covers the coarse moduli space in noncoprime degree. In every degree the fibres are connected and Cohen--Macaulay of pure dimension $g$. In coprime degree they are local complete intersections. Applying the local quiver description in Section~\ref{sec:noncoprime}, we determine which strictly polystable pairs represent smooth points. Such points are smooth precisely in rank two at twist one, where the Hitchin map is an isomorphism. At zero twist the moduli space is empty unless $r\mid d$. In the nonempty degrees the characteristic polynomial identifies it with $\mathbb A^r$ (Proposition~\ref{prop:zero-twist}).

Choosing $n=t+2\geq3$ punctures identifies $T$ with the logarithmic cotangent bundle up to scale. We apply tame nonabelian Hodge theory to transport the parabolic Hitchin map to the relative $\mathrm{GL}_r$ character variety with prescribed regular semisimple local monodromies and zero Betti filtration weights \cite{SimpsonTame,BGM}. The base has complex dimension $g$, and the fibre over a smooth integral spectral curve is a real $2g$-torus (Theorem~\ref{thm:betti-character}). With scalar parabolic weights and distinct purely imaginary residue eigenvalues we recover an unweighted fixed-residue slice in every degree. For nilpotent residues in coprime degree, we give an explicit range of weights for which forgetting the flags gives a projective map onto the unweighted slice. Its fibres are products of Springer fibres of the residues (Proposition~\ref{prop:flags-betti}).

In rank two, choosing a marked ramification point embeds the smooth hyperpolygon fibre into the odd-degree Abel model (Corollary~\ref{cor:betti-hyper-theta}). At five punctures the maximal minors of point evaluation define the blow-up centre over the entire unflagged sextic family. On the smooth strongly parabolic spectral locus with weights $1/4$ and $3/4$, this is evaluation of weight-two Higgs forms in the sense of Franc and the author \cite{FrancRayan} (Corollary~\ref{cor:betti-evaluation}).

We identify cusp forms for the punctured sphere with the effective deformation directions of Mahadeo and the author \cite{MahadeoRayan}. When the ramification is simple and disjoint from the punctures, twisted topological recursion gives the variation of the period matrix along these directions. In the strongly parabolic rank-two family, the punctures themselves are branch values. Here we instead use the Rauch formula to prove that the marked period map has rank $n-4$ on the smooth locus for $n\geq4$. Its kernel is the scaling direction, and the loop that scales the spectral polynomial once acts by $-I$ on the first homology of each smooth Picard fibre.

\subsection{Sources and conventions}

Nitsure constructed the moduli of twisted pairs and proved properness of the characteristic map \cite{Nitsure}. The deformation complex is that of Biswas and Ramanan \cite{BiswasRamanan}. We use the semiprojective scaling action in the sense of Hausel and Rodriguez Villegas \cite{HRVCore} and the nilpotent-stack dimension bound of Maulik and Shen \cite{MaulikShen}. Sections~\ref{sec:matrix-foundations}--\ref{sec:general-global-geometry} pass from polynomial matrices on a fixed bundle to the global spectral moduli space. Section~\ref{sec:general-nilpotent} uses the scaling action to describe the nilpotent cone and compute the Betti numbers. Sections~\ref{sec:cyclic-arbitrary-rank}--\ref{sec:ranktwo-specializations} construct the Abel models, first in arbitrary rank and then for cubic and double covers. Section~\ref{sec:betti-character} introduces punctures for the Betti comparison, and Section~\ref{sec:noncoprime} returns to the unweighted problem to treat strictly polystable pairs.

All schemes are over $\mathbb C$. A Hitchin fibre carries its scheme structure. Splitting strata and their closures carry the reduced structure unless specified otherwise. We use row vectors for polynomial matrices, so entry $(i,j)$ maps the $i$-th summand to the $j$-th summand tensored by $T$. A negative degree bound forces the entry to vanish.

Tensoring by $\mathcal O_X(k)$ identifies degrees $d$ and $d+rk$ over the same base. Dualizing the bundle and transposing the field identifies degrees $d$ and $-d$ because annihilators exchange invariant subbundles and quotients. In rank one the full Hitchin map is the identity on $H^0(X,T)$ and its trace-free restriction is the map of a point to itself.

\subsection{Context and related works}

This paper is the culmination of a sequence of works by the author, both individually and with collaborators, on co-Higgs bundles, twisted Higgs bundles, and their Hitchin fibrations. The programme began with the author's Oxford DPhil thesis \cite{RayanThesis} and continued in \cite{Rayan,RayanBottom,RayanCombinatorics}. These works investigated in some detail the role of splitting types, spectral curves, holomorphic chains and quiver bundles, and Morse theory in determining topological and geometric features of twisted Higgs moduli on the projective line.  These perspectives and tools, while already a mainstay of the Higgs bundle literature, were deployed in very explicit ways in these works, resulting in various concrete combinatorial outcomes.

Two papers with Sundbo developed the quiver description further. The first related changes of splitting type in twisted chains to collisions of polynomial zeros and used the resulting moduli spaces to compute Betti numbers \cite{RayanSundboArgyle}. The second described cyclic loci in Hitchin fibres and their scaling flows towards the nilpotent cone \cite{RayanSundboCyclic}. Joint work with Banerjee treated spectral sheaves of higher rank and cyclic examples over $\mathbb P^1$ \cite{BanerjeeRayanSpectral}. A subsequent paper examined twisted nilpotent fields on $\mathbb P^1$ and used symmetric products to study very stability on elliptic curves \cite{BanerjeeRayanWobbly}.

With Fisher, the author described hyperpolygons by logarithmic Higgs fields on a trivial bundle over a punctured sphere \cite{FisherRayan}. Work with Schaposnik extended the construction to generalized hyperpolygons with prescribed flag types \cite{RayanSchaposnik,RayanSchaposnikNotices}. Section~\ref{sec:betti-hyper} uses the rank-two construction for $n$ punctures to express the Hitchin map in the quiver coordinates and to locate its smooth fibres inside the Abel model. The variation of the quiver space with its stability parameters also enters the author's work with Bellamy, Craw, Schedler, and Weiss on crepant resolutions \cite{BellamyHyper}.

The author and Franc used tame nonabelian Hodge theory to study vector-valued modular forms and the splitting of filtered Higgs bundles on the modular orbifold \cite{FrancRayan}. For the $n$-punctured sphere, Section~\ref{sec:betti-higgs-forms} interprets variations of the Hitchin coefficients as cusp forms. At five punctures, evaluation of weight-two Higgs forms detects the centre of the Abel blow-up. Joint work with Mahadeo describes variations of twisted spectral curves by topological recursion \cite{MahadeoRayan}. Section~\ref{sec:betti-recursion} identifies the corresponding deformation directions on a fixed-residue base and computes the rank of the period map on the strongly parabolic rank-two family.

A recent preprint, also with Sundbo, applies the geometry of twisted cyclic and argyle quiver moduli on the projective line to the construction of quantum error correcting codes \cite{RayanSundboCodes}. For regular, node-labelled cyclic Hitchin fibres, monodromy permutes the allocations of spectral zeros to arrows. This permutation action is relevant both to the geometry of the Hitchin fibration and to quantum information applications because the way loops in the regular base exchange points of the cyclic fibre determines how much quantum information can be protected against monodromy errors.

\section{Polynomial matrices with prescribed row and column degrees}
\label{sec:matrix-foundations}
Continue with $X=\mathbb P^1$ and $T=\mathcal O_X(t)$, where $t\geq0$, $r\geq1$, and $d\in\mathbb Z$. A $T$-twisted pair is a
vector bundle $E$ with a morphism $\Phi:E\to E\otimes T$. Its slope is
$\mu(E)=d/r$. Stability requires $\mu(F)<\mu(E)$ for every nonzero proper
saturated subbundle $F\subset E$ with $\Phi(F)\subset F\otimes T$.
Semistability uses $\leq$. Saturating an invariant subsheaf preserves
invariance and can only increase its degree.

By the splitting theorem on $\mathbb P^1$, write
$E_{\mathbf d}=\bigoplus_{i=1}^r\mathcal O_X(d_i)$, with
$d_1\leq\cdots\leq d_r$ and $\sum_i d_i=d$. Use row vectors, so entry
$A_{ij}$ sends summand $i$ into summand $j$ twisted by $T$. In an affine
coordinate $z$ this identifies $H^0(X,\operatorname{End}(E_{\mathbf d})\otimes T)$
with the affine space
\[
 V_{\mathbf d,t}=\bigl\{A(z):\deg A_{ij}\leq t+d_j-d_i\bigr\}.
\]
A negative bound forces the entry to vanish. Equivalently its entries
are binary forms of the indicated degrees, which records their values
at infinity. The automorphism group
$G_{\mathbf d}=\operatorname{Aut}(E_{\mathbf d})$ consists of
matrices with $\deg g_{ij}\leq d_j-d_i$ and $\det g\in\mathbb C^*$.
It is upper block triangular. The blocks on the diagonal are invertible
constant matrices indexed by the distinct degrees, and the strictly
upper blocks have the indicated polynomial entries. Indeed,
$\det g$ is a section of $\mathcal O_X$, equal to the product of the
determinants of the diagonal blocks.

In a product the degree bound for the term $g_{ik}h_{kj}$ telescopes
to $(d_k-d_i)+(d_j-d_k)=d_j-d_i$.
Writing $g=D(1+N)$ with $D$ block diagonal and $N$ strictly upper
block triangular gives the inverse $(1-N+N^2-\cdots)D^{-1}$.
The sum is finite and satisfies the same degree bounds. We obtain the Levi decomposition
\[
 G_{\mathbf d}\simeq
 \left(\prod_e\mathrm{GL}_{r_e}(\mathbb C)\right)\ltimes U_{\mathbf d},
 \qquad r_e=\#\{i:d_i=e\},
\]
where $U_{\mathbf d}$ has identity diagonal blocks.

In the row convention, $v\mapsto vg^{-1}$ intertwines $A$ with
$gAg^{-1}$. The orbits of this conjugation action are the isomorphism
classes of pairs with fixed underlying bundle, and scalar matrices
act trivially.
The quotient stack $[V_{\mathbf d,t}/G_{\mathbf d}]$ describes families
locally isomorphic on the base to this fixed underlying bundle, with a
varying field. Across splitting types the moduli problem also permits
the underlying bundle to deform. For example, the family of extensions
of $\mathcal O_X(1)$ by $\mathcal O_X(-1)$ parameterized by
$\operatorname{Ext}^1(\mathcal O_X(1),\mathcal O_X(-1))\cong\mathbb C$
has middle term $\mathcal O_X^{\oplus2}$ away from zero and
$\mathcal O_X(-1)\oplus\mathcal O_X(1)$ at zero. This follows from
the Euler sequence and the transitive scalar action on nonzero extension
classes.

\begin{proposition}[The splitting-gap criterion]\label{prop:gap}
A splitting type $\mathbf d$ supports a semistable field if and only if
\begin{equation}
 d_{i+1}-d_i\leq t\qquad(1\leq i<r).
 \label{eq:matrix-gap}
\end{equation}
If $t>0$, every such type supports a stable field with smooth integral spectral curve. For $t=0$, the criterion says that all summands have equal degree; when $r>1$ these pairs are never stable.
\end{proposition}
For $t=2$ the criterion appears in the author's Theorem~6.1
\cite{Rayan}. Larson and Vemulapalli prove a stronger statement for
general spectral curves \cite[Theorem~1.5 and Remark~1.7]{LV}.

\begin{proof}
If the $i$-th gap exceeds $t$, every entry from a summand of
$F=\bigoplus_{j>i}\mathcal O_X(d_j)$ to
$(E_{\mathbf d}/F)\otimes T$ vanishes. Thus $F$ is invariant for every
field. Since every degree in $F$ exceeds every degree in the quotient,
$\mu(F)>\mu(E_{\mathbf d})$.

In rank one every field is stable for every twist, and its spectral
graph is isomorphic to $X$. When $t=0$ and $r>1$, the gap bound forces
$E=\mathcal O(k)^{\oplus r}$. Every constant endomorphism gives a
semistable pair because the underlying bundle is semistable. A constant
eigenvector gives an invariant summand of slope $k$, preventing stability.

For $r\geq2$ and $t>0$, retain just the entries on the cycle
$1\to r\to r-1\to\cdots\to2\to1$. All their degrees are nonnegative
by \eqref{eq:matrix-gap}, and they sum to $rt>0$. Choose their sections
with disjoint reduced zero divisors, using nonzero constants in degree
zero. Their product $s\in H^0(X,T^r)$ has only simple zeros. The
characteristic polynomial of the cycle is $y^r-s$. At a zero of $s$
its local equation is smooth and its polynomial is Eisenstein at the
corresponding discrete valuation. Away from the zeros the derivative
with respect to $y$ is nonzero. Thus the spectral curve is smooth and
integral. Over $\mathbb C(X)$ the field acts by an operator with
irreducible characteristic polynomial of degree $r$, so it has no
nonzero proper invariant subspace. This proves stability.
\end{proof}

For fixed $r$, $d$, and $t$, only finitely many splitting types satisfy the gap bound: the adjacent gaps lie in $\{0,\ldots,t\}$, and their values together with $d$ determine the smallest summand. For $t>0$, the stable matrices of each admissible type form a nonempty irreducible open subset of the corresponding affine space.

\section{Zero twist}\label{sec:zero-twist}

For $t=0$ a field is an ordinary endomorphism. The characteristic
polynomial then has constant coefficients.

\begin{proposition}\label{prop:zero-twist}
If $r$ does not divide $d$, then $\mathcal M_0(r,d)$ is empty. If $d=rk$, the
Hitchin map identifies $\mathcal M_0(r,d)$ with $\mathbb A^r$ and $\mathcal M_0^0(r,d)$
with $\mathbb A^{r-1}$. For $r>1$ the stable locus is empty. In rank one
all pairs are stable, with moduli space $\mathbb A^1$ and trace-free
moduli space a point.
\end{proposition}

\begin{proof}
If the splitting degrees of $E$ differ, the sum of the highest-degree
summands is preserved by every endomorphism. Its slope exceeds $\mu(E)$.
Thus semistability requires $E=\mathcal O(k)^{\oplus r}$, and this bundle
makes every endomorphism semistable. Endomorphisms are constant matrices.
For $r>1$ any eigenline gives an invariant subbundle of degree $k$, which
excludes stability. In families, if $E(-k)$ is trivial on every
geometric fibre of $p:\mathbb P^1\times U\to U$, cohomology and base
change shows that $p_*E(-k)$ is a rank-$r$ bundle and the evaluation
$p^*p_*E(-k)\to E(-k)$ is an isomorphism. Thus the stack in the nonempty
case is the quotient of $\operatorname{Mat}_r$ by conjugation.
Its invariant polynomials are freely generated by the coefficients
of the characteristic polynomial. Indeed, restriction to diagonal matrices
is injective by density of the regular semisimple locus, and the
elementary symmetric functions generate the symmetric polynomials.
The trace-free condition sets the first coefficient to zero.
\end{proof}

\section{The Hitchin map and the splitting loci of its fibres}
\label{sec:matrix-spectral}
In this section assume $t>0$, unless stated otherwise. Write the characteristic polynomial as
\[
 P_A(y)=y^r+a_1 y^{r-1}+\cdots+a_r .
\]
In every determinant term contributing to $a_k$ the source and target
index sets coincide. The $d_j-d_i$ terms cancel, giving
$a_k\in H^0(X,T^k)$. These coefficients define the Hitchin morphism
\[
 h:\mathcal M_t(r,d)\longrightarrow
 B_{r,t}=\bigoplus_{k=1}^rH^0(X,\mathcal O_X(kt)),\qquad
 \dim B_{r,t}=r+\frac{t r(r+1)}{2}.
\]
The morphism $h$ is proper by Nitsure's theorem \cite[Theorem~6.1]{Nitsure}.
Its coefficients descend to $S$-equivalence classes since a field preserving a
subbundle has characteristic polynomial equal to the product of the
polynomials on the subbundle and quotient. For trace-free pairs use
$a_1=0$. The choice $t=2$ recovers co-Higgs bundles because
$T_X\simeq\mathcal O_X(2)$. The ordinary cotangent twist is
$K_X\simeq\mathcal O_X(-2)$.

For $a\in B_{r,t}$, let $S_a\subset\operatorname{Tot}(T)$ be the zero
scheme of $P_a(y)$, where $y$ is the tautological section of the pullback
of $T$ and $P_a(y)$ takes values in the pullback of $T^r$.
The projection $\pi:S_a\to X$ is finite flat of degree $r$, since local
division by the monic equation gives the basis $1,y,\ldots,y^{r-1}$.
Globally this gives
\[
 \pi_*\mathcal O_{S_a}\simeq\bigoplus_{j=0}^{r-1}T^{-j},
 \qquad
 p_a(S_a)=1-r+\frac{tr(r-1)}2.
\]
The genus formula follows by taking Euler characteristics. The universal
spectral curve is finite locally free over $X\times B_{r,t}$, hence
proper and flat over $B_{r,t}$. The points with smooth geometrically
integral fibre form an open subset, which is nonempty by
Proposition~\ref{prop:gap}.

\begin{proposition}[Spectral correspondence]\label{prop:spectral}
For $a$ with $S_a$ smooth and integral, there is a natural identification
of varieties
\begin{equation}
 h^{-1}(a)\simeq \operatorname{Pic}^{\,d+tr(r-1)/2}(S_a).
 \label{eq:matrix-pic}
\end{equation}
Under this identification the geometric quotient of the reduced isospectral matrix locus of
splitting type $\mathbf d$ by change of basis is the locally closed locus
\[
 U^{\mathbf d}(S_a)=\bigl\{M\in\operatorname{Pic}^{\,d+tr(r-1)/2}(S_a):
             \pi_*M\simeq E_{\mathbf d}\bigr\}.
\]
\end{proposition}
For the first assertion we use the smooth case of the spectral correspondence
\cite[Proposition~3.6 and Remark~3.8]{BNR}. Beauville's polynomial
matrices on a trivial bundle give the balanced degree-zero case
\cite{Beauville}.

\begin{proof}
The field defines an action of $\operatorname{Sym}(T^{-1})$ on $E$,
and Cayley--Hamilton factors it through $\pi_*\mathcal O_{S_a}$.
Since $\pi$ is affine, this gives a coherent sheaf $M$ on $S_a$ with
$\pi_*M=E$. Over the generic point of $X$, the algebra is the
degree-$r$ field extension defined by $P_a$, so $M$ has rank one.
Torsion on $S_a$ would push forward to torsion in $E$, hence $M$ is
torsion-free. Smoothness makes it a line bundle. Conversely, $\pi_*M$
for a line bundle $M$ is locally free of rank $r$ and multiplication by
$y$ defines the field with characteristic polynomial $P_a$. The generic
field extension also rules out proper invariant subbundles. Since
$\chi(M)=\chi(E)=d+r$, Riemann--Roch gives
$\deg M=d+r+g(S_a)-1=d+tr(r-1)/2$. The affine correspondence
also works in families. The spectral sheaf of a family is flat over the
parameter scheme because its finite direct image is flat there.
Its restrictions to the geometric fibres over the parameter scheme are line bundles, so the local
criterion for flatness and Nakayama's lemma make it a line bundle on the
product with $S_a$. Conversely, finite direct image of a line bundle
commutes with base change. Modulo tensoring families by line bundles
from the parameter scheme, these constructions identify the associated
Picard functor and the stable moduli functor after sheafification.
This gives \eqref{eq:matrix-pic}.
Splitting type is detected by the dimensions
$h^0(X,(\pi_*M)(j))=h^0(S_a,M\otimes\pi^*\mathcal O_X(j))$.
Their semicontinuity gives the locally closed splitting locus. To see the geometric quotient on its reduced structure, restrict a Poincar\'e line bundle to this locus and take its finite direct image $\mathcal E$. The relative isomorphisms $E_{\mathbf d}\simeq\mathcal E$ form a frame torsor under $\Aut(E_{\mathbf d})$. Indeed, the spaces of homomorphisms have constant dimension on the reduced locus, so cohomology and base change lift a chosen fibre isomorphism locally. Invertibility holds after shrinking, by properness of $X$. A frame transports multiplication by $y$ to a matrix, and two frames inducing the same matrix differ by a scalar since the spectral line is simple. Conversely the spectral line of a family of isospectral matrices differs from the pulled-back Poincar\'e line only by a base twist. Trivializing this twist locally recovers the frame modulo scalars. Thus the reduced matrix locus is locally a torsor under $\Aut(E_{\mathbf d})/\mathbb G_m$ over $U^{\mathbf d}(S_a)$.
\end{proof}

When $d=rm$, the balanced type is $E=\mathcal O_X(m)^{\oplus r}$. Then
$\pi_*M\simeq E$ holds exactly when
$h^0(S_a,M\otimes\pi^*\mathcal O_X(-m-1))=0$.
Indeed the pushforward of the indicated twist has degree $-r$, and has
no sections precisely when every summand has degree $-1$. The line
bundle upstairs has degree $g(S_a)-1$, giving Beauville's complement
of the theta divisor \cite{Beauville}.

For a general smooth spectral curve the exact splitting locus of each
type satisfying \eqref{eq:matrix-gap} is nonempty and smooth of pure
dimension
\[
 g(S_a)-h^1(X,\operatorname{End}E_{\mathbf d})
        +h^1(X,\operatorname{End}E_{\mathbf d}\otimes T)
 =g(S_a)-\sum_{i<j}\min\{t,\max(0,d_j-d_i-1)\}.
\]
Indeed $\operatorname{Tot}(T)$ is the complement of the negative
section of the Hirzebruch surface $\mathbb F_t$. The monic equations
parametrize the open set of the corresponding linear system consisting
of curves disjoint from that section. The intersection divisor
$\Delta$ in Larson and Vemulapalli's theorem is therefore empty, so
the two splitting types in their theorem coincide. Their nonemptiness
conditions reduce to \eqref{eq:matrix-gap}, and their correction to
the expected codimension $h^1(X,\operatorname{End}E_{\mathbf d})$ is
$h^1(X,\operatorname{End}E_{\mathbf d}\otimes T)$
\cite[Theorem~1.5 and Remark~1.7]{LV}. Taking $H^1$ of the line
summands of the endomorphism bundle gives the displayed sum. As there
are finitely many admissible types in fixed degree, they all occur on
one common dense open set of $B_{r,t}$. Nollau obtains the dimension
formula conditional on nonemptiness by considering the Hitchin map with
fixed underlying bundle \cite[proof of Theorem~3.4, equation~(20)]{Nollau}.

\subsection{Specialization and the splitting order}

Fix a smooth spectral curve $S=S_a$ and the degree of the spectral
line bundle. This fixes the degree $d$ of its direct image. For two nondecreasing lists $\mathbf e$ and $\mathbf d$ of sum $d$, write $\mathbf e\preceq\mathbf d$ when
\[
             \sum_{i=1}^j e_i\leq\sum_{i=1}^j d_i
                      \quad(1\leq j<r).
\]
This is the direction of specialization to a more unbalanced bundle.
Equivalently, $h^0(E_{\mathbf e}(k))\geq h^0(E_{\mathbf d}(k))$ for all
$k\in\mathbb Z$, as one sees from
\[
                 h^0(E_{\mathbf e}(k))
                  =\sum_i\max\{e_i+k+1,0\}.
\]
Consequently the locus $W^{\mathbf d}(S)$ obtained by allowing all $\mathbf e\preceq\mathbf d$ is closed, by semicontinuity or the determinantal conditions in a local complex computing cohomology. The exact splitting locus $U^{\mathbf d}(S)$ is locally closed inside it. 

Semicontinuity gives
$\overline{U^{\mathbf d}(S)}\subseteq W^{\mathbf d}(S)$, and the
inclusion can be strict. For the projection of a general smooth plane
septic from an exterior point, take
$\mathbf d=(-2,-2,-2,-1,0,0,0)$. Larson and Vemulapalli show that
$W^{\mathbf d}(S)$ has at least two components whose generic points
lie outside $\overline{U^{\mathbf d}(S)}$ \cite[Example~1.2]{LV}. This is a spectral
example with $r=7$ and $t=1$. For the double covers studied below,
the hyperelliptic Abel map supplies the additional incidence relations
that give a nested filtration.

\subsection{Singular and nonreduced spectral curves}\label{sec:singular-global}

The spectral algebra exists at every point of $B_{r,t}$. Its underlying bundle is
\[
 \mathcal A_a=\mathcal O_X\oplus T^{-1}\oplus\cdots\oplus T^{-(r-1)},
\]
and its multiplication is determined by $P_a(y)=0$. A pair with
characteristic polynomial $P_a$ thus defines an $\mathcal A_a$-module.
Conversely, a coherent sheaf $F$ on $S_a$ with locally free direct
image defines a pair by multiplication by $y$. To describe the fibre
of $h$, impose the full characteristic polynomial on this pair.
Indeed, over $K=\mathbb C(X)$, after trivializing $T$, write
$P_a=\prod_i p_i^{m_i}$ with distinct irreducible factors $p_i$.
The exponent of $p_i$ in the characteristic polynomial is the length
of the $p_i$-primary summand of $E_K$ as a $K[y]_{(p_i)}$-module.
It must equal $m_i$ for each $i$. This follows by taking a composition
series, since its simple factors have characteristic polynomial $p_i$.

Over a parameter scheme one imposes equality of coefficients as
sections. The difference already appears for
$R=\mathbb C[\epsilon]/(\epsilon^2)$ and $r\ge2$. On
$\mathcal O_{X_R}^{\oplus r}$ take the field
$\Phi=\epsilon\eta I_r$ with $0\ne\eta\in H^0(X,T)$.
It gives a family of modules for the algebra $y^r=0$, but its
characteristic polynomial over $R$ is
$y^r-r\epsilon\eta y^{r-1}$. The closed point lies over the origin
and the family points in a nonzero infinitesimal direction in the
Hitchin base.

Stability has a precise spectral formulation. The polarization $H=\pi^*\mathcal O_X(1)$ is ample, since $\pi$ is finite. If $\pi_*F=E$ then
\[
                 \chi(F\otimes H^n)=rn+d+r.
\]
Purity in dimension one is equivalent to torsion-freeness of the
direct image on $X$, since $\pi$ is finite. A nonzero spectral
subsheaf with direct-image rank $s$ and degree $d'$ has reduced Hilbert polynomial $n+1+d'/s$. Its comparison with that of $F$ is exactly the slope comparison for the corresponding invariant subsheaf of $E$. Saturation reduces the check to invariant subbundles. Thus spectral Simpson stability with this polarization agrees with stability of the twisted pair \cite{Simpson,Nitsure}. This also specifies the stability condition in reducible and nonreduced fibres.

If $S_a$ is integral, a torsion-free rank-one sheaf has locally free
direct image of rank $r$. Its generic fibre is a line over the
extension $K[y]/(P_a)$, so it gives a stable pair. The converse follows
as in Proposition~\ref{prop:spectral}. The characteristic equation
also holds for a flat family of these sheaves on the fixed curve.
Away from the finitely many points of $X$ lying under singularities of
$S_a$, the family is a line bundle and the equation holds there.
That open subset remains schematically dense in $X$ after any scalar
extension from $\mathbb C$, so the coefficients agree everywhere.
Hence $h^{-1}(a)$ is the compactified Jacobian of degree $e=d+t\binom r2$,
with $\deg F=\chi(F)-\chi(\mathcal O_{S_a})$. This conclusion
requires no coprimality assumption.

On a nonreduced spectral curve the generic module can fail to be free of rank one, even for a stable pair with coprime invariants. Its minimal polynomial can have degree smaller than $r$. Section~\ref{sec:cyclic-arbitrary-rank} gives an explicit rank-three example. On a reduced reducible curve the prescribed characteristic polynomial
requires generic rank one on each component. Subsheaves supported on
proper unions of components can affect stability. In general the closed points of the
coarse fibre correspond to $S$-equivalence classes of pure semistable
spectral sheaves with the prescribed characteristic polynomial and
Hilbert polynomial $rn+d+r$. Stable points correspond to isomorphism
classes.

\subsection{The global spectral moduli space}\label{sec:global-surface}

One can keep the ambient surface fixed as the spectral curve varies.
Compactify $V=\operatorname{Tot}(T)$ to the Hirzebruch surface
$p:Y=\mathbb F_t\to X$. Write $D_\infty$ for the section at infinity,
$f$ for a ruling fibre, and $C$ for the zero section. Thus
$C\sim D_\infty+tf$, $D_\infty^2=-t$, and $C\cdot D_\infty=0$.
In the complete linear system $|rC|$, let $U$ consist of the divisors
disjoint from $D_\infty$. The restriction of an equation to $D_\infty$
is a scalar. Normalizing this scalar to one gives precisely the monic
spectral equations, identifying $U$ with $B_{r,t}$.

\begin{theorem}[Global spectral description]\label{thm:global-surface}
For $t\geq0$, let $N$ be the projective Simpson moduli space of pure
one-dimensional sheaves on $Y$ with first Chern class $rC$ and Euler
characteristic $d+r$, semistable for the ample divisor
$H=D_\infty+(t+1)f$. Let $\sigma:N\to|rC|$ assign to a sheaf its
zeroth Fitting divisor. There is an isomorphism over $B_{r,t}$
\[
             \mathcal M_t(r,d)\ \simeq\ \sigma^{-1}(U),
             \qquad h=\sigma|_{\sigma^{-1}(U)} .
\]
For $t>0$, let $\mathcal S^{\mathrm{sm}}\to B^{\mathrm{sm}}$ be the
family of smooth integral spectral curves. Then $\mathcal M_t(r,d)$ gives a
compactification over $B_{r,t}$ of $\Pic^e(\mathcal S^{\mathrm{sm}}/B^{\mathrm{sm}})$,
and the Hitchin morphism is projective.
\end{theorem}

\begin{proof}
We apply the spectral construction for twisted pairs
\cite[\S2.0.4, Lemma~2.4]{BalajiBarikNagaraj}. We describe the support morphism in this setting.
On a smooth surface a pure sheaf of dimension one admits a local
resolution by vector bundles of length one, with equal ranks in the two
terms. Indeed, it is Cohen--Macaulay on its support. In a flat family
the presentations lift locally on the product with the parameter
scheme: the kernel of a locally free surjection is flat over the
parameters and locally free on the fibres, hence locally free.
The determinant defines a relative effective Cartier divisor and
commutes with base change. Its class is $c_1$ of the sheaf.
Since $\operatorname{Pic}(Y)$ is discrete and torsion-free and numerical
equivalence agrees with linear equivalence on $Y$, the line bundle
of this relative divisor is $\mathcal O_Y(rC)$ up to a twist from the
parameter scheme. The resulting map to $|rC|$ descends by the universal
property of the Simpson moduli space \cite{Simpson}. In a short exact
sequence the divisors add, so the construction respects $S$-equivalence.

Over $V$ the spectral sheaf of a family $(E,\Phi)$ has presentation
\[
 0\longrightarrow p^*(E\otimes T^{-1})
   \xrightarrow{\ y-\Phi\ }p^*E\longrightarrow F\longrightarrow0 .
\]
The map is injective over any parameter scheme by its monic leading
term. Its determinant is $\det(y-\Phi)$, and its cokernel has direct
image $E$. The support is finite over $X$ in each family, so extension
to $Y$ gives a coherent sheaf disjoint from infinity. Conversely, the
support of a sheaf lying over $U$ is finite over $X$ (with the
parameter factor understood). Purity makes its direct image
torsion-free, hence locally free, on each copy of $X$ over a geometric
parameter. Finite pushforward preserves flatness over the parameters,
so the direct image is a vector bundle on the product as well. Its rank is $rC\cdot f=r$,
and its Euler characteristic gives degree $d$. Multiplication by $y$
recovers the field. The two constructions are inverse and commute
with base change.

Since $\mathcal O_Y(H)|_V=p^*\mathcal O_X(t+1)$, a nonzero
subsheaf of direct-image rank $s$ and degree $d'$ has Hilbert
polynomial $(t+1)sn+d'+s$. Comparing reduced Hilbert polynomials
therefore compares the slopes of invariant subsheaves of $E$.
The equivalence identifies semistable objects and their associated
graded objects. It induces the asserted isomorphism of coarse schemes. The determinant presentation identifies the support morphism with the characteristic map as a morphism of schemes. For
$t>0$, spectral correspondence over $B^{\mathrm{sm}}$ identifies
this open part with the relative Picard space. It is dense by
Proposition~\ref{prop:global-splitting-codimension}, since it is a
nonempty open subset of an irreducible space. Projectivity over the
Hitchin base follows from the projectivity of the support morphism.
\end{proof}

Over the smooth integral locus, the Hitchin space is the relative
degree-$e$ Picard space, a torsor under the relative Jacobian. Over
an integral singular curve the fibre is the degree-$e$ compactified
Picard scheme of torsion-free rank-one sheaves. The Fitting divisor
continues to recover the spectral polynomial on a multiple curve,
including at sheaves whose generic module fails to be free of rank one.

\section{Global geometry of the Hitchin morphism}
\label{sec:general-global-geometry}
In this section $X=\mathbb P^1$, $T=\mathcal O_X(t)$, and $t>0$.
The rank $r\geq1$ and degree $d$ are fixed. Write
$\mathcal M_t^{\mathrm s}(r,d)$ for the stable locus and
$\mathcal M_t(r,d)$ for the coarse moduli space of
semistable pairs. Set
\[
 D_{r,t}=1+r^2t,\qquad
 g_{r,t}=1-r+\frac{r(r-1)t}{2},\qquad
  B_{r,t}=\bigoplus_{j=1}^r H^0(X,T^j).
\]
The integer $g_{r,t}$ is the arithmetic genus of the spectral curve.
The dimension of the characteristic base is
$r+tr(r+1)/2=D_{r,t}-g_{r,t}$.

\subsection{Deformations and the dimensions of the splitting strata}
For a pair $(E,\Phi)$ the deformation complex, in degrees zero and one, is
\[
 \mathcal C^\bullet_{E,\Phi}=
 [\,\operatorname{End}E\xrightarrow{[\Phi,-]}
                   \operatorname{End}E\otimes T\,].
\]
Its hypercohomology in degrees zero, one, and two gives infinitesimal
automorphisms, first-order deformations, and an obstruction space,
respectively \cite{BiswasRamanan,Nitsure}. Serre duality and the trace
pairing identify
\begin{equation}\label{eq:global-dual-obstruction}
 \mathbb H^2(\mathcal C^\bullet_{E,\Phi})^*
   =\operatorname{Hom}_{\rm pairs}
   \big((E,\Phi),(E,\Phi)\otimes\mathcal O_X(-t-2)\big).
\end{equation}
Tensoring by a line bundle preserves semistability, shifting the
slope by its degree. The image of any nonzero homomorphism of
semistable pairs has slope at least the slope of the source, as
an invariant torsion-free quotient. Its saturation has slope at
most the slope of the target. Here the target has strictly smaller
slope. Thus \eqref{eq:global-dual-obstruction} vanishes for every
semistable pair. At a stable pair the commuting endomorphisms are
scalars. Since
$\chi(\operatorname{End}E)-\chi(\operatorname{End}E\otimes T)=-r^2t$,
the stable coarse space is smooth of dimension $D_{r,t}$. The
scalar stabilizer acts trivially on deformations.

For the trace-free locus, denoted by a superscript $0$, there is
a product decomposition
\begin{equation}\label{eq:global-trace-split}
 \mathcal M_t^{\mathrm s}(r,d)
 \simeq
 \mathcal M_t^{0,\mathrm s}(r,d)\times H^0(X,T),\qquad
 (E,\Phi)\longmapsto
 \left((E,\Phi-\eta\,\mathrm{id}_E),\eta\right),\quad
 \eta=\tfrac1r\operatorname{tr}\Phi .
\end{equation}
Adding a scalar field preserves the invariant subbundles. The inverse
adds $\eta\,\mathrm{id}_E$. This description is functorial and also
descends to semistable coarse moduli. The trace-free stable locus
therefore has dimension $(r^2-1)t$. The determinant of $E$ has
isomorphism class $\mathcal O_X(d)$, as $\operatorname{Pic}^d(X)$
is a point.

\begin{proposition}\label{prop:global-splitting-codimension}
Let $e_1\leq\cdots\leq e_r$ have sum $d$ and put
$E_{\mathbf e}=\bigoplus_i\mathcal O_X(e_i)$. If
$e_{i+1}-e_i\leq t$ for every $i$, then the stable stratum with
underlying bundle $E_{\mathbf e}$ is irreducible of codimension
\begin{align}
 c_t(\mathbf e)
 &=h^1(X,\operatorname{End}E_{\mathbf e})
        -h^1(X,\operatorname{End}E_{\mathbf e}\otimes T)
 \notag\\
 &=\sum_{i<j}\min\big\{t,\max(e_j-e_i-1,0)\big\}
 \label{eq:global-stratum-codim}
\end{align}
in $\mathcal M_t^{\mathrm s}(r,d)$. The balanced stratum is dense,
and the stable moduli space is irreducible. The stable locus is
also dense in the semistable coarse space for every degree. The same
conclusions hold for the trace-free loci.
\end{proposition}
\begin{proof}
The splitting-gap criterion gives a stable field of each indicated
type. Its proof by a cyclic matrix gives a trace-free example in
rank $r\geq2$; rank one is immediate. Stability is open, so the
stable fields on $E_{\mathbf e}$ form a nonempty irreducible open
subset of $H^0(X,\operatorname{End}E_{\mathbf e}\otimes T)$. Its
map to the stable moduli space has as fibres the orbits of
$\operatorname{Aut}(E_{\mathbf e})$, each of dimension
$h^0(X,\operatorname{End}E_{\mathbf e})-1$ by scalar simplicity.
To see local closedness, observe that in families the values of
$h^0(X,E(k))$ determine the splitting type, and only finitely
many values of $k$ are needed on the bounded set of admissible
types. Semicontinuity gives the locally closed level sets on the
stable moduli stack. They descend to the stable coarse space, over
which the stack is a scalar gerbe.
The stratum therefore has dimension
\[
 h^0(X,\operatorname{End}E_{\mathbf e}\otimes T)
   -h^0(X,\operatorname{End}E_{\mathbf e})+1
 =D_{r,t}-c_t(\mathbf e)
\]
by Riemann--Roch. Summing the line-bundle cohomology over ordered
pairs of summands gives \eqref{eq:global-stratum-codim}.

Because $t>0$, the displayed codimension vanishes precisely for
$e_r-e_1\leq1$. There is exactly one such type: for $d=ar+s$,
$0\leq s<r$, it is $\mathcal O(a)^{\oplus(r-s)}\oplus
\mathcal O(a+1)^{\oplus s}$. It is open, for instance by
$H^1(X,\operatorname{End} E)=0$ and semicontinuity. The other
admissible types form a finite collection, each of dimension
strictly smaller than $D_{r,t}$. Every component of the smooth
stable space has dimension $D_{r,t}$, so the irreducible balanced
stratum is dense in the whole stable space. Now let
$(E,\Phi)$ be any semistable pair. Its splitting type is admissible.
The semistable fields on $E$ form an open subset of the affine space of all
fields on $E$, and the stable fields form a nonempty open subset of it.
Thus $[(E,\Phi)]$ belongs to the Zariski closure of the image of the
stable fields. Every closed point of the coarse space lies in the closure
of the irreducible stable locus. This proves density and gives the
dimension $D_{r,t}$ of the semistable coarse space as well. The scalar splitting of
\eqref{eq:global-trace-split} preserves the underlying vector
bundle and yields the statements with trace zero.
\end{proof}

\subsection{All fibres in coprime rank and degree}
\begin{theorem}\label{thm:global-flatness}
Suppose $\gcd(r,d)=1$ and $t>0$. The Hitchin morphism
\[
 h:\mathcal M_t(r,d)\longrightarrow B_{r,t}
\]
is projective, surjective, and flat, with connected fibres. Every
scheme-theoretic fibre, including the nilpotent cone, is a local
complete intersection of pure dimension $g_{r,t}$. The corresponding
trace-free morphism has the same properties and the same fibre
dimension.
\end{theorem}
\begin{proof}
Coprimality identifies the semistable space with its stable locus.
Theorem~\ref{thm:global-surface} gives projectivity. Over the nonempty open set of smooth integral spectral
curves, spectral correspondence identifies every fibre with the
Picard variety of the prescribed degree \cite{BNR}. The image is
closed by properness and contains this dense open set, so it is the
whole base. The geometric generic fibre is a torsor under a
Jacobian and hence geometrically integral. The Stein factorization
of $h$ consequently gives a finite birational morphism to the
normal affine space $ B_{r,t}$. The finite morphism is an
isomorphism, since its source is integral and its target normal.
This proves connectedness.

For the dimension bound, compare Chaudouard and Laumon \cite[Proposition~8.1 and Corollary~8.2]{ChaudouardLaumon}. Write $T=\mathcal O_X(D)$ with $D$ effective.
Maulik and Shen \cite[\S2.5, Proposition~2.7]{MaulikShen} bound the
dimension of the stack of all nilpotent pairs on a curve of genus $g_X$
by $r(g_X-1)+\deg(D)\binom r2$, assuming $\deg(D)>2g_X-2$.
Their proof includes $g_X=0$. The stable nilpotent stack is open
in this stack and is a $\mathbb G_m$-gerbe over the stable nilpotent
locus in coarse moduli. The gerbe has relative dimension $-1$.
Consequently the stable nilpotent locus in any degree has dimension
at most $1-r+t\binom r2$. Coprimality here gives
\begin{equation}\label{eq:global-nil-bound}
 \dim h^{-1}(0)\leq 1-r+\frac{r(r-1)t}{2}=g_{r,t}.
\end{equation}
Section~\ref{sec:general-nilpotent} gives a second proof and identifies
the components attaining the bound.

For each integer $c$, properness makes
$\{a\in B_{r,t}:\dim h^{-1}(a)\geq c\}$ closed. Scaling
the field induces on the $j$-th characteristic coefficient the positive
weight $j$, so this closed set is invariant and contains zero whenever
it is nonempty. The upper bound \eqref{eq:global-nil-bound} therefore
holds on every fibre. Conversely, on the smooth $D_{r,t}$-dimensional
source the inverse image of any closed point is defined by
$\dim B_{r,t}$ equations. Krull's height theorem gives
dimension at least $D_{r,t}-\dim B_{r,t}=g_{r,t}$ for
every irreducible component. Thus all fibres have this pure dimension.
Miracle flatness \cite[Tag 00R4]{Stacks} applies because the source is Cohen--Macaulay,
the base is regular, and the local dimension formula holds at each
closed point. Flatness at closed points suffices for this morphism
of complex varieties. Locally the pullbacks of parameters of the
base form a regular sequence in a regular local ring. This gives
the asserted complete-intersection structure of the fibres.

Finally, translating the formal spectral coordinate by the scalar
$\eta$ in \eqref{eq:global-trace-split} gives the corresponding
triangular isomorphism on characteristic bases. The full Hitchin
map is thereby identified with the product of the trace-free map
and the identity on $H^0(X,T)$. Restriction to the zero scalar
factor gives the trace-free assertion.
\end{proof}

\section{The nilpotent cone and the scaling action}\label{sec:general-nilpotent}

Let $X=\mathbb P^1$, $T=\mathcal O_X(t)$, and $M=\mathcal M_t(r,d)$,
with Hitchin base $B_{r,t}$. Put $\mathcal N=h^{-1}(0)$ and
$g_{r,t}=1-r+tr(r-1)/2$. Throughout
this section $(r,d)=1$. We take $t\geq1$; the same arguments apply
when $r=1$ and $t=0$. Proposition~\ref{prop:zero-twist} treats the remaining zero-twist cases.
To distinguish the components of the nilpotent cone, we first recover the generic Jordan type of a nilpotent field from its kernel filtration.
Scaling the field relates this filtration to fixed chains. For the chains
of line bundles that index the components by their degree lists, the arrow
divisors give symmetric-product coordinates on the corresponding fixed loci.

\subsection{The kernel filtration}
At a closed point of $\mathcal N$ the characteristic polynomial is
$y^r$. Cayley--Hamilton gives $\Phi^r=0$. Let $\nu$ be the least
positive integer for which $\Phi^\nu=0$. Put
\[
 K_0=0,\qquad K_i=\ker(\Phi^i:E\longrightarrow E\otimes T^i),
 \qquad Q_i=K_i/K_{i-1}\quad(1\leq i\leq\nu).
\]
Each $K_i$ is saturated: its quotient in $E$ embeds in $E\otimes T^i$.
On the smooth curve $X$, both $K_i$ and its quotient are vector
bundles. We have $K_\nu=E$ and $\Phi(K_i)\subset K_{i-1}\otimes T$.
The induced arrows
\begin{equation}\label{eq:nil-kernel-arrows}
 Q_i\longrightarrow Q_{i-1}\otimes T\qquad(2\leq i\leq\nu)
\end{equation}
are injective as sheaf maps. Indeed, a section whose image lies in
$K_{i-2}\otimes T$ is killed by $\Phi^{i-1}$. Their cokernels can
have torsion. In particular, $q_i=\operatorname{rk}Q_i$ satisfy
$q_1\geq\cdots\geq q_\nu>0$ and $\sum_iq_i=r$. Over $\mathbb C(X)$,
$q_i$ counts the Jordan blocks of length at least $i$. Thus the
$q_i$ give the transpose of the generic Jordan partition, independently
of the trivialization of $T$ at the generic point. Equivalently the
spectral module on $y^r=0$ is generically free of rank one precisely
when all $q_i=1$ and $\nu=r$.

Stability gives $\deg K_i<(d/r)\operatorname{rk}K_i$ for
$0<i<\nu$. There are also elementary lower bounds. If $a$ is the
largest summand degree in $E$ and $s_i=\operatorname{rk}K_i$, then
\[
 d-(r-s_i)(a+it)\ \leq\ \deg K_i.
\]
Indeed, $\det(E/K_i)$ maps nontrivially into
$\bigwedge^{r-s_i}(E\otimes T^i)$, whose largest summand degree is
at most $(r-s_i)(a+it)$. The splitting-gap bound gives
$a\leq d/r+(r-1)t/2$ by summing the inequalities for the ordered
summand degrees. Hence only finitely many numerical kernel types occur.
Reconstructing the field from its graded pieces also requires the
extensions defining the filtration and lifts of the arrows.

\subsection{Fixed chains and orbit limits}
Write $u\cdot(E,\Phi)=(E,u\Phi)$ for $u\in\mathbb C^*$. The $j$-th
characteristic coefficient has weight $j$, so every fixed point lies in
$\mathcal N$. The scaling-fixed pairs are precisely those admitting
the structure of a stable chain
\begin{equation}\label{eq:nil-fixed-chain}
 E=\bigoplus_{i=0}^{\ell-1}E_i,\qquad
 \Phi_i:E_i\longrightarrow E_{i+1}\otimes T,
 \qquad E_{\ell}=0.
\end{equation}
Here the $E_i$ displayed in the sum are nonzero. To see this, choose a
scalar $u$ of infinite multiplicative order. At a fixed point there is
an automorphism $f$ of $E$ with $f\Phi=u\Phi f$, suppressing tensor
products with $1_T$. Its characteristic coefficients are global
functions on $X$, hence constant. The generalized eigenspaces of $f$
are subbundles and $\Phi$ takes the $a$-eigensummand into the
$ua$-eigensummand tensored by $T$. Different $u^{\mathbb Z}$-orbits,
a gap in the occurring eigenvalues, or a zero intermediate arrow
would give a direct sum of invariant subbundles, contradicting
stability. Indexing the resulting finite string gives
\eqref{eq:nil-fixed-chain}. Conversely $g(u)|_{E_i}=u^i$ satisfies
$g(u)\Phi g(u)^{-1}=u\Phi$. Two such lifts differ by a scalar
character since a stable pair is simple, so only the common shift of
grading is arbitrary. This is the eigenvalue argument of
\cite[Lemma~4.1]{SimpsonHodge}. For the twisted projective-line
setting see \cite[\S9]{Rayan} and \cite[\S2]{RayanBottom}.

Stability of a graded chain can be tested on graded subchains. In
fact, filter any invariant subsheaf by intersection with the tails
$\bigoplus_{i\geq j}E_i$. Its associated graded gives a subchain of
the same rank and degree. Saturating each summand preserves the
subchain condition and can only increase the degree.

For every $x\in M$, the orbit map $u\mapsto u\cdot x$ has a unique
extension across $u=0$. On the base its extension is the polynomial
map $u\mapsto (u^j h_j(x))_j$; the valuative criterion for the proper
morphism $h$ extends the lift across the missing point of the smooth
parameter curve. Equivariance and uniqueness make the limit fixed.
The fixed locus is closed in the projective nilpotent cone. These two
properties make the smooth quasi-projective variety $M$ semiprojective.
An orbit has a limit as $u\to\infty$ exactly when $h(x)=0$: positive
weights force this condition on the base, and properness of $\mathcal N$ gives sufficiency. Thus the reduced nilpotent cone is the core
of this action. For each connected component $F$ of the fixed locus,
write $M_F^+$ and $M_F^-$ for the loci with limit in $F$ at zero and
at infinity, respectively. The Bia\l ynicki--Birula theorem gives
locally closed affine-space fibrations over $F$, with
\[
 M=\coprod_F M_F^+,\qquad \mathcal N_{\rm red}=\coprod_F M_F^-.
\]
Each $F$ is smooth and projective, and there are finitely many such
components because the fixed locus is of finite type. The core is a
deformation retract of $M$ in the complex topology
\cite[\S1.2 and Corollary~1.3.6]{HRVCore}.

\subsection{Dimensions and irreducible components}
For a fixed chain write $r_i=\operatorname{rk} E_i$ and
$U_k=\bigoplus_i\mathcal H om(E_i,E_{i+k})$, interpreting out-of-range
summands as zero. The deformation complex decomposes into
\[
 C_k^\bullet=\bigl[\,U_k\xrightarrow{[\Phi,\,\cdot\,]}
                         U_{k+1}\otimes T\,\bigr].
\]
The tangent summand $\mathbb H^1(C_k^\bullet)$ has scaling weight
$-k$. Indeed, after multiplying the field by $u$, identify the
resulting pair with the original one by $g(u)^{-1}$. The conjugation
factor on $U_k$ is $u^{-k}$, and the extra $u$ in a varying field
cancels the extra $u^{-1}$ on $U_{k+1}$. The zero weight is tangent
to $F$; the negative weights are tangent to the fibres of $M_F^-\to F$.

\begin{proposition}[Dimension of a repelling stratum]\label{prop:nil-repelling-dim}
For every connected fixed component $F$,
\begin{align}
 \dim M_F^-
 &=1+t\sum_{i<j}r_i r_j-\sum_i r_i^2 \nonumber\\
 &=g_{r,t}-\frac{t+2}{2}\sum_i r_i(r_i-1).
 \label{eq:nil-repelling-dim}
\end{align}
In particular equality with $g_{r,t}$ holds precisely for chains
of line bundles. This recovers the maximal-dimension criterion for
Morse sets proved in
\cite[Proposition~4.9]{RayanThesis}.
\end{proposition}
\begin{proof}
Simplicity gives $\mathbb H^0(C_k^\bullet)=0$ except for the scalars
at $k=0$. By Serre duality the dual of the full obstruction group
is the space of Higgs morphisms from the stable pair to its tensor
product with $K_X\otimes T^{-1}=\mathcal O(-2-t)$. The latter has
strictly smaller slope, so all $\mathbb H^2(C_k^\bullet)$ vanish.
Summing the tangent dimensions over $k\geq0$ gives
\[
 \dim M_F^-=1+\sum_{k\geq0}
       \bigl(\chi(U_{k+1}\otimes T)-\chi(U_k)\bigr)
     =1-\chi(U_0)+t\sum_{k\geq1}\operatorname{rk} U_k.
\]
Since $U_0=\bigoplus_i\mathcal E nd(E_i)$ has degree zero and $X$
has genus zero, $\chi(U_0)=\sum_i r_i^2$. This proves both equalities.
\end{proof}

\begin{theorem}[Components of the reduced nilpotent cone]\label{thm:nil-components-general}
The irreducible components of $\mathcal N_{\rm red}$ are the closures
of the repelling strata of stable line-bundle chains. They all have
dimension $g_{r,t}$. Their indexing set consists of the ordered
integer lists $(e_0,\ldots,e_{r-1})$ satisfying
\begin{equation}\label{eq:nil-line-chain-conditions}
 \sum_i e_i=d,\qquad b_i:=t+e_{i+1}-e_i\geq0\ (0\leq i<r-1),
 \qquad \frac{\sum_{i=j}^{r-1}e_i}{r-j}<\frac dr\ (1\leq j<r).
\end{equation}
For fixed $r$, $d$, and $t$, the splitting-gap bound allows only finitely
many nondecreasing lists of summand degrees. Each list has only finitely
many permutations. For each list the connected fixed component is
\begin{equation}\label{eq:nil-line-chain-products}
                 F_{\mathbf e}\simeq
       \prod_{i=0}^{r-2}\operatorname{Sym}^{b_i}(\mathbb P^1)
       \simeq\prod_{i=0}^{r-2}\mathbb P^{b_i}.
\end{equation}
\end{theorem}
\begin{proof}
The $\dim B_{r,t}$ coordinate equations of $h=0$ inside the smooth
space $M$ give every component dimension at least
$\dim M-\dim B_{r,t}=g_{r,t}$ by the height theorem. The finite
stratification and \eqref{eq:nil-repelling-dim} give the reverse
bound, so the nilpotent cone is equidimensional. Each $M_F^-$ is an
affine-space bundle over a smooth connected variety and is therefore
irreducible. The finitely many stratum closures cover the reduced nilpotent cone,
so every irreducible component must equal one of those closures.
Conversely, a stratum of dimension
$g_{r,t}$ is open in its closure, which must be a component.
Two such strata cannot be dense in the same component because they
are disjoint.

For comparison, Bai and Fang prove the maximal-dimension criterion and deduce generic regularity of all components for a base curve of genus $g_X\geq2$ and a twist of degree $\ell>2g_X-2$ \cite[Proposition~2.2, its proof, and Corollary~2.3]{BaiFang}. Subtracting their stratum dimension from their fibre dimension gives $(\ell+2-2g_X)\sum_i\binom{r_i}{2}$. Proposition~\ref{prop:nil-repelling-dim} proves the genus-zero formula directly with $\ell=t$.

On $\mathbb P^1$ a line chain of degrees $e_i$ is specified by nonzero sections
$s_i\in H^0(\mathcal O(b_i))$. Over the function field its field is
a single Jordan block. The invariant subspace of any given dimension
is unique: it is an ideal in $\mathbb C(X)[y]/(y^r)$. The saturated
invariant subbundles are consequently exactly the tails. This gives
\eqref{eq:nil-line-chain-conditions}. Changes of basis in the line
summands rescale the $s_i$ independently; the common scalar acts
trivially. Each arrow is therefore specified by its effective divisor
of zeros. This gives \eqref{eq:nil-line-chain-products} on points.
In families the quotient by the rescalings defines a morphism from the
product of projective spaces to the fixed locus. One may choose local
representatives for the sections, since rescaling any one arrow leaves
the isomorphism class of the chain unchanged. Its differential is an
isomorphism onto the zero-weight tangent space. Indeed,
$U_0=\mathcal O^r$ has $H^1=0$, and $[\Phi,\cdot]$ takes a tuple of
scalars to successive differences times $s_i$. Thus
$\mathbb H^1(C_0^\bullet)\simeq
\bigoplus_i \bigl(H^0(\mathcal O(b_i))/\langle s_i\rangle\bigr)$ after choosing
the representatives $s_i$. Both source and fixed locus are smooth, so
the morphism is \'etale. It is proper and injective
on geometric points, by uniqueness of the normalized grading, so it
identifies its source with a connected fixed component.
\end{proof}

The kernel filtration also determines the limit under scaling, as in the higher-genus description of Gothen and Z\'u\~niga-Rojas \cite{GothenZuniga}. On $X$, the repelling stratum of $F_{\mathbf e}$ consists precisely of the generically regular
nilpotent fields for which $\deg Q_i=e_{r-i}$ in the kernel
filtration. Indeed, within $\mathcal N_{\rm red}$ the condition
$\Phi^{r-1}=0$ defines a closed subset preserved by scaling. No
point in this subset can flow to $F_{\mathbf e}$, where the
composite of the $r-1$ nonzero arrows is nonzero. Conversely, for any generically
regular nilpotent pair the $Q_i$ are lines. With $v=u^{-1}$, form
the Rees bundle
\[
 \mathcal R=\sum_{i=1}^r v^{i-1}K_i[v]\ \subset\ E[v,v^{-1}].
\]
Local splittings of the filtration exhibit $\mathcal R$ as a vector
bundle with special fibre $\bigoplus_i Q_i$. The field $v^{-1}\Phi$
preserves $\mathcal R$ up to twist and specializes to the arrows
\eqref{eq:nil-kernel-arrows}. The invariant tails of the special
chain have the ranks and degrees of the $K_i$, so stability of the
original pair makes the special pair stable. Over $v\ne0$ the family
is $(E,v^{-1}\Phi)$. Uniqueness of its limit therefore identifies the
graded summands in reverse order with $Q_r,\ldots,Q_1$, as asserted. Thus a general point of each component represents a module
that is free of rank one at the generic point of the $r$-fold zero section. For $r>1$ this zero section with its multiplicity is a primitive multiple curve, and such a spectral sheaf is a generalized line bundle in the sense of \cite{Savarese}.

For $r>1$ and $d=qr+s$, $0<s<r$, one admissible list has $s$ copies
of $q+1$ followed by $r-s$ copies of $q$. It has arrow degrees $t$
except for one degree $t-1$. Even this single component thus exhibits
symmetric products in every coprime rank. When $r=1$, the empty product
is a point. For each degree list, \eqref{eq:nil-line-chain-products}
also determines the dimension of the affine fibre of
$M^-_{F_{\mathbf e}}\to F_{\mathbf e}$ as
$g_{r,t}-\sum_{i=0}^{r-2} b_i$. Computing the scheme multiplicity
along a component requires further local information.

The same weights give a cohomological formula. If
$n_F^-=\sum_{k>0}\dim\mathbb H^1(C_k^\bullet)$ and $P_Y(z)=\sum_{j\geq0}\dim_{\mathbb Q} H^j(Y,\mathbb Q)\,z^j$
is the ordinary rational Poincar\'e polynomial, then
\[
                  P_M(z)=\sum_F z^{2n_F^-}P_F(z)
\]
by \cite[Theorem~1.3.7]{HRVCore}. Fixed components with higher-rank
summands also contribute to this sum.

\subsection{Counting the components}\label{sec:nil-count}
To count the components in Theorem~\ref{thm:nil-components-general}, we first replace the stability inequalities on the ordered degrees by the choice of a cyclic representative. The remaining count is a congruence on nonnegative integers. Write
$\mu_{\rm ar}$ for the arithmetic M\"obius function.
\begin{corollary}\label{cor:nil-component-count}
For $t\geq1$ and $(r,d)=1$, the number of irreducible components of
$\mathcal N_{\rm red}$ is independent of $d$ and equals
\begin{equation}\label{eq:nil-component-count}
 N_{r,t}=\frac{1}{(t+1)r^2}\sum_{a\mid r}
 \mu_{\rm ar}(r/a)(-1)^{t(r-a)}\binom{(t+1)a}{a}.
\end{equation}
It is also the top Betti number $\dim H^{2g_{r,t}}(M,\mathbb Q)$.
\end{corollary}
\begin{proof}
For $r=1$ both assertions are immediate. Suppose $r>1$. Read the
indices of an integer tuple $(e_i)$ cyclically and impose
$w_i=t+e_{i+1}-e_i\geq0$ for all $i$, together with $\sum_i e_i=d$.
Every stable list already satisfies the new closing inequality, since
its first term exceeds $d/r$ and its last lies below $d/r$.
The tail inequalities in \eqref{eq:nil-line-chain-conditions} say
that every proper initial sum of the integers $re_i-d$ is positive.
Write $S_j=\sum_{i=0}^{j-1}(re_i-d)$ for $0\leq j<r$.
Since $S_j\equiv-jd\pmod r$, these partial sums are distinct.
If $S_j$ is the minimum, the rotation beginning with $e_j$ is
the unique one with all proper partial sums positive.
Every orbit has $r$ elements, since a shorter period would make the
number of repetitions a common divisor of $r$ and $d$.

The cyclic differences $w_i$ have sum $rt$. Solving successively for
the $e_i$ recovers a unique integer list with sum $d$ exactly when
\[
 \sum_{i=0}^{r-1}(r-1-i)w_i\equiv c:=d+t\binom r2\pmod r.
\]
Apply the roots-of-unity filter to this congruence and divide by the
orbit size. With $[x^b]$ denoting coefficient extraction this gives
\[
 N_{r,t}=\frac1{r^2}\sum_{\eta^r=1}\eta^{-c}[x^{rt}]
       \prod_{j=0}^{r-1}(1-\eta^jx)^{-1}.
\]
If $\eta$ has order $m$ and $a=r/m$, the product is
$(1-x^m)^{-a}$ and its indicated coefficient is
$\binom{(t+1)a-1}{a-1}=\binom{(t+1)a}{a}/(t+1)$.
Also $\eta^{\binom r2}=\prod_{j=0}^{r-1}\eta^j=(-1)^{r-a}$.
Since $(d,m)=1$, the sum of $\eta^{-d}$ over primitive $m$-th roots
equals $\mu_{\rm ar}(m)$ by M\"obius inversion. This proves
\eqref{eq:nil-component-count}. Finally, the highest degree contributed
by $F$ in the cohomological formula above is $2\dim M_F^-$, with
coefficient one because $F$ is connected, smooth, and projective.
The dimension comparison proves the Betti-number assertion.
\end{proof}

Reineke's set $H_{r,d}$ for $m=t+1$ consists of the degree lists
in \eqref{eq:nil-line-chain-conditions}. The strict tail inequalities
are equivalent to strict inequalities in the opposite direction on
proper prefixes, and coprimality excludes equality. Reineke identifies
the cardinality of this set with the numerical Donaldson--Thomas invariant
of the $m$-loop quiver \cite[Theorem~7.1]{Reineke}. The divisor sum
\eqref{eq:nil-component-count} also follows from the Euler product in
\cite[p.~960]{ReinekeEarlier} with $N=t$ and $b=-1$, using the sign
convention of \cite[Definition~3.1]{Reineke}.\footnote{In the sum
over $d\mid n$ in \cite[Theorem~3.2]{Reineke}, the binomial should
read $\binom{md-1}{d-1}$. On page~15 of \cite{RayanCombinatorics},
the factor $(-1)^{tr+1}$ converts the printed $\Omega(r,t)$ into
the positive top Betti number.}

The first values of $N_{r,t}$ are as follows.
\begin{center}
\begin{tabular}{c@{\qquad}rrrr}
Rank $r$ & $t=1$ & $t=2$ & $t=3$ & $t=4$ \\
\midrule
2 & 1 & 1 & 2 & 2 \\
3 & 1 & 3 & 6 & 10 \\
4 & 2 & 10 & 28 & 60 \\
5 & 5 & 40 & 155 & 425 \\
6 & 13 & 171 & 936 & 3296 \\
\end{tabular}
\end{center}

\subsection{The Poincar\'e polynomial in coprime degree}\label{sec:poincare-all-ranks}

The line-bundle chains account for the top Betti number. For $\mathbb P^1$, Mozgovoy expressed the virtual motive in coprime degree as a sum over moduli spaces of representations of an infinite symmetric quiver \cite[Theorem~1.1]{MozgovoyP1}. To calculate all Betti numbers by a finite sum over partitions, we specialize the counting theorem of Mozgovoy and O'Gorman.

Put $p=t+2$. For a box $s$ of a partition $\lambda$, let $a(s)$ and $\ell(s)$ count the boxes strictly to its right and strictly below it, respectively. With $a=a(s)$ and $\ell=\ell(s)$ inside the product, define
\[
 A_p(x;q,w)=\sum_{\lambda}x^{|\lambda|}
 \prod_{s\in\lambda}
 \frac{(-q^a w^\ell)^p}{(q^a-w^{\ell+1})(q^{a+1}-w^\ell)} .
\]
The empty partition contributes $1$. Define the plethystic logarithm and its normalized coefficients by
\begin{align*}
 \operatorname{Log} A_p(x;q,w)
   &=\sum_{k\geq1}\frac{\mu_{\rm ar}(k)}{k}
       \log A_p(x^k;q^k,w^k),\\
 F_{r,p}(q,w)&=(q-1)(1-w)[x^r]\operatorname{Log} A_p(x;q,w).
\end{align*}
Here $\log$ is the ordinary formal logarithm. To compute $F_{r,p}$ one needs only partitions of size at most $r$. The coefficient is a polynomial in $q$ and $w$ by \cite[Theorem~1.1]{MozgovoyOGorman}, so the specialization $w=1$ is taken after the coefficient has been formed.

\begin{corollary}[Ordinary Betti numbers in all ranks]\label{cor:all-betti}
For $t>0$ and $\gcd(r,d)=1$, the ordinary rational Poincar\'e polynomial is
\begin{equation}\label{eq:poincare-partitions}
 P_{\mathcal M_t(r,d)}(z)=(-1)^{pr}z^{2g_{r,t}}F_{r,p}(z^{-2},1).
\end{equation}
In particular the odd Betti numbers vanish, and every Betti number is independent of the choice of coprime degree.
\end{corollary}

\begin{proof}
Use the model of the moduli space over finite fields defined by the split projective line and $\mathcal O(t)$. After inverting finitely many primes, this model is a spread of the complex moduli space. In coprime degree the formula of Mozgovoy and O'Gorman counts its points over every finite extension of each residue field \cite[Theorem~1.1]{MozgovoyOGorman}. In genus zero their formula reads
\[
 C_{r,t}(q)=(-1)^{pr}q^{-r^2+p\binom{r+1}{2}}F_{r,p}(q,1).
\]
It follows from Katz's polynomial-count theorem that the compactly supported Hodge--Deligne polynomial is $E_c(u,v)=C_{r,t}(uv)$ \cite[Theorem~2.1.8]{HRVKatz}. The complex moduli space is smooth and semiprojective, so its cohomology is pure \cite[Corollary~1.3.2]{HRVCore}. By duality the compactly supported cohomology is pure as well. In bidegree $(i,j)$, only cohomological degree $i+j$ can therefore contribute to $E_c$. Since $E_c$ depends only on $uv$, all off-diagonal Hodge numbers vanish. Poincar\'e duality in complex dimension $D=1+tr^2$ now gives $P_M(z)=z^{2D}C_{r,t}(z^{-2})$. Substitution yields \eqref{eq:poincare-partitions} because $D+r^2-p\binom{r+1}{2}=g_{r,t}$.
\end{proof}

For example, with $r=3$ and $t=2$ the partitions through size three give $F_{3,4}(q,1)=q^4+q^3+3q^2+4q+3$. Thus in both coprime residue classes modulo three,
\[
 P_{\mathcal M_2(3,d)}(z)=1+z^2+3z^4+4z^6+3z^8.
\]
This recovers the co-Higgs calculation in \cite[Theorem~4.11]{RayanThesis}. Its leading coefficient counts the three components of the nilpotent cone in the preceding table. Rank five gives a degree comparison beyond tensoring by line bundles and dualizing. At twist one, degrees one and two lie in distinct orbits under these operations, yet the partition formula gives
\[
 P_{\mathcal M_1(5,1)}(z)=P_{\mathcal M_1(5,2)}(z)
 =1+z^2+3z^4+5z^6+7z^8+9z^{10}+5z^{12}.
\]
After dualizing, this recovers the author's Morse calculations in degrees $-1$ and $-2$ \cite[\S4.7.2, p.~102]{RayanThesis}. In rank two, Section~\ref{sec:ranktwo-specializations} gives a direct computation for every positive twist.

At $t=0$, Proposition~\ref{prop:zero-twist} gives $P_{\mathcal M_0(r,d)}(z)=1$ if $r\mid d$ and $0$ otherwise. For $r>1$ all coprime degrees therefore give the empty space. In positive twist and noncoprime degree, the counting theorem gives degree-independent Donaldson--Thomas invariants. The passage from those invariants to the ordinary cohomology in Corollary~\ref{cor:all-betti} uses coprimality.

\section{Cyclic sections and symmetric products in arbitrary rank}
\label{sec:cyclic-arbitrary-rank}

Let $X=\mathbb P^1$, $T=\mathcal O_X(t)$, $r\geq1$, and $t\geq0$.
Let $\mathcal S\to B_{r,t}$ denote the family of spectral curves and
$\pi$ their finite map to $X$, with the base factor understood in
families. Put
\[
  \delta=\frac{tr(r-1)}2,\qquad g=1-r+\delta,\qquad e=d+\delta.
\]
Here $g$ is the arithmetic genus. The statements about smooth integral
spectra apply whenever such curves exist. Choose an integer $k$ with
$n=e-rk\geq0$. On a spectral sheaf,
$(k)$ denotes tensor product with $\pi^*\mathcal O_X(k)$.

The link with symmetric products is a choice of section. On a smooth
integral spectral curve a nonzero section of a line bundle determines
an effective divisor. On an arbitrary spectral curve one can recover a
finite subscheme from a section provided it generates the spectral
module away from finitely many points.

\subsection{The relative Hilbert scheme on the whole base}

For a pair $(E,\Phi)$ and a section $v$ of $E(-k)$, call $v$
\emph{generically cyclic} if its powers under the field span $E(-k)$
at the generic point of $X$. A trivialization of $T$ there identifies
these powers with $v,\Phi v,\ldots,\Phi^{r-1}v$. Equivalently, the
spectral-algebra map $1\mapsto v$ is generically an isomorphism.
In a family over $U$ this condition is imposed on each geometric fibre.
Write $p:X\times U\to U$ for the projection. A projective cyclic
section consists of a line bundle $J$ on $U$ and a map
$p^*J\to E(-k)$ whose local generators are generically cyclic.
We identify isomorphic data and simultaneous twists
$(E,J)\mapsto(E\otimes p^*L,J\otimes L)$ by a line bundle $L$ on $U$.
Equivalently, tensoring with $J^{-1}$ on the base gives a normalized
pair with a specified cyclic section vector. This description applies
also when the dimension of the space of sections jumps.

\begin{theorem}\label{thm:cyclic-hilb}
The relative scheme $\operatorname{Hilb}^{n}(\mathcal S/B_{r,t})$
represents the functor of such equivalence classes of pairs of rank
$r$ and degree $d$ with a projective generically cyclic section of
$E(-k)$. Its stable open has a forgetful map
to the stable Hitchin moduli space. The scheme fibre over a stable
pair is the open locus
\[
   \{[v]\in\mathbb P H^0(X,E(-k)):v\text{ is generically cyclic}\}.
\]
The spectral module of the pair associated to $Z\subset S_a$ is
$\mathcal H om_{S_a}(\mathcal I_Z,\mathcal O_{S_a})(k)$.
\end{theorem}

\begin{proof}
After an arbitrary base change, the spectral algebra on the product
of $X$ with the parameter scheme is
$\mathcal A=\bigoplus_{j=0}^{r-1}T^{-j}$. Projection onto the last
summand defines a perfect pairing
\[
 \mathcal A\otimes\mathcal A\longrightarrow T^{-(r-1)},\qquad
                   (u,v)\longmapsto (uv)_{r-1}.
\]
In the basis $1,y,\ldots,y^{r-1}$ its entries are zero below total
exponent $r-1$ and one on the antidiagonal. Its determinant is a unit
for every characteristic polynomial. If
$N^\dagger=\mathcal H om_{\mathcal A}(N,\mathcal A)$, adjunction gives
\begin{equation}\label{eq:cyclic-dual}
 N^\dagger\simeq\mathcal H om_{\mathcal O_{X\times U}}(N,T^{-(r-1)})
\end{equation}
with the induced $\mathcal A$-action and $T$ pulled back from $X$.
On modules locally free over $X\times U$ this dual commutes with
base change in $U$ and is involutive.

For a finite flat relative subscheme $Z$ of length $n$, its pushed
forward ideal $I\subset\mathcal A$ is flat over the parameter scheme,
commutes with base change, and is locally free of rank $r$ on the
product with $X$. Indeed its quotient is flat over the parameters
and its geometric-fibre kernels are torsion-free on the smooth $X$.
The fibrewise flatness criterion gives the assertion. On each fibre
$\deg I=-\delta-n$, and \eqref{eq:cyclic-dual} gives
$\deg I^\dagger=n-\delta$. Thus $E=I^\dagger(k)$ has degree $d$.
Dualizing the inclusion gives $\mathcal A\to I^\dagger$ with a
generically cyclic section. Off the support of $Z$ the section
identifies the module with the regular representation, so its field
has the prescribed characteristic polynomial. This remains valid over
nonreduced parameter schemes: the determinant of $I\to\mathcal A$
is fibrewise a nonzerodivisor, and its nonvanishing locus is
schematically dense on the product with $X$.

Conversely, write $E$ for the normalized bundle after tensoring with
$p^*J^{-1}$. Its section gives $s:\mathcal A\to E(-k)$.
Both $s$ and $s^\dagger$ are injections
on each geometric fibre as morphisms of rank-$r$ vector bundles on
$X$. The fibrewise flatness criterion for a map between parameter-flat modules shows that $s^\dagger$ is injective on the total space and that its cokernel is flat over the parameters. Its image is an ideal of $\mathcal A$ by $\mathcal A$-linearity. The corresponding
closed subscheme of the spectral curve is proper and quasi-finite over
$U$, hence finite. Its geometric fibres have length
$\deg\mathcal A-\deg\big((E(-k))^\dagger\big)=n$.
It therefore defines a point of the relative Hilbert scheme. An
automorphism of the normalized pair fixing the section is the identity,
since it fixes the image of $s$ on the schematically dense open set
where $s$ is invertible. Biduality recovers the normalized pair and
its section from the ideal, and all the constructions commute with
base change.

Stability is open in families of twisted pairs \cite{Nitsure}. At a
fixed stable pair its automorphisms are scalars, acting trivially on
projective sections. The fibre description holds scheme-theoretically:
on projective section space cyclicity means that the determinant of
the universal cyclic map does not vanish identically on $X$.
These constructions can be made on the stable stack and descend
after scalar rigidification; no universal bundle on the entire
coarse moduli space is needed.
\end{proof}

On integral spectral curves the underlying dual-ideal construction
is the classical Abel map for integral Gorenstein curves; see
\cite[Prop.~4.6]{Groechenig} for the positive-degree convention.
Here the monogenic pairing explains precisely which data the same
construction retains on reducible curves and on curves with
nilpotents.

The cyclicity test is explicit in matrix coordinates. The determinant
of the map $\mathcal A\to E(-k)$ is the section
\[
 \Delta_{\Phi,v}=v\wedge\Phi v\wedge\cdots\wedge\Phi^{r-1}v
 \ \in\ H^0\!\left(X,\det(E)\otimes\mathcal O_X(-rk)
                         \otimes T^{r(r-1)/2}\right).
\]
It is a binary form of degree $n$, defined up to scale when only
$[v]$ is chosen. Its being nonzero is equivalent to cyclicity.
Its zero divisor is cut out by the zeroth Fitting ideal of
$\pi_*\mathcal O_Z$: the square presentation is $s^\dagger$, whose
determinant agrees with that of $s$ up to a local unit. In particular
the divisor records lengths on the base even at ramification points.
As $k$ varies, the images of the stable opens exhaust precisely the
stable pairs whose generic operator has minimal polynomial of degree $r$.
Indeed this is the cyclic-vector criterion over $\mathbb C(X)$.
A rational cyclic vector becomes a regular section after twisting
by an effective divisor containing its poles, and every such twist
on $X$ is a power of $\mathcal O_X(1)$.

\subsection{Smooth fibres and the choice of degree}

\begin{proposition}\label{prop:allrank-abel}
Fix a smooth integral spectral curve $S$. Under the spectral
correspondence the forgetful map is
\[
 \operatorname{Sym}^n S\longrightarrow\operatorname{Pic}^e(S),
 \qquad D\longmapsto \mathcal O_S(D)(k).
\]
For $0\le n\le g$ it is a semismall, proper, and birational morphism
from the smooth variety $\operatorname{Sym}^n S$ onto the translated
effective locus $W_n(S)(k)$, with its reduced structure. For $n\ge g$
it is surjective with generic fibre $\mathbb P^{n-g}$. If
$n\ge 2g-1$, it is a projective bundle of relative dimension $n-g$.
\end{proposition}

\begin{proof}
Every length-$n$ subscheme on $S$ is a Cartier divisor.
Every spectral line is stable as a pair since the generic algebra is
a field. Every nonzero section of its twist is cyclic, so the fibre
over $M(k)$ is the complete system $\mathbb P H^0(S,M)$.
For $n\le g$, choose $n$ general points successively imposing
independent conditions on $H^0(K_S)$: whenever some differential
remains, choose the next point away from its zeros. Riemann--Roch
then gives $h^0(\mathcal O(D))=1$ for a general $D$; thus the proper
Abel map is birational onto its $n$-dimensional image.

To see semismallness, consider the locus where $h^0(M)=a+1$, with
$a\ge1$. On its reduced smooth part all sections lift along tangent
vectors, by cohomology and base change. The cup product therefore
annihilates these vectors, so the codimension in $\operatorname{Pic}^n(S)$
is at least the rank of
\[
 H^0(M)\otimes H^0(K_S\otimes M^{-1})\longrightarrow H^0(K_S)
\]
by Serre duality. Both factors are nonzero. For spaces of sections
of dimensions $u,v$, the product space has dimension at least
$u+v-1$: take bases with strictly increasing orders at one smooth
point, use all products of the first element of the first basis
with the second basis, and then multiply each remaining element of the
first basis by the last element of the second. Their orders are
distinct. Riemann--Roch now gives the codimension bound
$g-n+2a$ in the Picard variety, or $2a$ in $W_n$. This is the
semismall inequality for the $\mathbb P^a$ fibres. The argument
applies at a general smooth point of each component of each exact
section locus.

For $n\ge g$, Riemann--Roch supplies a section of every $M$;
generically $h^1(M)=0$ because the effective locus in degree
$2g-2-n<g$ is proper or empty. For $n\ge2g-1$ this vanishing holds
for all $M$. In that range a Poincar\'e bundle normalized at a point of $S$ has
locally free direct image of rank $n-g+1$ on $\operatorname{Pic}^n(S)$.
Projectivizing its lines gives the asserted projective bundle.
\end{proof}

On a smooth integral fibre, the congruence $n\equiv e\pmod r$ is
intrinsic to twists pulled back from $X$. The smallest such $n\ge g$
is $g+s$, where
$0\le s<r$ and $s\equiv d-1\pmod r$. Thus degree $g$ is available
exactly when $d\equiv1\pmod r$. For $s>0$ the normalized surjection
has positive-dimensional generic fibre, and so is not semismall.
For a pair of splitting type $(d_1,\ldots,d_r)$ on a smooth integral
fibre, the complete-system fibre has dimension
$\sum_i\max\{0,d_i-k+1\}-1$ when this number is nonnegative.

\subsection{The blow-up defined by spaces of sections}
There is a global birational model obtained by retaining the space of
sections that a general pair carries. Let $t>0$ and $\gcd(r,d)=1$.
Choose the unique $k\in\mathbb Z$ for which
\[
 q=\chi(X,E(-k))=d+r-rk\ \in\ \{1,\ldots,r\}.
\]
On $\mathcal M=\mathcal M_t(r,d)$ consider pairs equipped with a
$q$-dimensional subspace of $H^0(X,E(-k))$. In families this means a
rank-$q$ bundle of sections on the parameter scheme whose map to
sections on each geometric fibre is injective. Denote the resulting
relative parameter space by $G$. On the open set where $h^1(E(-k))=0$
the subspace is uniquely determined. This open contains the balanced
splitting stratum. Write $G_{\rm main}$ for the reduced closure in $G$
of this unique choice.

\begin{theorem}\label{thm:global-section-model}
Let $p:X\times\mathcal M\to\mathcal M$ be projection, using a local
universal bundle $E$ to define
$\mathcal I=\operatorname{Fitt}_0(R^1p_*E(-k))$.
Then $\mathcal I$ descends to $\mathcal M$, and
\[
                G_{\rm main}\simeq\operatorname{Bl}_{\mathcal I}\mathcal M .
\]
In particular the restricted morphism $G_{\rm main}\to\mathcal M$ is projective and birational.
When $q=1$, equivalently $d\equiv1\pmod r$, one has $G=G_{\rm main}$
scheme-theoretically. In this case the morphism is semismall and its
source over the smooth integral spectral locus is the relative
symmetric product of degree $g$.
\end{theorem}

\begin{proof}
Work on a connected \'etale chart carrying a universal bundle and write
$Rp_*E(-k)=[V\xrightarrow{A}W]$ in degrees zero and one, with
$\operatorname{rk}W=b$ and $\operatorname{rk}V=b+q$. Inside
$\operatorname{Gr}(q,V)$ the scheme $G$ is defined by the vanishing of
$A$ on the tautological subbundle. This represents the stated family
condition by cohomology and base change for the complex. Changing a
universal bundle by a line from the base tensors the section subspaces
by that line and preserves the Fitting ideal, so both constructions
descend. Where $A$ is surjective, the Pl\"ucker coordinates of
$\ker A$ are its signed maximal minors, in local frames. The same minors generate $\mathcal I$ on the entire chart. The closure of the graph of the map to the Pl\"ucker
projective space is the blow-up of this ideal, since the Rees algebra
of the minors gives the homogeneous coordinate algebra of the graph closure.
The graph already lies in the closed Grassmannian incidence scheme.
These local identifications agree on the dense open graph and glue.

Now suppose $q=1$. On a splitting stratum write
$m=h^1(E(-k))=h^0(E(-k))-1$. Over each point of this stratum the fibre of $G$ is $\mathbb P^m$.
The codimension $c_t$ of this stratum in $\mathcal M$
(Proposition~\ref{prop:global-splitting-codimension}) is also its
codimension on a general smooth spectral fibre, where every admissible
type occurs \cite[Theorem~1.5]{LV}. On that fibre the spectral line
after twisting down has degree $g$, so
Proposition~\ref{prop:allrank-abel} gives $c_t\geq 2m$ by semismallness.
The same inequality on $\mathcal M$ gives the global semismall bound.
For $m>0$ the inverse image of the stratum consequently has dimension
at most $\dim\mathcal M-m$. Locally $G$ is cut out by $b$ equations in
the smooth $\mathbb P(V)$ of dimension $\dim\mathcal M+b$.
Thus every component meets the dense open graph, which is irreducible.
The expected codimension makes $G$ a local complete intersection.
It is generically reduced and Cohen--Macaulay, hence reduced.
On smooth integral spectra every nonzero section is generically cyclic,
so Theorem~\ref{thm:cyclic-hilb} identifies $G$ there with the relative
symmetric product.
\end{proof}

Duality gives the corresponding degree-$g$ model when
$d\equiv-1\pmod r$ by applying the construction to the dual pair.
For $q>1$, a general point over a smooth spectrum specifies the
complete linear series of a line bundle of degree $g+q-1$.

Taking the main component is necessary in general. For example, let
$(r,t,d)=(5,2,-1)$. Then $k=0$, $q=4$, and the admissible splitting type
$(-4,-2,0,2,3)$ has $h^0(E)=8$ and $h^1(E)=4$.
By \eqref{eq:global-stratum-codim} its stratum has codimension $15$.
Over each point of this stratum the fibre of $G$ is $\operatorname{Gr}(4,8)$ of
dimension $16$. The inverse image of the stratum therefore has dimension
$\dim\mathcal M+1$, whereas $G_{\rm main}$ has dimension $\dim\mathcal M$.

Even when $q=1$, a boundary section need not be cyclic. The dual of
the rank-three square-zero example below is a stable degree-one pair
with a unique projective section of $E(-1)$ and no cyclic vector.

\subsection{Companions and the limits of cyclic presentations}

\begin{proposition}\label{prop:allrank-companion}
The spectral line $\mathcal O_{S_a}(k)$ gives a companion section of
the Hitchin map in degree $d=rk-\delta$. For $t>0$ this pair is
stable for every $a$, including reducible and nonreduced spectra.
For $t=0$ and $r>1$ it is strictly semistable. In rank one it is
always stable. In the coprime problem the indicated degree occurs
only for $r=1$, or for $r=2$ and $t$ odd.
\end{proposition}

\begin{proof}
The bundle is $\bigoplus_{j=0}^{r-1}\mathcal O(k-jt)$, with
multiplication by $y$ in its standard basis. Over $K=\mathbb C(X)$
any invariant subspace of dimension $s$, $0<s<r$, is an ideal of
$K[y]/(P_a)$. Such an ideal is generated by a monic divisor $u$ of
$P_a$ of degree $r-s$. The polynomials $u,yu,\ldots,y^{s-1}u$ form a
basis whose projection to the coefficients of degrees $r-s,\ldots,r-1$
is triangular with diagonal entries one. Consequently the projection
of any invariant subbundle of rank $s$ onto the corresponding last
$s$ line summands is generically invertible. Taking degrees of
determinants yields
\[
 \mu(F)\leq k-\tfrac{t}{2}(2r-s-1)
           =\mu(E)-\tfrac{t}{2}(r-s).
\]
This proves stability for positive twists. For $t=0$ the bundle is
balanced and a constant companion matrix has a constant eigenline.
Finally $\delta\equiv 0\pmod r$ when $r$ is odd or $t$ is even.
Otherwise $\delta\equiv r/2\pmod r$. The coprime restriction follows.
\end{proof}

In rank three a stable pair may have no generically cyclic section,
and a pair admitting such a section may be unstable. First let $E=\mathcal O^2\oplus
\mathcal O(-1)$ and $t=2$, with
\[
            \Phi(u,v,w)=(0,0,X_0u+X_1v)
\]
in homogeneous coordinates $[X_0:X_1]$ of $X$. A destabilizing
subbundle has degree at least zero and all of its splitting degrees
are at most zero by injection into $E$. It must therefore be a
constant subspace of the first two summands. No nonzero such subspace
is invariant, by linear independence of $X_0,X_1$. The pair is
stable, yet $\Phi^2=0$ prevents a cyclic vector in rank three for
any twist of $E$.

Conversely, for $r=3$ and $t=1$, choose a nonzero linear form $\ell$.
Take the spectrum $y(y-\ell)(y+\ell)=0$ and two distinct points $D$
on its zero sheet away from the point $\ell=0$. They form a Cartier
divisor of degree two. Its spectral line $\mathcal O_S(D)$ gives a
generically cyclic pair of degree $2-3=-1$. The kernel of $y$ on
$\mathcal O_S$ is an $\mathcal O_X(-2)$ on the zero sheet: locally
it is generated by the monic quadratic $y^2-\ell^2$. After twisting
by $D$ it has degree zero, and thus destabilizes the pushforward,
whose slope is $-1/3$. This point of the relative Hilbert scheme is
outside its stable open, even though rank and degree are coprime.

\section{A rank-three example: the universal cubic}\label{sec:rank-three-cubic}

The spectral genus is one for $(r,t)=(2,2)$ and $(3,1)$. In the
second case projection from $q=[0:0:1]$ identifies
$\mathbb P^2\setminus\{q\}$ with $\operatorname{Tot}(\mathcal O_X(1))$.
The base $B_{3,1}$ parametrizes plane cubics avoiding $q$, whose
equations have a unique normalization with coefficient one on $y^3$.
Freiermuth and Trautmann identify the moduli space of stable plane
sheaves with Hilbert polynomial $3m+1$ with the universal cubic
\cite[Corollary~6.4]{FreiermuthTrautmann}. Restricting to cubics
avoiding $q$ gives the family considered here.
Indeed the polarization restricts to $\pi^*\mathcal O_X(1)$, and for
a degree-one pair the spectral sheaf twisted by $(-1)$ has Hilbert
polynomial $\chi(E(m-1))=3m+1$. The following proof gives the
identification directly from splitting types and cyclic sections.

\begin{proposition}\label{prop:rank-three-cubic}
For $r=3$, $t=1$, and $d=1$, the Hitchin moduli space is isomorphic over $B_{3,1}$ to the universal spectral curve
\[
 \mathcal S_{3,1}=
 \{(x,y,a):y^3+a_1(x)y^2+a_2(x)y+a_3(x)=0\}
 \subset\operatorname{Tot}(\mathcal O_X(1))\times B_{3,1}.
\]
A point $P\in S_a$ corresponds to the spectral module
$\mathcal H om_{S_a}(\mathcal I_P,\mathcal O_{S_a})(1)$.
The identification holds over every singular or nonreduced member of
the family. The same description applies to any degree coprime to
three after tensoring and, if necessary, dualizing. The nilpotent cone has equation $y^3=0$, and its unique reduced component has
generic multiplicity three.
\end{proposition}

\begin{proof}
The splitting-gap criterion and total degree one leave only
$E=\mathcal O^{\oplus2}\oplus\mathcal O(1)$. One can see the uniqueness by writing the adjacent gaps as $\epsilon_1,\epsilon_2\in\{0,1\}$: the total degree condition is $3e_1+2\epsilon_1+\epsilon_2=1$, forcing $e_1=0$, $\epsilon_1=0$, and $\epsilon_2=1$. Write $A=\mathcal O(1)$ for the high summand. A stable field cannot preserve $A$. Its component from $A$ to $\mathcal O^{\oplus2}(1)$ is therefore a nonzero constant vector, determining a constant line $V\subset\mathcal O^{\oplus2}$. If the generic cyclic span of $A$ had rank two, it would equal the generic span of $A\oplus V$. Saturation then makes the subbundle $A\oplus V$ invariant; its slope $1/2$ exceeds $\mu(E)=1/3$, contrary to stability. Thus the unique projective section of $E(-1)$ is cyclic.

Conversely, take a point $P\in S_a$ over $x\in X$. The spectral algebra is
$\mathcal A=\mathcal O\oplus\mathcal O(-1)\oplus\mathcal O(-2)$.
The evaluation $\mathcal A\to\mathbb C_x$ sends $1$ to $1$. Global maps from the negative summands to $\mathcal O$ can clear their two evaluation values. Consequently its kernel has splitting
\[
 \pi_*\mathcal I_P\simeq
 \mathcal O(-1)^{\oplus2}\oplus\mathcal O(-2).
\]
The duality of \eqref{eq:cyclic-dual} takes its dual with values in $\mathcal O(-2)$, and tensoring by $\mathcal O(1)$ gives $E=\mathcal O^{\oplus2}\oplus\mathcal O(1)$. The distinguished high-summand section is cyclic by Theorem~\ref{thm:cyclic-hilb}.

Any destabilizing saturated line in this $E$ has degree one and equals $A$. A destabilizing saturated rank-two subbundle has degree at least one; its determinant injects into $\bigwedge^2E=\mathcal O\oplus\mathcal O(1)^{\oplus2}$, so its degree is exactly one. Its splitting is $\mathcal O(1)\oplus\mathcal O$, since every line summand has degree at most one. It therefore contains $A$. Neither subbundle can be invariant when $A$ generates the full generic spectral module. This proves stability for every $P$.

Here $e=4$, $k=1$, and $n=1$. For a family over $U$ let
$p:X\times U\to U$ denote projection. Each fibre has
$h^0(E(-1))=1$ and $h^1(E(-1))=0$. Thus $p_*E(-1)$ is a line
bundle whose formation commutes with base change, and its evaluation
map gives the canonical projective cyclic section in the family.
This construction respects twists by line bundles from $U$ and is
inverse to forgetting the section. Theorem~\ref{thm:cyclic-hilb} and
$\operatorname{Hilb}^1(\mathcal S_{3,1}/B_{3,1})=\mathcal S_{3,1}$
therefore give the asserted isomorphism of schemes. Degree shifts and
duality give the remaining coprime residues. The local ring of the nilpotent cone at the generic point of its reduced curve is
$\mathbb C(X)[y]/(y^3)$ after trivializing $T$ there. It has length three.
\end{proof}

The total space is smooth because varying $a_3$ changes its value at
any prescribed point of $X$. The universal equation therefore has
nonzero differential in a coefficient direction. Its dimension is ten,
as predicted by $D_{3,1}$. Setting $a_1=0$ gives the trace-free
family of dimension eight.

\section{Rank-two specializations}\label{sec:ranktwo-specializations}
\subsection{The hyperelliptic splitting filtration}
\label{sec:rank-two}

In rank two, the summand of higher degree determines a section of the
spectral sheaf after a twist. On a smooth double cover the divisor of
this section recovers the splitting type. The ideal obtained by
dualizing the section gives the corresponding construction on singular
covers and leads to the relative Hilbert scheme below.

Fix $t\geq1$ and normalize the odd degree to one by tensoring with a
line bundle on $X=\mathbb P^1$. Write $\mathcal O(k)=\mathcal O_X(k)$.
By the trace decomposition it suffices to study the trace-free field $A$.
Put $q=-\det A\in H^0(X,\mathcal O(2t))$. Throughout the discussion
of the smooth fibre assume that $q$ has $2t$ distinct zeros on $X$,
including a zero at infinity if one occurs. Write
\[
  \pi:S=\{y^2=q\}\subset\operatorname{Tot}(\mathcal O(t))\longrightarrow X,
  \qquad H=\pi^*\mathcal O(1),\qquad g=t-1 .
\]
Here $y$ is the tautological section of $\pi^*\mathcal O(t)$. The
finite cover $S$ is smooth and connected, and Riemann--Hurwitz gives
its genus $g$. We write $H^j$ for the $j$-th tensor power of $H$.

\subsubsection{The splitting index and its divisors}

Write $E_m=\mathcal O(-m)\oplus\mathcal O(m+1)$ for $m\geq0$.
These are all the splitting types in degree one. In the row convention
the trace-free matrix on $E_m$ has the form
\begin{equation}\label{eq:r2-matrix}
 A=\begin{pmatrix} a& b\\ c&-a\end{pmatrix},
 \qquad
 \begin{aligned}
 a&\in H^0(\mathcal O(t)),\\
 b&\in H^0(\mathcal O(t+2m+1)),\\
 c&\in H^0(\mathcal O(t-2m-1)).
 \end{aligned}
\end{equation}
The pair is stable exactly when $c\neq0$. Indeed, a saturated
destabilizing line has positive degree. Its projection to
$\mathcal O(-m)$ vanishes, so saturation forces it to equal
$\mathcal O(m+1)$. Its invariance is precisely $c=0$.
This argument also applies without the smoothness assumption on $q$.
In particular $0\leq m\leq\lfloor g/2\rfloor$ is necessary.

For a smooth $S$, the spectral correspondence gives $E=\pi_*L$,
with $A$ induced by multiplication by $y$. Here $L$ is a line bundle
and $\deg L+1-g=\chi(E)=3$. Thus the Hitchin fibre is
$\operatorname{Pic}^{t+1}(S)$ \cite[Prop.~3.6 and Rem.~3.8]{BNR}.

For $n\geq0$, let $U_n\subset\operatorname{Sym}^n S$ be the open
locus of divisors $D$ that contain no scheme-theoretic fibre
$\pi^*(x)$. At a ramification point $p$ the forbidden divisor is
$2p$. Repetitions of an unramified point on a single sheet are
allowed. Let $W_n(S)$ be the reduced image of the degree-$n$ Abel
map in $\operatorname{Pic}^n(S)$, with $W_0(S)=\{\mathcal O_S\}$.

\begin{theorem}\label{thm:r2-splitting}
For $0\leq m\leq\lfloor g/2\rfloor$ put $n_m=g-2m$, and let $F_m$
be the locus where $\pi_*L\simeq E_m$, with its reduced structure.
The map
\[
 D\longmapsto H^{m+1}\otimes\mathcal O_S(D)
\]
identifies $U_{n_m}$ with $F_m$. Its extension to
$\operatorname{Sym}^{n_m}S$ maps onto the closure
$Z_m=H^{m+1}\otimes W_{n_m}(S)$. Its dimension is $n_m$.
These closed loci filter $\operatorname{Pic}^{t+1}(S)$, with
$F_m=Z_m\setminus Z_{m+1}$, where the term after the last is empty.
For $L\in F_j$ and $j\geq m$, the fibre of this extended map over $L$
is $\operatorname{Sym}^{j-m}X\simeq\mathbb P^{j-m}$.
\end{theorem}

\begin{proof}
For $L\in F_j$ the projection formula gives, for $m\geq0$,
\begin{equation}\label{eq:r2-sections}
 h^0(S,L\otimes H^{-m-1})
 =h^0(\mathcal O(-j-m-1))+h^0(\mathcal O(j-m))
 =\max\{j-m+1,0\}.
\end{equation}
At $m=j$ the unique section up to scale has a zero divisor $D_j$ of
degree $g-2j$. Its inclusion of $\mathcal O$ in
$\pi_*(L\otimes H^{-j-1})=\mathcal O(-2j-1)\oplus\mathcal O$ is a
direct summand, so its restriction to every length-two fibre is
nonzero. Thus $D_j\in U_{g-2j}$.

Conversely take $D\in U_n$, $n=g-2m$. The canonical section of
$\mathcal O_S(D)$ gives a subbundle $\mathcal O\subset
\pi_*\mathcal O_S(D)$ since it is nonzero on every fibre.
The quotient is a line bundle of degree $n-t$ by Riemann--Roch.
The extension splits because $H^1(X,\mathcal O(t-n))=0$.
Tensoring the resulting splitting by $\mathcal O(m+1)$ gives
$E_m$. This proves the pointwise inverse. It is algebraic on the
reduced stratum: a normalized Poincar\'e bundle, twisted by
$H^{-m-1}$, has one-dimensional spaces of sections there. Cohomology
and base change makes its direct image a line bundle. The evaluation
map gives a relative zero divisor, hence a morphism to
$\operatorname{Sym}^{n}S$ inverse to the displayed Abel map.

By \eqref{eq:r2-sections}, $Z_m$ consists exactly of the $F_j$ for
$j\geq m$. Every section of $L\otimes H^{-m-1}$ for $L\in F_j$
is the unique section at index $j$ multiplied by the pullback of a
section of $\mathcal O(j-m)$. Multiplication is injective and both
spaces have dimension $j-m+1$. Its divisors are exactly
$D_j+\pi^*B$ for $B\in\operatorname{Sym}^{j-m}X$. This proves the
fibre description, including multiplicities at branch points.
Finally $U_n$ is dense in the irreducible $\operatorname{Sym}^n S$:
for $n\geq2$ its complement is the proper image of
$X\times\operatorname{Sym}^{n-2}S$ under addition of a fibre, of
dimension at most $n-1$. For $n=0,1$ it is the whole space.
Properness of the Abel map proves the closure and dimension statements.
\end{proof}

In particular $Z_m$ has codimension $2m$ in the Jacobian torsor.
Equivalently, translating by $H^{-1}$ identifies $Z_m$ with
$W_g^m(S)=\{M\in\operatorname{Pic}^g(S):h^0(M)\geq m+1\}$
as reduced subvarieties, by \eqref{eq:r2-sections} at index zero.
Each proper map $\operatorname{Sym}^{n_m}S\to Z_m$ is a semismall
resolution: it is birational from a smooth variety, and along
$F_j\subseteq Z_m$ the codimension is $2(j-m)$, exactly twice the
fibre dimension. In a fixed smooth Hitchin fibre the closure of $F_m$ therefore consists
of precisely the splitting types $E_j$ with $j\geq m$. At $t=2$ there is a single
stratum, a copy of the elliptic spectral curve, as in the author's
odd-degree co-Higgs construction \cite[\S7]{Rayan}.

\subsubsection{Homogeneous Mumford coordinates}

Fix $m$ and put $n=g-2m$, $\ell=2m+1=t-n$. For $D\in U_n$ the
restriction $\pi|_D$ identifies $D$ with a length-$n$ divisor $B$
on $X$. At an unramified point $P$ of the support of $D$, the map
$\widehat{\mathcal O}_{X,\pi(P)}\to\widehat{\mathcal O}_{S,P}$ is an
isomorphism. The condition $D\in U_n$ excludes the other point of that fibre. At a ramification point the
permitted multiplicity is at most one. Choose a nonzero
$c\in H^0(\mathcal O(n))$ with divisor $B$. The restriction of $y$
to $D$ now defines a section $\bar a$ of $\mathcal O(t)|_B$.
It lifts to $a\in H^0(\mathcal O(t))$ because
$H^1(\mathcal O(t-n))=0$. Since $\bar a^2=q|_B$, there is a
unique $b\in H^0(\mathcal O(t+\ell))$ satisfying
\begin{equation}\label{eq:r2-mumford}
             b c=q-a^2.
\end{equation}
The resulting matrix \eqref{eq:r2-matrix} has characteristic
polynomial $y^2-q$.

To recover $D$ from this matrix, locally write $e_1,e_2$ for frames
of the two summands. Row multiplication gives
$ye_1=ae_1+be_2$ and $ye_2=ce_1-ae_2$. The second frame defines the
distinguished global section of $L\otimes H^{-m-1}$. Locally its
cokernel is generated by $e_1$ with relations $ce_1=0$ and
$(y-a)e_1=0$: indeed the spectral submodule generated by $e_2$ is
the $\mathcal O_X$-span of $e_2$ and $ce_1$. Consequently its
zero scheme is exactly
\[
                  D=\{c=0,\ y=a\}\subset S .
\]
This also fixes the choice of sheet at unramified zeros. All
quantities are sections on $X$, so the construction applies without
choosing an affine chart containing $B$.

The automorphisms of $E_m$ have the form
$G=\left(\begin{smallmatrix}u&v\\0&w\end{smallmatrix}\right)$,
where $u,w\in\mathbb C^*$ and $v\in H^0(\mathcal O(\ell))$.
For the conjugation $A'=GAG^{-1}$ their action is
\begin{equation}\label{eq:r2-gauge}
 c'=\frac wu c,\qquad
 a'=a+\frac vu c,\qquad
 b'=\frac uw b-\frac{2v}{w}a-\frac{v^2}{uw}c .
\end{equation}
The first two expressions realize every change of the scale of $c$
and of the lift of $\bar a$. The third is forced by
\eqref{eq:r2-mumford}. Conversely matrices in the same orbit give
the same divisor. On an affine chart containing $B$ one may therefore
take $c$ monic and $a$ equal to its polynomial remainder modulo $c$;
for $n=0$ take $c=1$ and $a=0$. On overlaps, the sections transform
by their line-bundle transition functions and \eqref{eq:r2-gauge}.
The polynomial identity is the classical Mumford description of
hyperelliptic divisors \cite{Mumford,Beauville}. The degree bounds
and the filtration above record it for every splitting type in the
degree-one twisted Hitchin fibre.

\subsubsection{A quotient over the full trace-free Hitchin base}

The same formulas give equations before specializing $q$. Set
$V_k=H^0(X,\mathcal O(k))$. For the universal effective divisor
$\mathcal B\subset X\times\operatorname{Sym}^n X$, let
$T_k$ be the pushforward of $\mathcal O(k)|_{\mathcal B}$ to
$\operatorname{Sym}^n X\simeq\mathbb P^n$. It is locally free of
rank $n$, since $\mathcal B$ is finite flat of that degree; for
$n=0$ take $T_k=0$. Multiplication of sections on $\mathcal B$
defines a squaring map $T_t\to T_{2t}$ on total spaces.

\begin{proposition}\label{prop:r2-incidence}
The geometric quotient of the stable trace-free matrices on $E_m$
by $\operatorname{Aut}(E_m)$ is the incidence variety
\[
 \mathcal I_m=
 \{(B,s,q):B\in\operatorname{Sym}^n X,\ s\in (T_t)_B,\
          q\in V_{2t},\ q|_B=s^2\}.
\]
The Hitchin morphism in these coordinates is projection to $q$.
The variety $\mathcal I_m$ is smooth and irreducible, of dimension
$3t-2m$.
\end{proposition}

\begin{proof}
The invariant morphism is $A\mapsto(\operatorname{div}c,a|_B,a^2+bc)$.
Locally on $\operatorname{Sym}^n X$ choose a generator $c$ for the
line of equations of $B$ and a splitting of the surjective evaluation
$V_t\otimes\mathcal O\to T_t$. These choices and
\eqref{eq:r2-mumford} produce local sections of the morphism.
Formula \eqref{eq:r2-gauge} identifies each inverse image of such
a chart with its product with $\operatorname{Aut}(E_m)/\mathbb C^*$:
the ratio of two defining equations gives $w/u$, and the difference
of the two lifts divided by $c$ gives $v/u$. This proves the quotient
assertion. Evaluation $V_{2t}\otimes\mathcal O\to T_{2t}$ is likewise
surjective, by $H^1(\mathcal O(2t-n))=0$. Its pullback under squaring
is an affine bundle of relative dimension $2t+1-n$ over the total
space of $T_t$. The asserted dimension is $n+n+(2t+1-n)=3t-2m$.
\end{proof}

In particular the equations $c=0,\ y=s$ on the spectral curve
describe a length-$n$ subscheme projecting isomorphically to $B$
for every characteristic section $q$. In a singular fibre this
formulation uses the coordinate algebra of $B$ and allows
nonreduced subschemes.

\subsection{The quartic and sextic spectral curves}\label{sec:lowtwists}
For reference, on a smooth spectral curve $S_q$ the divisor and line bundle
read off from the matrix are
\begin{equation}\label{eq:low-div}
 D=V(c,y-a),\qquad L=H^{m+1}\otimes\mathcal O_{S_q}(D).
\end{equation}

\subsubsection{Twist two and the universal quartic}
\begin{proposition}\label{prop:quartic-quotient}
For $t=2$ the stable trace-free quotient is isomorphic, over $V_4$, to
\[
 \mathcal S_2=\{(x,y,q)\in\operatorname{Tot}(\mathcal O(2))\times V_4
                    \mid y^2=q(x)\}.
\]
The isomorphism sends a matrix to $(x,a(x),q)$, where $(c)_0=x$.
For squarefree $q$ the identification of its fibre with
$\operatorname{Pic}^3(S_q)$ sends $P$ to $H\otimes\mathcal O_{S_q}(P)$.
\end{proposition}
This is the author's universal spectral curve description
\cite[\S7, equation (7.1)]{Rayan}, translated from degree $-1$ by
tensoring with $\mathcal O(1)$.
\begin{proof}
The bound $2m\leq g=1$ gives $m=0$. This identifies the underlying bundle locally even for families over a nonreduced base. Indeed, $H^1(X,\End E_0)=0$, so cohomology and base change for $\mathcal H om(E_0,E)$ lifts a chosen fibre isomorphism. Its determinant remains invertible on $X$ after shrinking the base. Thus the fixed-bundle quotient describes the whole moduli scheme in this case. In
Proposition~\ref{prop:r2-incidence} the divisor $B$ is a point $x\in X$,
and $s=a(x)$ is a vector in $\mathcal O(2)_x$ satisfying $s^2=q(x)$.
Thus the incidence scheme is precisely $\mathcal S_2$. On a smooth fibre,
\eqref{eq:low-div} with $D=P$ gives the claimed spectral line bundle.
\end{proof}
The nilpotent cone, given by $q=0$, has equation $y^2=0$, with reduced support
the zero section $X$. The total space is smooth since varying $q$ permits
an arbitrary change in $q(x)$.

\subsubsection{Twist three and the canonical pencil}
\begin{proposition}\label{prop:sextic-blowdown}
Let $q\in V_6$ be squarefree, put $S=S_q$, and denote the covering
involution by $\iota$. The map
\[
 \beta:\operatorname{Sym}^2 S\longrightarrow\operatorname{Pic}^4(S),
 \qquad D\longmapsto H\otimes\mathcal O_S(D)
\]
is the blow-up at $H^2=\pi^*\mathcal O(2)$. Its exceptional curve is
$\Gamma=\{\pi^*x:x\in X\}\simeq\mathbb P^1$.
The complement of $\Gamma$ parametrizes precisely the orbit classes of
type $\mathcal O\oplus\mathcal O(1)$. The remaining orbit class has
type $\mathcal O(-1)\oplus\mathcal O(2)$.
\end{proposition}
\begin{proof}
The double cover has genus two and $K_S\simeq H$ by Riemann--Hurwitz
(the ramification divisor is the zero divisor of $y$).
For $L\in\operatorname{Pic}^4(S)$ put $M=L\otimes H^{-1}$. Riemann--Roch
gives $h^0(M)=1+h^0(K_S\otimes M^{-1})$. The last bundle has degree
zero, so $h^0(M)=1$ except when $M=H$, in which case $h^0(M)=2$.
The two sections of $H$ are the pullbacks of sections of $\mathcal O(1)$,
and $|H|=\Gamma$. Away from $H^2$ the proper Abel map has singleton
fibres and is birational. It is an isomorphism there by finiteness and
normality. To compute the self-intersection, pull back $\Gamma$ to
$S\times S$ under the degree-two quotient. Its pullback is the graph of
$\iota$ with multiplicity one at its generic point. The normal bundle
of that graph has degree $\deg T_S=-2$, so $2\Gamma^2=-2$. Contraction
of this smooth rational $(-1)$-curve to a point of the smooth Picard
surface is the inverse of blowing up the point.

Only $m=0,1$ satisfy the stability bound. For $m=0$,
$h^0(M)=h^0(X,E_0(-1))=1$ and the section yields \eqref{eq:low-div}.
For $L=H^2$, the projection formula gives
\[
 \pi_*H^2=\mathcal O(2)\otimes
        (\mathcal O\oplus\mathcal O(-3))
        \simeq\mathcal O(2)\oplus\mathcal O(-1).
\]
Conversely $h^0(E_1(-1))=2$, so this is the only point of that
splitting type. On this last type $c$ is a nonzero constant, hence
diagonal scaling and an upper-right gauge in $V_3$ reduce the matrix
to $\left(\begin{smallmatrix}0&q\\1&0\end{smallmatrix}\right)$.
\end{proof}
Beauville's polynomial-matrix construction \cite{Beauville} treats
a trivial underlying bundle. Inoue, Konishi, and Yamazaki
\cite[Lemma 2.5 and Theorem 2.8]{IKY} treat the balanced splitting
$\mathcal O\oplus\mathcal O(-1)$ and identify its quotient with the
open locus $h^0(M)=1$ in $\operatorname{Pic}^g$. Tensoring our bundle
by $\mathcal O(-1)$ gives their rank-two splitting.
The genus-two Abel contraction also appears in Sundbo's discussion
of invariant zeros in twisted-quiver representations \cite[p.~45]{Sundbo}.

\subsubsection{Specialization and elementary modifications}
A family of spectral line bundles exhibits the splitting jump directly.
Fix an unramified $P\in S$. Let $Q$ vary in an open neighbourhood of
$\iota(P)$ on $S$ which omits $P$, and set
\[
 L_Q=H\otimes\mathcal O_S(P+Q).
\]
The fixed divisor $P$ and the graph of $Q$ define a line bundle on
the product with the parameter curve. Pushing forward under the
finite flat map induced by $\pi$ gives a family of rank-two bundles,
with fields induced by multiplication by $y$. Its fibres are balanced
for $Q\ne\iota(P)$ and have splitting $(-1,2)$ at $Q=\iota(P)$.
Every divisor on $\Gamma$ gives the same spectral line $H^2$.

A different operation compares lattices in the generic fibre of a fixed
bundle. Let $u$ be a parameter at $x\in X$ and put
$G=\operatorname{diag}(u^{-1},u)$. Replacing the local lattice by that
generated by $u e_1$ and $u^{-1}e_2$ gives the matrix
\begin{equation}\label{eq:low-hecke}
 G^{-1}\Phi G =
 \begin{pmatrix}a&u^2b\\u^{-2}c&-a\end{pmatrix}.
\end{equation}
The modification first shrinks the first summand by $x$ and then
enlarges the second by $x$. The global splitting type is $E_{m+1}$ when
the chosen directions are the two global summands. For a regular original
field, preservation of the new lattice is equivalent to $c\in(u^2)$.
The reverse operation tests $b\in(u^2)$ in the reverse frame.
The diagonal coefficient remains regular in both frames. After a regular
change of frame, the divisibility test applies to the entries in that
frame. At a smooth spectral branch point, $c\in(u^2)$ would imply
$q\equiv a^2\bmod u^2$ and contradict the simple zero of $q$.
The matrix $G$ has a pole, and its determinant one records preservation
of the determinant line. Equation~\eqref{eq:low-hecke} thus gives a pair
of elementary modifications when the divisibility condition holds.
Gauge equivalence on a fixed bundle requires an everywhere invertible
regular automorphism.

One can measure the effect on spectral data. For $t=3$ take an
unramified point $P$ and start from $L=H\otimes\mathcal O_S(2P)$.
Since $2P$ is outside $\Gamma$, this gives a balanced pair, and
\eqref{eq:low-div} says that $(c)_0=2\pi(P)$. Equation~\eqref{eq:low-hecke}
therefore defines a regular modified pair of type $(-1,2)$ with the
same $q$. Its spectral line is $L'=H^2$, and
\[
 L'\otimes L^{-1}\simeq\mathcal O_S(\iota(P)-P).
\]
This line is nontrivial because a function with a single simple pole
would define a degree-one map from $S$ to $\mathbb P^1$. Thus the
elementary modifications connect two distinct points of one Hitchin
fibre. The family $L_Q$ realizes the splitting jump by specialization.

\subsection{The relative Hilbert scheme and the global blow-down}\label{sec:all-sextics}
Let $X=\mathbb P^1$, fix $t\geq1$, and write
$\mathcal B_t=H^0(X,\mathcal O(2t))$. Denote by $\mathcal S_t\to \mathcal B_t$ the
spectral family $y^2=q$ in $\operatorname{Tot}(\mathcal O(t))\times \mathcal B_t$,
and by $\mathcal M_t$ the moduli space of stable, trace-free,
$\mathcal O(t)$-twisted Higgs pairs of rank two and degree one on $X$.
The fibres of $\mathcal S_t$ have arithmetic genus $g=t-1$.

\begin{proposition}\label{prop:relative-sections}
The relative Hilbert scheme $\operatorname{Hilb}^g(\mathcal S_t/\mathcal B_t)$
represents the functor of stable pairs $(E,\Phi)$ with a line of
fibrewise nonzero sections of $E(-1)$, modulo isomorphism and simultaneous
tensoring by line bundles from the parameter scheme. The forgetful map sends $Z\subset S_q$
to the pair associated to the spectral module
\[
 \pi^*\mathcal O_X(1)\otimes
 \mathcal H om_{S_q}(\mathcal I_Z,\mathcal O_{S_q}).
\]
Over a pair with splitting $\mathcal O(-m)\oplus\mathcal O(m+1)$
its scheme fibre is $\mathbb P^m$.
\end{proposition}
\begin{proof}
Apply Theorem~\ref{thm:cyclic-hilb} with $r=2$, $d=1$, $k=1$, and $n=g=t-1$. For a subscheme of length $g$, write its dual-ideal direct image as $F=E(-1)$. This has degree $-1$, hence splitting $\mathcal O(-m-1)\oplus\mathcal O(m)$ for some $m\geq0$. The distinguished nonzero section lies in the high summand and spans it at the generic point. Since that section is cyclic, the high summand is not invariant. Every saturated line of positive degree in $E$ equals the high summand, since its projection to $\mathcal O(-m)$ vanishes. Thus $E$ with its field is stable, and the stable open is the entire Hilbert scheme.

Conversely every nonzero section of $E(-1)$ for a stable pair spans its high summand generically. Stability sends that summand outside itself, making the section cyclic. Therefore the cyclic open in the projective section space is the whole space, and $h^0(E(-1))=m+1$. The family and scheme-fibre statements follow from the general theorem. Related twisted \'etale-local charts for the Abel morphism, including charts over double spectral curves, appear in \cite[Lemmas~5.13--5.15]{PTQuasi}.
\end{proof}

\begin{theorem}\label{thm:rank-two-global-blowup}
For every $t\geq1$ the relative Abel map of Proposition~\ref{prop:relative-sections}
identifies the relative Hilbert scheme with a blow-up over the entire trace-free
Hitchin base,
\[
 \mathcal H_t:=\operatorname{Hilb}^{t-1}(\mathcal S_t/\mathcal B_t)
 \ \simeq\ \operatorname{Bl}_{\mathcal J_t}\mathcal M_t,
 \qquad
 \mathcal J_t=\operatorname{Fitt}_0\!\left(R^1p_*(E(-1))\right).
\]
Here $p:X\times\mathcal M_t\to\mathcal M_t$ is the projection and the
ideal is computed with an \'etale-local universal bundle $E$.
The total space $\mathcal H_t$ is smooth, and its map to $\mathcal M_t$ is
semismall. The centre is empty for $t=1,2$ and smooth of codimension two
for $t=3,4$. For $t\geq5$ its singular points are exactly those with
$h^0(X,E(-1))\geq3$. The description holds also for the full Hitchin map
and, after a degree shift, for every odd degree.
\end{theorem}

\begin{proof}
Proposition~\ref{prop:relative-sections} identifies the entire Hilbert
scheme with the space of projective sections. Every nonzero section of $E(-1)$ is cyclic even over the double zero section.
The proof of Theorem~\ref{thm:global-section-model} applies on the
trace-free locus as well: its splitting strata have the same
codimensions, and the complex of sections only uses the bundle.
It gives the claimed blow-up. Tensoring a local universal bundle by a line bundle from
the parameter space preserves the Fitting ideal, so $\mathcal J_t$
is intrinsic. The splitting stratum of
$E=\mathcal O(-m)\oplus\mathcal O(m+1)$ has codimension $2m$ by
Proposition~\ref{prop:global-splitting-codimension}, and its Abel fibre
is $\mathbb P^m$. Thus the locus of fibres of dimension at least $j$
has codimension at least $2j$, proving semismallness.

We verify smoothness at a projective section $[v]$ over this stratum.
Set $F=E(-1)=\mathcal O(-m-1)\oplus\mathcal O(m)$. In a neighbourhood
of the given pair, cancelling invertible blocks presents $Rp_*F$ by a
matrix $A:\mathcal O^{m+1}\to\mathcal O^m$ whose entries vanish at
the pair. The section space there has equations $Av=0$ in the product
with $\mathbb P^m$. The splitting-gap bound $2m+1\leq t$ gives
$H^1(X,\operatorname{End}_0(F)(t))=0$. The long exact sequence for the deformation complex shows that forgetting
the field maps the tangent space of the pair onto
$H^1(X,\operatorname{End}_0 F)=H^1(X,\mathcal O(-2m-1))$.
For a first-order bundle deformation $\xi$ in this last group, the
obstruction to lifting $v$ is its cup product with $\xi$. This follows
by lifting the section in local frames and taking the differences on
overlaps. In the matrix presentation the same obstruction is
$(dA)(\widetilde\xi)v$, where $\widetilde\xi$ is any lift of $\xi$ to a tangent vector
of the pair. Consequently the differential of the incidence equations
in the base directions surjects onto $H^1(X,F)$ because it factors
through the map
\[
 H^1(X,\mathcal O(-2m-1))\xrightarrow{\ \cdot v\ }
 H^1(X,\mathcal O(-m-1)),
\]
whose Serre dual multiplies $H^0(X,\mathcal O(m-1))$ by the nonzero
section $v$ of $\mathcal O(m)$. This dual map is injective. The $m$
incidence equations therefore have independent differentials in a smooth
ambient space, proving smoothness of $\mathcal H_t$.

Locally the centre is defined by the maximal minors of $A$. When $m=1$
the differential of the two entries of $A$ is the full cup-product
pairing between $H^1(X,\mathcal O(-3))$ and $H^0(X,\mathcal O(1))$
with values in $H^1(X,\mathcal O(-2))$. This pairing is perfect, so
the centre is smooth of codimension two at such a point. When $m\geq2$,
all maximal minors lie in the square of the maximal ideal. The centre
then has the full ambient tangent space and is singular, since the
balanced locus is dense and disjoint from it. The possible
indices are precisely $0\leq m\leq\lfloor(t-1)/2\rfloor$, which gives
the asserted ranges. Finally, subtracting half the trace translates the
spectral coordinate and gives the full family as a product with
$H^0(X,\mathcal O(t))$. For odd $d$, tensoring by
$\mathcal O((1-d)/2)$ identifies the moduli problem with the one in
degree one. The section space in degree $d$ is accordingly
$H^0(X,E(-(d+1)/2))$.
\end{proof}

\subsubsection{The centre for spectral sextics}
For a single smooth curve the degree-$g$ Abel morphism as a blow-up
of the Jacobian is classical \cite{MunozPorras}. Here the centre can
be identified explicitly throughout the family of sextics, and one
can also identify the blow-up after any change of the Hitchin base.

Write $\mathcal B=\mathcal B_3$, $\mathcal M=\mathcal M_3$, and $\mathcal S=\mathcal S_3$. The splitting $\mathcal O(-1)\oplus\mathcal O(2)$
gives the companion section
\[
 j:\mathcal B\longrightarrow\mathcal M,\qquad
 q\longmapsto
 \left(\mathcal O(-1)\oplus\mathcal O(2),
       \begin{pmatrix}0&q\\1&0\end{pmatrix}\right).
\]
It is a closed immersion since the Hitchin map is separated.

\begin{theorem}\label{thm:relative-sextic-blowup}
There is an isomorphism of $\mathcal B$-schemes
\[
 \operatorname{Hilb}^{2}(\mathcal S/\mathcal B)
 \ \simeq\ \operatorname{Bl}_{j(\mathcal B)}\mathcal M .
\]
The morphism to $\mathcal M$ sends $Z\subset S_q$ to the Higgs
module corresponding to
\[
 \mathcal O_{S_q}(1)\otimes
 \mathcal H om_{S_q}(\mathcal I_Z,\mathcal O_{S_q}),
\]
where $\mathcal O_{S_q}(1)=\pi^*\mathcal O_X(1)$.
The exceptional divisor parametrizes the full length-two fibres
$\pi_q^{-1}(x)$ and is $\mathcal B\times X$. For every base change $U\to\mathcal B$, the pullback is the blow-up
of $\mathcal M_U$ along the pulled-back section $j_U(U)$.
In particular, for every $q\in \mathcal B$ there is a scheme-theoretic isomorphism
\[
 \operatorname{Hilb}^2(S_q)\simeq
       \operatorname{Bl}_{j(q)}\mathcal M_q,
 \qquad \mathcal M_q=h^{-1}(q).
\]
This includes multiple-root sextics, squares of cubics, and the double
zero section $q=0$.
\end{theorem}

\begin{proof}
By Theorem~\ref{thm:rank-two-global-blowup} the forgetful map
blows up the ideal of the jumping locus. At twist three the only
jump is $m=1$, where the theorem shows that this centre is smooth of
codimension two. It is precisely $j(\mathcal B)$: the type $(-1,2)$
has a unique orbit for each $q$ by the constant-$c$ companion normal
form, and both schemes are reduced. Write $(u_1,u_2)$ for the two local
entries of the minimal presentation of $Rp_*E(-1)$ at a point of this
section. They generate its ideal. Along the companion section the spectral line corresponding to $E$ is
$\pi^*\mathcal O(2)$, so the line corresponding to $F=E(-1)$ is
$\pi^*\mathcal O(1)$. Its direct image to $\mathcal B$ is
$H^0(X,\mathcal O(1))\otimes\mathcal O_{\mathcal B}$ by the projection
formula for the quadratic algebra. The resulting divisors are the
scheme-theoretic inverse images of points of $X$, also in families. This gives the stated
identification of the exceptional divisor.

It remains to check arbitrary base change. Since $h\circ j$ is the
identity and $(u_1,u_2)$ is the ideal of the smooth codimension-two section,
the differentials $du_1,du_2$ vanish on its tangent space and form a basis
of its conormal space. The map $(h,u_1,u_2)$ from the chosen local chart
to $\mathcal B\times\mathbb A^2$ has invertible differential at every point
of the section and is therefore \'etale after shrinking. Here the
centre is the pullback of $\mathcal B\times\{0\}$. The Rees algebra of
$(u,v)$ on $\mathcal B\times\mathbb A^2$ is obtained by extension of scalars
from its monomial Rees algebra over $\mathbb C$; it commutes with
every change of $\mathcal B$. Blow-ups also commute with the flat pullback
along this \'etale chart. These observations prove arbitrary
base-change compatibility near the centre. Away from it both blow-ups
are the identity, completing the proof.
\end{proof}

For a smooth sextic the construction reduces to the ordinary Abel map
from a symmetric square. On singular spectral curves the source above
records length-two subschemes, including their scheme structure. The
fibrewise blow-up statement holds even when the Hitchin fibre has
nonreduced components: the companion point is a smooth point of its
Hitchin fibre, as the local product description in the proof shows. For comparison, Markushevich contracts a family of exceptional
curves in the relative Hilbert square of a genus-two family with mild
degenerations \cite[Theorem~4(ii)--(v)]{Markushevich}.

\subsection{The scheme-theoretic nilpotent cone}
\label{sec:nilpotent-kernel}
Let $d=1$, $t\geq1$, and $g=t-1$. Tensoring with a fixed line bundle
reduces every odd degree to this normalization. We give the nilpotent cone $\mathcal N=h^{-1}(0)$ its scheme-theoretic fibre structure.
The trace vanishes on $\mathcal N$. A nonzero nilpotent field
has one invariant line over the function field. Its saturation in $E$
is $K=\ker\Phi$. In this subsection the index $m=-\deg K$ records
the kernel of the field. The underlying bundle can be balanced even
when $m>0$. A zero field cannot be stable, since a degree-one
rank-two bundle on $\mathbb P^1$ contains a positive-degree line.
Coprimality makes every semistable pair stable.

\begin{theorem}[Kernel strata]\label{thm:nilpotent-strata}
For $0\leq m\leq\lfloor g/2\rfloor$, let $\mathcal N_m$ be the
reduced locally closed locus where $K\simeq\mathcal O(-m)$ and put
$b=g-2m$. There are isomorphisms
\begin{equation}
 \mathcal N_m\simeq
 \operatorname{Tot}\!\left(
 H^1(\mathbb P^1,\mathcal O(-2m-1))\otimes
 \mathcal O_{\mathbb P^b}(1)\right).
 \label{eq:kernel-stratum}
\end{equation}
Their closures are the $\lfloor g/2\rfloor+1$ irreducible components of
$\mathcal N_{\mathrm{red}}$, each of dimension $g$.
\end{theorem}

\begin{proof}
The quotient $Q=E/K$ is a line bundle: it identifies with the
torsion-free image of $\Phi$ on a smooth curve. From $\Phi^2=0$ we
obtain a nonzero map $s:Q\to K(t)$. Stability is equivalent to
$\deg K<1/2$, since any saturated invariant line agrees generically
with $K$ and hence equals $K$. Thus $K\simeq\mathcal O(-m)$ for
$m\geq0$ and $Q\simeq\mathcal O(m+1)$. The section
$s\in W=H^0(\mathcal O(t-2m-1))$ requires $b=t-2m-1\geq0$.
Conversely, an extension and a nonzero section
\[
 0\to K\xrightarrow{i}E\xrightarrow{p} Q\to0,\qquad
 e\in V=H^1(\mathcal O(-2m-1)),\qquad 0\ne s\in W
\]
give the stable field $\Phi=i(t)\circ s\circ p$ with kernel $K$.
Changing the identifications of $K,Q$ by $\lambda,\mu\in\mathbb C^*$
scales both $e$ and $s$ by $\lambda/\mu$. Also
$\operatorname{Hom}(Q,K)=0$. The resulting quotient of
$V\times(W\setminus0)$ by common scaling is the bundle
$V\otimes\mathcal O(1)$ on the projective space of lines in $W$:
the orbit of $(e,s)$ is the map $\mathbb C s\to V$ sending $s$ to $e$.

For the family statement, use the flattening strata of
$\operatorname{coker}\Phi$ on the product of $X$ with a base for the
family. Its fibre Hilbert polynomial determines $m$, since
$\operatorname{im}\Phi\simeq Q$ on each fibre. On the corresponding
stratum the cokernel is flat over the base, so the image and kernel
commute with base change and $K,Q$ are relative line bundles. Locally
on the base they are the pullbacks of the indicated line bundles on
$\mathbb P^1$, up to line bundles from the base. The extension and
section construction in families therefore gives the same quotient
after removing the common scalar stabilizer. The flattening stratum has the stated underlying locally closed set. Its reduction therefore gives $\mathcal N_m$, identified by this quotient with the reduced variety in \eqref{eq:kernel-stratum}.
Its dimension is $2m+b=g$. The finitely many strata are irreducible
and exhaust the reduced nilpotent cone. Each is open in its irreducible closure.
Two disjoint strata cannot both be dense and open in the same closure,
and equal dimensions rule out proper containment of their closures.
\end{proof}

Multiplication of the field by $u\in\mathbb C^*$ sends $(e,s)$ to
$(e,us)$ and hence acts as multiplication by $u^{-1}$ in the vector
fibres of \eqref{eq:kernel-stratum}. The zero section $\mathbb P^b$
parameterizes the split chains $Q\to K(t)$. It is the fixed locus
within $\mathcal N_m$ and is the limit as $u\to\infty$.
In rank two every stable fixed chain has two line summands. The
zero section has $2m$ repelling directions, so the cohomological
formula of Section~\ref{sec:general-nilpotent} gives the ordinary
rational Poincar\'e polynomial
\[
 P_{\mathcal M_t(2,1)}(z)
   =\sum_{m=0}^{\lfloor g/2\rfloor}z^{4m}
       \bigg(\sum_{j=0}^{g-2m} z^{2j}\bigg).
\]
Thus $b_{2k}=\lfloor k/2\rfloor+1$ for $0\leq k\leq g$, and the
remaining Betti numbers vanish. Each component contributes one class
in degree $2g$, independently of its scheme multiplicity. This recovers
\cite[Theorem~4.2.1]{Sundbo} and the co-Higgs calculation in
\cite[\S9, p.~939]{Rayan}.

The spectral curve corresponding to the nilpotent cone is the split rational ribbon
$y^2=0$ with conormal $\mathcal O(-t)$. At its generic point a
nonzero nilpotent matrix is a single Jordan block, so the spectral
module is free of rank one there. At a zero of $s$ of order $a$,
working over a local parameter $x$, the module has underlying
free basis $k,q$ and $yq=x^a k$, $yk=0$, after trivializing units.
It is the ideal $(y,x^a)$ in $\mathbb C[[x]][y]/(y^2)$.
The total ribbon index is consequently $b$. The component count and
dimension above agree with the classification of generalized line
bundles on a ribbon by Chen and Kass \cite[Theorems~4.6--4.7]{ChenKass}.
Inaba studies the local structure of moduli of stable sheaves on multiple curves through strata of extensions \cite{Inaba}. Savarese and Viviani describe the strata, components, and tangent spaces of the stack of torsion-free sheaves on a ribbon \cite{SavareseViviani}. For the spectral ribbon here we obtain explicit equations transverse to each reduced component.

\begin{theorem}[Generic multiplicity]\label{thm:nilpotent-multiplicity}
Let $C_m=\overline{\mathcal N_m}$. At a general closed point of $C_m$
the completed local ring of $\mathcal N$ is
\begin{equation}
 \mathbb C[[x_1,\ldots,x_g,u_1,\ldots,u_b]]/
                  (u_1^2,\ldots,u_b^2),\qquad b=g-2m.
 \label{eq:nilpotent-multiplicity}
\end{equation}
In particular the coefficient of $C_m$ in the fundamental cycle of
the nilpotent cone is $2^{g-2m}$.
\end{theorem}
Hitchin obtained the same power of two
from the zero divisor in the rank-two cotangent-twisted system on a
curve of higher genus \cite[Proposition~6]{HitchinCritical}.

\begin{proof}
Use the open locus where $E=\mathcal O\oplus\mathcal O(1)$; this
splitting type is open since $H^1(\operatorname{End}E)=0$. Write the field
as $\left(\begin{smallmatrix}a&b'\\ c&-a\end{smallmatrix}\right)$ in
row convention. The lower entry has degree at most $g$ and the upper
entry degree at most $g+2$. Where $c$ has degree $g$ in an affine
coordinate, diagonal conjugation makes it monic. Upper-unitriangular
conjugation changes $a$ by a multiple $fc$, $\deg f\leq1$. Euclidean
division therefore makes $a=A$ the unique remainder of degree $<g$.
The residual automorphisms are scalars. These normalizations are
algebraic on the indicated open set, including in families, since
division by a monic polynomial uses no further denominators. The
determinant equation $A^2+c b'=0$ determines $b'$ and imposes exactly
\[
                  A^2\equiv0\pmod c.
\]
For $g=0$ the remainder space is zero and the chart is a single
reduced point.

For $g>0$ the ideal $I=(c(x),y-A(x))$ identifies this chart with the open chart of the length-$g$ Hilbert scheme of the affine double line $y^2=0$ on which $1,x,\ldots,x^{g-1}$ form a quotient basis. Luan describes these coordinates in \S4.2 of the preprint and gives the divisibility criterion in Proposition~4.6 (Proposition~3.3 in the published version) \cite{Luan}. Indeed, over any coefficient $\mathbb C$-algebra $R$, the quotient $R[x,y]/I$ is $R[x]/(c)$ with $y$ acting by $A$. Thus $y^2\in I$ exactly when $c\mid A^2$. Conversely, on this chart the expansions of $x^g$ and $y$ in the quotient basis recover $c$ and $A$ uniquely.

We describe a dense open set of $C_m$ in this chart. In the balanced
bundle an inclusion $K\hookrightarrow E$ is given by coprime forms
$(p,q)$ of degrees $m,m+1$; its quotient is given by the column
$(-q,p)^{\mathsf T}$. With a form $s$ of degree $b$, the resulting
matrix is
\[
 s\begin{pmatrix}-pq&-q^2\\p^2&pq\end{pmatrix}.
\]
Choose squarefree forms $s$ and $p$ with disjoint zero sets and no root at infinity. Choose $q$ nonzero at the roots of $p$. This gives points where $c=sp^2$ has $b$
simple roots and $m$ double roots. At each double root $A$ vanishes to
order exactly one, since replacing $a$ by its remainder preserves it
modulo $p^2$ there. These choices are nonempty open conditions in
$\mathcal N_m$: the balanced splitting is open, and the vanishing
conditions are open conditions on the forms describing its kernel
injection and section. They thus hold generically on its closure.

The corresponding partition of $g$ is $(2^m,1^b)$. For a line of multiplicity $\beta$ and a partition with parts $1\leq m_i\leq\beta$, Luan states the generic multiplicity as $\prod_i(\beta-m_i+1)$ \cite[Theorem~1.2]{Luan}. Bai and Fang observe that the argument in Luan's preprint establishes this product as a lower bound for the multiplicity \cite[Theorem~3.5 and Remark~3.6]{BaiFang}. Here $\beta=2$, so the bound is $2^b$. To compute the exact length, we allow all the factors of $c$ to vary.

In the completed local ring, Hensel factorization groups the roots of
the varying monic $c$ into $b$ degree-one and $m$ degree-two factors.
The factors at distinct support points are coprime, so their
coefficients give independent formal coordinates. The Chinese
remainder theorem gives independent remainders of $A$ modulo each
factor. At a degree-one factor there is one free coordinate for its
root and one remainder $u$ satisfying $u^2=0$. At a degree-two
factor write, in a translated variable $z$, the polynomial as
$z^2+Pz+Q$ and the remainder as $vz+w$. The coefficient $v$ is a
unit at the chosen point. The equations for the square of the
remainder to vanish are
\[
                  2vw-v^2P=0,\qquad w^2-v^2Q=0 .
\]
They solve for $P,Q$ and leave two smooth parameters. Taking the
product gives \eqref{eq:nilpotent-multiplicity}, with
$b+2m=g$ smooth directions. The completed ring is free of rank $2^b$ over $\mathbb C[[x_1,\ldots,x_g]]$, with basis the square-free monomials in the $u_i$. The ideal generated by the $x_i$ is a reduction of its maximal ideal because the remaining generators are nilpotent. Its Hilbert--Samuel multiplicity is therefore $2^b$. Completion preserves multiplicity, and the reduced component is smooth at the chosen general point. The associativity formula for multiplicities now identifies this number with the generic length along $C_m$. \end{proof}

\section{Character varieties of punctured spheres}\label{sec:betti-character}

Choosing $t+2$ distinct punctures on $X$ identifies the twisting line with the logarithmic cotangent line up to scale. A twisted field can then be read as a logarithmic Higgs field. Prescribing its residues and equipping the bundle with compatible parabolic weights brings the spectral description into the setting of tame nonabelian Hodge theory. We first describe the resulting map for arbitrary rank. We then give hyperpolygon coordinates on the trivial-bundle part of each smooth rank-two strongly parabolic fibre in a chamber of weights. The four- and five-puncture examples relate these fibres to the Abel maps of the preceding section.

Fix $n\geq3$ ordered points $p_1,\ldots,p_n$ on $X=\mathbb P^1$, put $D=\sum_i p_i$ and $U=X\setminus D$, and identify $T=\mathcal O_X(n-2)$ with $K_X(D)$. A marking of $U$ gives positive meridians whose ordered product is one. For prescribed regular semisimple conjugacy classes $C_i\subset\mathrm{GL}_r(\mathbb C)$, the relative character variety is
\begin{equation}\label{eq:betti-identification}
 \mathcal R(C)=
 \{(M_1,\ldots,M_n)\in\textstyle\prod_i C_i:
                  M_1\cdots M_n=I\}/\!/\mathrm{GL}_r .
\end{equation}
Its points represent completely reducible local systems up to isomorphism. Moving the punctures with a marking preserves this presentation. Their complex positions enter the Hitchin map through the logarithmic cotangent bundle and its spectral curves.

\subsection{The Hitchin map on the relative character variety}\label{sec:betti-residues}

Assume that the product of the determinants of the $C_i$ is one. Write their eigenvalues uniquely as
\[
 \mu_{ij}=\exp(-2\pi\mathrm i a_{ij}+4\pi c_{ij}),\qquad
 0\leq a_{ij}<1,\quad c_{ij}\in\mathbb R .
\]
Put $d_C=-\sum_{i,j}a_{ij}$ and $\lambda_{ij}=\mathrm i c_{ij}$. The determinant condition gives $d_C\in\mathbb Z$ and $\sum_{i,j}\lambda_{ij}=0$. Let $B(\lambda)$ consist of the characteristic polynomials whose restriction at $p_i$, in the residue trivialization of $K_X(D)|_{p_i}$, has roots $\lambda_{ij}$. Write $t=n-2$ and $g=1-r+t\binom r2$.

\begin{theorem}[The relative Betti Hitchin map]\label{thm:betti-character}
For these local classes the tame correspondence defines a continuous map
\[
 h_{\rm B}:\mathcal R(C)^{\rm an}\longrightarrow B(\lambda).
\]
The target is an affine space of complex dimension $g$, and at every irreducible point the source is smooth of complex dimension $2g$. For a smooth integral spectral curve $\pi:S\to X$ the fibre is homeomorphic to
$\Pic^{d_C+t\binom r2}(S)$, a real torus of dimension $2g$. When $g>0$, such curves form a nonempty dense open subset of $B(\lambda)$, over which the map is a locally trivial family of tori in the analytic topology.
\end{theorem}

\begin{proof}
Equip the Betti local systems with weight zero at every puncture. In Simpson's convention a Higgs weight $a$ and a graded residue eigenvalue $b+\mathrm i c$ correspond to a Betti weight $-2b$ and a monodromy eigenvalue $\exp(-2\pi\mathrm ia+4\pi c)$ \cite[p.~720 and \S\S5--6]{SimpsonTame}. The tame correspondence therefore identifies \eqref{eq:betti-identification} homeomorphically with the moduli of polystable parabolic Higgs bundles of degree $d_C$, with weights $a_{ij}$ and graded residues of eigenvalues $\mathrm i c_{ij}$ \cite[Theorem~7.8]{BGM}. Equal weights give one graded piece. Within this piece the residue eigenvalues are distinct because the $\mu_{ij}$ are distinct. Taking the characteristic polynomial of the resulting logarithmic Higgs field defines $h_{\rm B}$.

The trace residue theorem is the only constraint on the prescribed coefficients. For the linear coefficient the residue sequence has image the hyperplane of tuples of sum zero. For $j\geq2$ the restriction of sections of $T^j$ to $D$ is surjective since $T^j(-D)=\mathcal O_X((j-1)t-2)$ has vanishing $H^1$. Thus $B(\lambda)$ is a translate of
\begin{equation}\label{eq:residue-base}
 V_D=\bigoplus_{j=1}^r H^0(X,T^j(-D)),\qquad
 \dim V_D=\sum_{j=2}^r((j-1)t-1)=g .
\end{equation}
Each regular semisimple orbit has dimension $r^2-r$. At an irreducible tuple the differential of the product map surjects onto $\mathfrak{sl}_r$. Under the trace pairing its annihilator consists of the simultaneous centralizer modulo scalars, which vanishes. Imposing the product relation and dividing by simultaneous conjugacy gives $n(r^2-r)-2(r^2-1)=2g$.

On a smooth integral $S$, the spectral line $L$ has degree $d_C+t\binom r2$ by Riemann--Roch. There is no proper nonzero invariant subbundle, since the generic spectral algebra is a field. Write $R_i=\operatorname{Res}_{p_i}\Phi$. Its action on $(\pi_*L)_{p_i}$ has one Jordan block for each distinct root $\lambda$, including when the root is multiple. Indeed its generalized eigenspace is a free rank-one module over $\mathbb C[u]/(u^m)$ for $u=R_i-\lambda$ and $m$ the root multiplicity. For this root the assigned weights are pairwise distinct. The subspaces of the required dimensions are the successive powers of $u$ in the block. Taking their direct sums over the roots recovers the weighted flag uniquely and in families, since the powers have constant rank. This gives the Picard torsor by spectral correspondence \cite{BNR}. For the recovery of parabolic flags, see also \cite[Proposition~2.2]{LogaresMartens}.

Finally, if $g>0$ then $rt-n=(r-1)t-2\geq0$. The constant coefficient can be varied by any section of $T^r$ vanishing on $D$. These sections have no common zero away from $D$, so Bertini gives smoothness there for a general member. At a repeated root over $p_i$, the first derivative of the constant coefficient in the base direction can be varied arbitrarily because $T^r(-D)$ is generated at $p_i$. Avoiding the finitely many affine hyperplanes on which the spectral equation also has zero base derivative gives smoothness above $D$. A monic spectral curve avoids infinity and has $\pi_*\mathcal O_S=\bigoplus_{j=0}^{r-1}T^{-j}$. Hence $H^0(S,\mathcal O_S)=\mathbb C$. A smooth member is connected and integral. The relative Picard torsor over this open set is smooth and proper, so the assertion on local triviality follows.
\end{proof}

The base $B(\lambda)$ has $rn-1$ fewer dimensions than the full Hitchin base. For $g>0$ the transported map is not holomorphic in the Betti complex structure, since an affine variety has no positive-dimensional compact complex analytic subvarieties. In rank one the fixed-class variety and its Hitchin base are points. At $(r,n)=(2,3)$ the base is also a point, although its unique spectral curve can be singular. The two-puncture case corresponds to $t=0$. Its fundamental group is cyclic, so prescribing compatible semisimple classes gives one point. In the nonempty unweighted degrees, the zero-twist Hitchin map is an isomorphism, so each fibre over a fixed characteristic polynomial is likewise a point (Proposition~\ref{prop:zero-twist}).

To recover an entire fixed-residue slice of the \emph{unweighted} system in degree $d$, tensor by a line bundle from $X$ so that the normalized degree satisfies $-r<d_0\leq0$. Set $\alpha=-d_0/(rn)$. A single weight $\alpha$ at each puncture gives parabolic degree zero and shifts the slope of every invariant subbundle by the same $n\alpha$. Write $M(\lambda)=h^{-1}(B(\lambda))$ in this degree.

\begin{corollary}[Scalar weights and the unweighted moduli space]\label{prop:betti-slice}
For distinct purely imaginary residue eigenvalues $\lambda_{ij}=\mathrm i c_{ij}$ at each puncture with $\sum_{i,j}c_{ij}=0$, take $C_i$ with eigenvalues $\exp(-2\pi\mathrm i\alpha+4\pi c_{ij})$. The map of Theorem~\ref{thm:betti-character} identifies topologically with $h:M(\lambda)\to B(\lambda)$. It is proper and surjective with connected fibres. If $\gcd(r,d)=1$, all the representations are irreducible.
\end{corollary}

\begin{proof}
The scalar weights require no flags, and ordinary and parabolic polystability agree by the slope calculation. The correspondence restricts to a diffeomorphism between the stable and irreducible loci \cite[Theorem~7.8]{BGM}. The fixed-residue interpretation is also described in \cite[\S6]{LeeLee}. Properness, surjectivity, and connectedness follow from Theorems~\ref{thm:global-flatness} and~\ref{thm:all-degree-flat} by restriction to $B(\lambda)$. On an invariant $k$-plane the product of the local determinants would have phase $\exp(2\pi\mathrm i k d_0/r)$. In coprime degree this contradicts the product relation for every $0<k<r$.
\end{proof}

With distinct residue eigenvalues these slices fix the residue orbits. Their stable connected components are symplectic leaves for the Poisson structure determined by $D$, and the smooth Picard fibres are Lagrangian \cite{Bottacin,Markman,HitchinIntegrable}. In coprime degree arbitrary regular semisimple residues also admit a comparison after rotation. Choose $\theta$ so that the numbers $\operatorname{Im}(e^{\mathrm i\theta}\lambda_{ij})$ are distinct at each puncture. Only finitely many phases are excluded. For the rotated field $e^{\mathrm i\theta}\Phi$ the moduli of the local monodromy eigenvalues distinguish the eigenlines, each with its prescribed filtration weight $-2\operatorname{Re}(e^{\mathrm i\theta}\lambda_{ij})$. The eigenline projectors recover these filtrations in families. The determinant argument still forces irreducibility, so filtered stability imposes no further condition. This comparison depends on $\theta$. The original $j$-th Hitchin coefficient is recovered by multiplying the rotated coefficient by $e^{-\mathrm i j\theta}$.

In rank two this map has an explicit target in polynomial coordinates. Take $\tr\Phi=0$, put all $p_i$ at finite coordinates $z_i$, and write $P(z)=\prod_i(z-z_i)$. Represent $\tfrac12\tr\Phi^2$ as $Q(z)(dz/P(z))^2$, where $\deg Q\leq2n-4$. For residue eigenvalues $\pm\lambda_i$, let $Q_0$ be the polynomial of degree $<n$ interpolating the indicated values below. Then
\begin{equation}\label{eq:punctured-polynomial}
 Q(z_i)=\lambda_i^2 P'(z_i)^2,\qquad
 Q=Q_0+P R,\qquad \deg R\leq n-4 .
\end{equation}
Thus the coefficients of $R$ give the $n-3$ coordinates on the fixed-residue base. For $n=3$ we take $R=0$.

\subsection{Nilpotent residues and parabolic flags}\label{sec:betti-flags}

When every local monodromy eigenvalue has modulus one, Theorem~\ref{thm:betti-character} gives zero graded residue eigenvalues. For distinct eigenangles the flags are full and the residues lower them. We compare this strongly parabolic system with the unweighted moduli space. Write $B(0)=V_D$ for the linear subspace in \eqref{eq:residue-base} and $Y_D=h^{-1}(B(0))$. The residues on $Y_D$ are nilpotent. The Higgs field itself can have smooth integral spectral curve. A strongly parabolic full flag at $p_i$ is a filtration
$0=F_{i,0}\subset F_{i,1}\subset\cdots\subset F_{i,r}=E_{p_i}$, with $\dim F_{i,j}=j$, for which $R_iF_{i,j}\subset F_{i,j-1}$. Index the distinct weights in decreasing order, $\alpha_{i1}>\cdots>\alpha_{ir}$, and give $F_{i,j}/F_{i,j-1}$ weight $\alpha_{ij}$.

\begin{proposition}[Forgetting the flags]\label{prop:flags-betti}
Let $r>1$ and $\gcd(r,d)=1$, and use the degree $d_0$ and scalar weight $\alpha$ of Section~\ref{sec:betti-residues}. Choose distinct, ordered rational weights $\alpha_{ij}$ at each puncture, in $(0,1)$, with average $\alpha$ at each puncture and
\[
             \max_{i,j}|\alpha_{ij}-\alpha|<\frac{1}{nr(r-1)} .
\]
The strongly parabolic Hitchin space with these weights maps projectively onto $Y_D$ by forgetting the flags. Its fibre over $(E,\Phi)$ is the product of the varieties of full flags lowered by the $R_i$ (their Springer fibres). It is an isomorphism where every $R_i$ is regular nilpotent. Under tame nonabelian Hodge correspondence the strongly parabolic space is homeomorphic to the ordinary character variety with local eigenvalues $\exp(-2\pi\mathrm i\alpha_{ij})$.
\end{proposition}

\begin{proof}
The total parabolic degree is zero. For a proper invariant subbundle of rank $k$, the absolute ordinary slope difference from $d_0/r$ is at least $1/(rk)$. Replacing the scalar weights by the $\alpha_{ij}$ changes this difference by at most $n\max|\alpha_{ij}-\alpha|$. Thus the sign is preserved for every subbundle and every choice of compatible flags. The flag-lowering equations cut out a closed incidence scheme in the product of relative flag varieties over the stable space, formed with a local universal bundle. Scalar automorphisms act trivially on flags, and the projective flag construction descends (one can use the relative anticanonical polarization). Each nilpotent endomorphism admits a lowered full flag. For a regular nilpotent residue its unique flag is $F_{i,j}=\ker R_i^j$; on this locus the kernels have constant rank and recover the flag in families. This proves the geometric assertions, in the setting of the flag-forgetting construction of Logares and Martens \cite[\S4]{LogaresMartens}. Finally, all graded residues are zero. Simpson's local formula gives the stated distinct monodromy eigenvalues and trivial Betti filtrations. A product of $k$ selected eigenvalues at each puncture has total weight within $kn\max|\alpha_{ij}-\alpha|<1/r$ of $-kd_0/r$, whose distance from an integer is at least $1/r$. Thus the character tuples are irreducible.
\end{proof}

Over smooth integral spectra any choice of distinct weights of parabolic degree zero gives the same Dolbeault Picard family in the prescribed degree, by Theorem~\ref{thm:betti-character}. Here the residue on each spectral line is the regular module over $\mathbb C[y]/(y^r)$, so the compatible full flag is given by the kernels of its successive powers. One can exhibit a smooth member explicitly when $rt\geq n$. Take $y^r=f$, where $f\in H^0(X,T^r)$ has simple zeros at $D$ and $rt-n$ further distinct zeros. The curve is smooth and Eisenstein at a puncture. For $r\geq2$ and $n\geq3$, the sole exception to $rt\geq n$ is $(r,n)=(2,3)$, when $B(0)$ consists of the double zero spectrum.

\subsection{Hyperpolygons and the trivial splitting stratum}\label{sec:betti-hyper}

A hyperpolygon describes a logarithmic Higgs field by its residues on a fixed trivial bundle. Let $V=\mathbb C^r$ and $E=V\otimes\mathcal O_X$. Give the doubled star quiver a central space $V$, a one-dimensional space at each of its $n$ outer vertices, and arrows $x_i:\mathbb C\to V$ and $y_i:V\to\mathbb C$. Its complex moment equations and the associated Higgs field are
\[
 y_i x_i=0,\qquad \sum_i A_i=0,\qquad
 A_i=x_i\circ y_i,\qquad
 \Phi=\sum_i A_i\frac{dz}{z-z_i}.
\]
The sum condition makes $\Phi$ regular at infinity. Positive lengths on the legs give $x_i\ne0$ at stable points. The line $L_i=\operatorname{im}x_i$ satisfies $A_i(V)\subseteq L_i\subseteq\ker A_i$. For $r\geq2$ the residue thus belongs to the closure of the minimal nilpotent orbit. Conversely, a residue lowering this flag factors through $x_i$ once a basis of $L_i$ is chosen. Changing the basis is precisely the scalar action at that leg. When $A_i=0$, the flag line remains part of the data. Since $H^0(X,K_X)=0$, the residues determine the field on the trivial bundle. These are the minimal flags in the construction of Fisher and the author \cite[Theorem~4.2 and Remark~4.3]{FisherRayan}. The construction with Schaposnik replaces a single outer vertex by a leg of prescribed dimensions \cite[\S4.2]{RayanSchaposnik}\,\cite{RayanSchaposnikNotices}. Write $x_k:V_k\to V_{k+1}$ and $y_k:V_{k+1}\to V_k$ along one leg, with $V_{\ell+1}=V$. The moment equations $y_k x_k=x_{k-1}y_{k-1}$ start with $y_1x_1=0$. On the flag locus the $x_k$ are injective. Their successive images in $V$ give the flag, and $A=x_\ell y_\ell$ lowers it one step by these equations. The central moment equation is again $\sum_i A_i=0$. Legs of dimensions $1,2,\ldots,r-1$ give full flags and allow regular nilpotent residues. This realizes the flag data of Section~\ref{sec:betti-flags} directly in a star-shaped quiver. At zero field the distinction between flagged and unflagged moduli is already visible. Distinct stable configurations of flag lines on a trivial bundle, whenever they exist, define the same unweighted pair.

For $r>2$, the rank bound on the residues restricts the characteristic coefficients more sharply than membership in $B(0)$. Near $p_i$ choose a coordinate $u$ and write $\Phi=(A_i/u+B(u))\,du$ with $B$ regular. In the determinant of $\eta I-B(u)-A_i/u$, every term using two columns of $A_i$ vanishes. Hence each coefficient of index $j$ has at most a simple pole as a $j$-differential and lies in $H^0(X,K_X^j(D))$. This restriction reflects the choice of a single flag line. A smooth spectral curve over a nilpotent residue has a single Jordan block of size $r$, whereas the minimal-flag residue has square zero. Fisher and the author treat complete integrability in ranks two and three \cite[Theorem~4.12]{FisherRayan}.

In rank two these are full flags. Take $n\geq4$ and positive rational lengths $\beta_i<1$ with $\sum_i\beta_i<2$ and no subset carrying half the total length. Give the flag line weight $\beta_i/2$ and its quotient weight $-\beta_i/2$. We use these centred lifts of the weights with the degree-zero lattice $E$, so the parabolic degree is zero. A line subbundle of negative degree has parabolic degree at most $-1+\tfrac12\sum_i\beta_i<0$. Every degree-zero line subbundle is a constant line $W\subset V$. It is invariant precisely when each $A_i$ preserves it, and its parabolic degree is
\[
            \sum_{i:L_i=W}\beta_i-\tfrac12\sum_i\beta_i .
\]
Negativity of this expression for every invariant $W$ is the hyperpolygon stability condition. Indeed, the largest subrepresentation supported on the central line $W$ includes precisely the legs with $L_i=W$. For all other legs invariance forces $y_i(W)=0$. The residue construction therefore identifies the hyperpolygon space with the open trivial-bundle locus in this parabolic moduli space \cite{GodinhoMandini}\,\cite[Theorems~2.3.1 and~2.3.3]{FredricksonYae}. Openness follows from $h^0(E(-1))=0$ in degree zero. Passing to weights in $[0,1)$ changes the underlying lattice to one of degree $-n$, since the two normalized weights at each puncture sum to one. The local Betti classes in $\mathrm{SL}_2$ have eigenvalues $e^{\pm\pi\mathrm i\beta_i}$. The identification is holomorphic symplectic up to normalization. Fredrickson and Yae compare the hyperk\"ahler metrics in a degeneration of the weights \cite{FredricksonYae}.

The quadratic Gaudin Hamiltonians of this system are the residues $H_i$ below \cite[\S4]{FisherRayan}. Since $A_i^2=0$, partial fractions give
\[
 \tfrac12\tr(\Phi^2)=\sum_i\frac{H_i}{z-z_i}(dz)^2,\qquad
 H_i=\sum_{j\ne i}\frac{\tr(A_i A_j)}{z_i-z_j}.
\]
Regularity of the quadratic differential at infinity gives $\sum_i H_i=\sum_i z_iH_i=\sum_i z_i^2H_i=0$. Thus
\[
         R(z)=\sum_i H_i\frac{P(z)}{z-z_i},\qquad \deg R\leq n-4,
\]
and $Q=PR$ in \eqref{eq:punctured-polynomial}. Conversely, $H_i=R(z_i)/P'(z_i)$. Interpolation at any $n-3$ of the marked points recovers the polynomial $R$ of degree at most $n-4$. Thus any $n-3$ of the $H_i$ give linear coordinates on the strongly parabolic Hitchin base.

\begin{corollary}[The hyperpolygon part of a Hitchin fibre]\label{cor:betti-hyper-theta}
In the rank-two chamber above, the hyperpolygon fibre on a smooth spectral curve is the complement of a translated theta divisor. Choosing a ramification point over a puncture embeds this fibre into the degree-one system, where the Abel morphism is an isomorphism over its image.
\end{corollary}

\begin{proof}
For a smooth spectral curve $\pi:S\to X$ of genus $g=n-3$, write $H=\pi^*\mathcal O_X(1)$. A degree-zero direct image corresponds to a spectral line $L$ of degree $g+1$. The open condition $h^0(E(-1))=0$ reads $h^0(S,L\otimes H^{-1})=0$. The hyperpolygon fibre is therefore the open subset $\Pic^{g+1}(S)\setminus(H\otimes\Theta)$, where $\Theta\subset\Pic^{g-1}(S)$ is the theta divisor. The flags are recovered from the regular nilpotent residues at all marked points. To compare degrees in Theorem~\ref{thm:betti-character}, let $w_i$ be the ramification point over $p_i$. Normalizing the weights replaces $E$ by the kernel of its map to $\bigoplus_i E_{p_i}/L_i$, where $L_i=\ker A_i$. On the spectral curve the quotient at $p_i$ is the residue field at $w_i$, so the corresponding line is $L(-\sum_i w_i)$. This translation identifies the theta complement with an open subset of the compact Betti fibre in its normalized spectral degree $g+1-n=-2$.

Choosing one marked ramification point $w$ relates this open set to the odd-degree Abel morphism. Translation $L\mapsto M=L(w)$ raises the direct-image degree to one. The bundle $L\otimes H^{-1}$ has Euler characteristic zero and no sections, so the restriction sequence at $w$ gives $h^0(M\otimes H^{-1})=1$. Its section is nonzero at $w$. Conversely an effective divisor $Z$ of degree $g$ with $w\notin Z$ and $h^0(\mathcal O_S(Z))=1$ recovers $L=H(Z-w)$. The Abel morphism of Theorem~\ref{thm:rank-two-global-blowup} is an isomorphism over this translated hyperpolygon locus. At five punctures the centre $M=H^2$ lies on the omitted theta translate, since $H\simeq\mathcal O_S(2w)$ and $H(-w)\simeq\mathcal O_S(w)$ has a section.
\end{proof}

\subsection{The view at infinity and low-dimensional examples}\label{sec:betti-examples}

For positive spectral genus, the sphere of directions in $B(\lambda)$ can be compared with the dual boundary complex of the character variety. This complex records the intersections of the boundary divisors in a smooth compactification with simple normal crossings. In rank two, for $n\geq4$ and under his genericity condition, Simpson proves that it is homotopy equivalent to $S^{2n-7}$ \cite[Theorem~1.1]{SimpsonBoundary}. In arbitrary rank, for multiplicatively generic regular semisimple classes and $g>0$, Su obtains $S^{2g-1}$ \cite[Definition~1.1 and Theorem~0.4]{SuBoundary}. Multiplicative genericity here requires that choosing $k$ eigenvalues from each class, for $0<k<r$, never gives total product one. In the coprime case of Corollary~\ref{prop:betti-slice} this follows from the same phase calculation for every such choice. Identifying the homotopy types of the two targets leaves the comparison of the projections at infinity as a further question.

On the strongly parabolic rank-two slice, write $s_D$ for a section of $\mathcal O_X(n)$ with zero divisor $D$. The binary form defining the trace-free double cover has the form $s_D R$, with $R\in H^0(X,\mathcal O_X(n-4))$. For $n\geq4$ a general such cover has $n$ fixed branch points and $n-4$ further branch points, so its genus is $n-3$. There is an explicit monodromy calculation common to all these punctured spheres. Along the loop $R_\theta=e^{2\pi\mathrm i\theta}R$, $0\leq\theta\leq1$, the spectral curves are identified by $y\mapsto e^{\pi\mathrm i\theta}y$. The return map is the covering involution. Its invariant holomorphic differentials descend to $X=\mathbb P^1$, hence its action on $H_1$ of the spectral curve, and on $H_1$ of its Picard torsor, is $-I$. The compact Betti fibre has $H_k\simeq\bigwedge^k H_1$, so its monodromy along this loop acts on $H_k$ by $(-1)^k I$.

On the trace-free, degree-zero slice with scalar weights zero and residue eigenvalues $\pm\mathrm i b_i$, the four-puncture Betti surface has peripheral traces $a_i=2\cosh(4\pi b_i)$. For instance, put $x=\tr(M_1M_2)$, $y=\tr(M_2M_3)$, and $z=\tr(M_1M_3)$. Its classical Fricke equation is \cite{BenedettoGoldman}
\begin{align*}
 x^2+y^2+z^2+xyz={}&(a_1a_2+a_3a_4)x+(a_2a_3+a_1a_4)y\\
                    &+(a_1a_3+a_2a_4)z+4-\sum_{i=1}^4 a_i^2-\prod_{i=1}^4 a_i .
\end{align*}
For generic boundary data the transported Hitchin map sends this cubic to the affine line with coordinate $R$ defined by $Q=Q_0+PR$ in \eqref{eq:punctured-polynomial}. In odd degree, with $d_0=-1$, the determinant normalization $A_i=e^{2\pi\mathrm i\alpha}M_i$ puts each matrix in $\mathrm{SL}_2$ and gives $\prod_i A_i=-I$. Replacing the last $A_i$ by its negative gives the product-one convention and changes its boundary trace sign.

For four punctures on the nilpotent-residue slice, $R$ is a scalar. In odd degree, normalized to one, Proposition~\ref{prop:quartic-quotient} identifies the unflagged surface over this line with $y^2=R s_D$. It has four ordinary double points, at $R=y=0$ above the punctures, with local equation $y^2=R x$. Over a smooth fibre the cover is elliptic. At a double point the residue vanishes because the unique arrow of the corresponding nilpotent field vanishes at the marked point indexing the sheaf, as in Section~\ref{sec:ranktwo-specializations}. For weights as in Proposition~\ref{prop:flags-betti}, forgetting that flag has fibre $\mathbb P^1$. The rank-two four-puncture Painlev\'e~VI comparison at infinity is treated by N\'emethi and Szab\'o \cite{NemethiSzabo}.

For the five-puncture $\mathrm{SL}_2$ character variety with generic regular semisimple local classes, Komyo constructed a compactification whose boundary complex triangulates $S^3$ \cite[Theorem~1.4]{Komyo}. Simpson's five-puncture chapter compares the radial Hitchin projection with the projection onto this boundary complex \cite{SimpsonFive}. For the following rank-two system, Szab\'o solves the Hitchin WKB problem and identifies the lowest perverse graded piece with the highest weight graded piece in each cohomological degree \cite[Theorem~1]{SzaboFive}. On its strongly parabolic base $R=\ell$ is a binary linear form. The smooth curves $y^2=s_D\ell$ have five fixed branch points and one moving branch point. The discriminant in the plane of linear forms is the union of the five lines $\ell(p_i)=0$. In the five-puncture model studied by Szab\'o the parabolic weights are $1/4$ and $3/4$ at each puncture, the underlying degree is $-5$, and the local monodromy has eigenvalues $\{\mathrm i,-\mathrm i\}$ \cite[\S2.1]{SzaboFive}. The determinant character is trivial.

On a smooth spectral curve $\pi:S\to X$, translation $L\mapsto L\otimes\pi^*\mathcal O_X(3)$ identifies its Picard fibre with that of the degree-one unweighted system. The Betti fibre is a compact real four-torus. Under this identification the Picard family over the smooth locus is the target of Theorem~\ref{thm:relative-sextic-blowup}. On each smooth curve $S$, the Abel morphism sends the canonical pencil $|K_S|\simeq\mathbb P^1$ in $\Sym^2 S$ to the companion point in $\Pic^4(S)$. Over the entire plane of linear forms, including $\ell=0$, the same theorem gives the blow-up of the \emph{unflagged} restricted moduli space. Extending the parabolic identification to a singular spectrum also requires the flags and the stability test for the specified weights.

The companion point itself has a Betti interpretation even at the singular spectra. Take any $n\geq5$, degree $-n$, and the same weights $1/4,3/4$ at every puncture. Put
\[
 E=\mathcal O_X(1-n)\oplus\mathcal O_X(-1),\qquad
 \Phi_q=\begin{pmatrix}0&q\\1&0\end{pmatrix},\qquad q=s_D R ,
\]
in our row convention. At $p_i$ the flag line is the first summand, of weight $3/4$. For $q\ne0$ at least four zeros of $s_D$ are simple zeros of $q$, since $\deg R=n-4$. Thus $q$ is nonsquare and the spectral curve is integral. At $q=0$ the only saturated invariant line is $\mathcal O_X(1-n)$, of parabolic degree $1-n/4<0$. These pairs are parabolically stable for every $R$. The resulting section is continuous in Betti coordinates. At $n=5$, tensoring by $\mathcal O_X(3)$ identifies its underlying pair with the companion section which is the centre of the sextic blow-up.

After projectivization the section admits a familiar description. Give $X$ orbifold points of order two at $D$, and denote the resulting orbifold by $\mathcal X$. The local projective monodromies have order two. The ratio of the first parabolic summand to the second has underlying line $\mathcal O_X(2-n)$ and weight $1/2$ at each puncture. It is the orbifold tangent line $K_{\mathcal X}^{-1}$: in a chart $z=w^2$ the invariant vector fields downstairs vanish at $z=0$, and the stabilizer acts by $-1$ upstairs on the tangent line. In these terms the constant arrow is the identity and the other arrow is the orbifold quadratic differential $q\in H^0(\mathcal X,K_{\mathcal X}^2)=H^0(X,K_X^2(D))$. This is the projective rank-two orbifold Hitchin section. Since $\chi_{\rm orb}(\mathcal X)=2-n/2<0$, its projective Betti image is the Teichm\"uller component of the real $\mathrm{PGL}_2(\mathbb R)$ orbifold character variety. Inside the complex relative character variety it has real dimension $2n-6$, half the ambient real dimension. At $q=0$ one obtains the projective uniformizing representation for the given marked complex structure \cite[Lemma~4.3, Corollary~4.4, and Theorem~5.5]{OrbifoldHitchin}.

A specialization in a different rank also occurs at three punctures. In rank three the strongly parabolic base is the line $a_1=a_2=0$, $a_3\in H^0(T^3(-D))$ in the universal cubic of Section~\ref{sec:rank-three-cubic}. Eper and Szab\'o prove the comparison of the projections at infinity for their tame $\widetilde E_6$ model \cite[Theorem~1.1]{EperSzabo}.

\subsection{Higgs forms on the punctured sphere}\label{sec:betti-higgs-forms}

The character variety of Theorem~\ref{thm:betti-character} also admits an automorphic interpretation in the sense of Franc and the author \cite[\S4.2]{FrancRayan}. Uniformize the punctured curve $U$ as $\Gamma_D\backslash\mathbb H$ for a torsion-free cofinite Fuchsian group $\Gamma_D$. The ends of this uniformization are cusps. The cone points in the projectivized companion construction above instead belong to the compact orbifold $\mathcal X$. Both descriptions use filtered representations and their associated Higgs bundles \cite[Theorem~4.10]{FrancRayan}.

For the cusp uniformization the weight-two automorphic line, extended to $X$, is $T=K_X(D)$. Indeed, $d\tau$ transforms with weight $-2$ on $\mathbb H$, and in a local cusp parameter $u$ it is a nonzero constant times $du/u$. It follows that the scalar automorphic forms and cusp forms of even weight $2j$, for $j\geq1$, are
\[
  M_{2j}(\Gamma_D)=H^0(X,T^j),\qquad
  S_{2j}(\Gamma_D)=H^0(X,T^j(-D)).
\]
In this uniformization the $j$-th characteristic coefficient of $\Phi$ is a scalar form of weight $2j$. Its constant term at each cusp records, up to the factor determined by the cusp width, the corresponding coefficient of the residue polynomial. Formula~\eqref{eq:residue-base} therefore identifies the translations of a fixed-residue Hitchin base with $\bigoplus_{j=1}^r S_{2j}(\Gamma_D)$. After choosing homogeneous coordinates on $X$, the even-weight scalar ring is $\bigoplus_{j\geq0}\mathbb C[u,v]_{jt}$, the $t$-th Veronese subring. On the nilpotent-residue slice the coefficients themselves are cusp forms. Any $n-3$ of the quadratic Hamiltonians of Section~\ref{sec:betti-hyper} give coordinates on this space $S_4(\Gamma_D)$ for $n\geq4$. In the five-point example the binary linear form $\ell$, via multiplication by $s_D$ in the sextic model, parametrizes the two-dimensional space $S_4(\Gamma_D)$.

There is also a vector-valued version. If $(\rho,H)$ is a filtered representation with tame harmonic metric and $E$ is the zeroth filtered extension of its Dolbeault bundle, its even-weight Higgs forms are
\begin{equation}\label{eq:betti-higgs-forms}
 \operatorname{Higgs}_{2k}(\rho,H)=H^0(X,E\otimes T^k),\qquad
 \Phi:\operatorname{Higgs}_{2k}(\rho,H)\longrightarrow
                 \operatorname{Higgs}_{2k+2}(\rho,H).
\end{equation}
The action of $\Phi$ is linear over the ring of scalar forms. In the normalized degree and weight convention above, write $E=\bigoplus_j\mathcal O_X(e_j)$. Then
\[
       \dim\operatorname{Higgs}_{2k}(\rho,H)
                  =\sum_j\max\{e_j+kt+1,0\}.
\]
This relates the dimensions to the splitting strata of Section~\ref{sec:matrix-spectral}. On a smooth integral spectral curve, if $L$ is the spectral line, the same space is $H^0(S,L\otimes\pi^*T^k)$ by finite pushforward. Thus the Abel section spaces and the Higgs forms are computed from the same spectral line and its twists. 

\begin{corollary}[The five-puncture evaluation map]\label{cor:betti-evaluation}
Fix an unmarked point $x\in X$. Over the smooth five-puncture spectral locus with weights $1/4,3/4$, the Abel morphism parametrizes lines of weight-two Higgs forms vanishing at $x$. The centre of the blow-up is the rank-one locus of the evaluation map
\[
       \operatorname{Higgs}_2(\rho,H)=H^0(X,E(3))
                               \longrightarrow E(3)|_x
\]
for the degree-$-5$ extension $E$. The maximal minors of the same evaluation map give the centre scheme on the entire unflagged degree-$-5$ sextic moduli space.
\end{corollary}
\begin{proof}
Let $E'=E(3)$, of degree one. By the splitting-gap criterion $E'$ is either $\mathcal O\oplus\mathcal O(1)$ or $\mathcal O(-1)\oplus\mathcal O(2)$. Both have three sections and vanishing $H^1$. The first is generated by its sections. In the second case evaluation has rank one, and its two-dimensional kernel consists of the quadratic sections of $\mathcal O(2)$ vanishing at $x$. In both cases the kernel is $H^0(E'(-x))$. Since $\mathcal O_X(-x)\simeq\mathcal O_X(-1)$, its projectivization is exactly the fibre of the Abel morphism of Theorem~\ref{thm:rank-two-global-blowup}. A choice of this isomorphism acts only by a scalar on the section space.

For the scheme structure, let $p$ denote projection from $X$ times a chart carrying a universal bundle. The restriction sequence at $x$ and cohomology and base change identify the cokernel of the relative evaluation with $R^1p_*E'(-x)$. Its zeroth Fitting ideal is generated by the $2$-by-$2$ minors of the map from the rank-three bundle $p_*E'$ to the rank-two evaluation bundle. Theorem~\ref{thm:relative-sextic-blowup} identifies this ideal with the ideal of the companion section. Over the common smooth parabolic and unflagged spectral locus the exceptional pencil is thus the projective space of Higgs forms satisfying one point condition.
\end{proof}

At the uniformizing representation, Franc and the author write the rank-two inclusion Higgs field in an automorphic frame as a nilpotent matrix with a single constant arrow \cite[Examples~4.4 and~4.12]{FrancRayan}. The companion at $q=0$ has the same single-arrow form for the cone-point uniformization. On the modular orbifold of $\mathrm{PSL}_2(\mathbb Z)$ the same line-chain method yields the three-term inequality $m_k\leq m_{k-2}+m_{k+2}$ for the splitting multiplicities of a maximally decomposed stable variation of Hodge structure \cite[Theorem~5.1]{FrancRayan}. That argument uses the scalar modular forms of the modular group, including the vanishing in weight two. For the torsion-free group $\Gamma_D$, one instead has $\dim M_2(\Gamma_D)=n-1$, and \eqref{eq:betti-higgs-forms} gives the dimensions for the chosen punctured sphere.

\subsection{Topological recursion and variation of the Picard fibres}\label{sec:betti-recursion}

Choosing the punctures gives the additional datum used by Mahadeo and the author in twisted topological recursion \cite{MahadeoRayan}. The inclusion $K_X\hookrightarrow T=K_X(D)$ is multiplication by a section $s$ of $T\otimes K_X^{-1}$ with zero divisor $D$. Their \emph{effective Hitchin base} and its image under multiplication by $s$ are
\[
 \bigoplus_{j=1}^r H^0(X,K_X\otimes T^{j-1})
 \ \xrightarrow{\ \cdot s\ }\ V_D
       =\bigoplus_{j=1}^r S_{2j}(\Gamma_D)\ \subset B_{r,t}.
\]
Thus the cusp forms in Section~\ref{sec:betti-higgs-forms} give, for every $n\geq3$, the effective deformation directions in \cite[\S4.3]{MahadeoRayan}. Prescribing nonzero boundary coefficients fixes an affine translate of this vector space.

Let $S$ be a smooth integral spectral curve, and put $g=g_{r,t}>0$. Near its parameter in the fixed-residue base, mark a symplectic basis $(A_i,B_i)_{i=1}^g$ of the homology of the spectral curves. Choose representatives avoiding the ramification points and the poles of the tautological meromorphic one-form $\Theta$. One obtains $\Theta$ by viewing the spectral coordinate as an eigenvalue in $K_X(D)$ and pulling the differential back to $S$. Put $Z_i=\oint_{A_i}\Theta$ and $W_i=\oint_{B_i}\Theta$. Changing a cycle lift by a loop around a pole changes its period by a constant fixed by the residue data. Indeed, at a point of ramification index $m$ above a puncture with residue eigenvalue $\lambda$, the residue of $\Theta$ is $m\lambda$.

\begin{proposition}[Periods on a fixed-residue base]\label{prop:betti-periods}
The derivative of $\Theta$ along $B(\lambda)$, taken at fixed base coordinate away from ramification, identifies $V_D$ with $H^0(S,K_S)$. The $Z_i$ are local coordinates. For the holomorphic differentials $\omega_j$ normalized by $\oint_{A_i}\omega_j=\delta_{ij}$, one has
\[
     \frac{\partial W_i}{\partial Z_j}=\oint_{B_i}\omega_j=\tau_{ij}.
\]
In particular $\mathbb C^g/(\mathbb Z^g+\tau\mathbb Z^g)$ is the Jacobian acting on the smooth Hitchin fibre.
\end{proposition}

\begin{proof}
Choose an affine coordinate $z$ with infinity away from $D$ and the branch values, and put $P(z)=\prod_i(z-z_i)$ as in \eqref{eq:punctured-polynomial}. In the frame $dz/P(z)$ write the spectral equation as $F(z,y)=y^r+\sum_{j=1}^r a_j(z)y^{r-j}=0$. Then $\Theta=y\,dz/P$. A tangent vector has $\dot a_j=P h_j$ with the degree bounds of \eqref{eq:residue-base}. Implicit differentiation gives
\begin{equation}\label{eq:effective-differential}
   \dot\Theta=-\frac{\sum_j h_j(z)y^{r-j}}{F_y(z,y)}\,dz .
\end{equation}
The fixed residue values cancel the possible poles above $D$. At any ramification point, including one above $D$, smoothness gives $F_z\ne0$ and $dz/F_y=-dy/F_z$. At infinity the same calculation in a holomorphic frame of $K_X(D)$ gives a regular differential. Equivalently, by adjunction $K_S=\pi^*(K_X\otimes T^{r-1})$, and the polynomial in the numerator represents the corresponding section in the spectral basis. An identically zero numerator on $S$ is zero over $\mathbb C(z)$, since $F$ is irreducible and the numerator has degree less than $r$ in $y$. Both spaces have dimension $g$, proving the isomorphism. Integration along the locally transported cycles gives the derivatives of the periods. The $A$-period map on holomorphic differentials is invertible by the bilinear relations. Differentiating in its normalized coordinates gives the asserted matrix. See also \cite[\S2]{BertolaKorotkin} for meromorphic period coordinates.
\end{proof}

For the recursion formula, now suppose that the ramification is simple and lies away from $D$. The initial data are the spectral differential $\Theta$ and the symmetric bidifferential with double pole of biresidue one on the diagonal and zero $A$-periods. The recursion takes residues at the simple ramification points, using the local exchange of sheets. Write $\mathcal W_{0,m}$ for its genus-zero, $m$-point differential in the normalization of \cite[\S4.6]{MahadeoRayan}. The first index labels the recursion. The spectral curve itself has genus $g$. For $m\geq3$, the period identity is
\begin{equation}\label{eq:effective-recursion}
 \partial_{Z_{i_1}}\cdots\partial_{Z_{i_{m-2}}}\tau_{i_{m-1}i_m}
 =
 \frac{(-1)^{m-2}}{(2\pi\mathrm i)^{m-1}}
 \oint_{B_{i_1}}\!\cdots\!\oint_{B_{i_m}}\mathcal W_{0,m}.
\end{equation}
Mahadeo and the author derive the twisted period identity for a compatible decoration \cite[Theorems~4.23 and~4.26, equation~(4.41)]{MahadeoRayan}. Their logarithmic bidifferential agrees with the ordinary normalized bidifferential away from the marked divisor, where the recursion residues and the chosen period cycles lie \cite[Definition~4.18]{MahadeoRayan}. For the present affine family one can obtain \eqref{eq:effective-recursion} directly. The functions $z$ and $Y=y/P(z)$ give meromorphic spectral data with $\Theta=Y\,dz$. At every ramification point $P$ is nonzero and $dY$ is nonzero, so these are regular local recursion data. The principal parts of $\Theta$ are fixed. The Eynard--Orantin variation formula in the filling fractions $Z_i/(2\pi\mathrm i)$ gives $\partial_{Z_i}\mathcal W_{0,k}=-(2\pi\mathrm i)^{-1}\oint_{B_i}\mathcal W_{0,k+1}$. The double $B$-period of the normalized bidifferential is $2\pi\mathrm i\,\tau_{ij}$ for separated cycle representatives. Iterating gives \eqref{eq:effective-recursion} \cite[\S5.3, equation~(5-24)]{EynardOrantin}. These Taylor coefficients describe how the complex structures of the Dolbeault Jacobians vary on the compact tori in Betti coordinates.

For a five-puncture example, take $D=\{-2,-1,0,1,2\}$ and $P(z)=z(z^2-1)(z^2-4)$. Consider the plane of sextics
\[
          y^2=-(z^6+1)+P(z)(u+vz),\qquad \Theta=y\,dz/P(z).
\]
The residues at $p\in D$ are the fixed pair $\pm\mathrm i\sqrt{p^6+1}/P'(p)$. At $u=v=0$ the six branch values are distinct and lie off $D$. On a smooth neighbourhood of this parameter the two cusp-form directions yield
\[
            \partial_u\Theta=\frac{dz}{2y},\qquad
            \partial_v\Theta=\frac{z\,dz}{2y}.
\]
These form a basis of holomorphic differentials in genus two. Their $A$-periods give the Jacobian matrix of the coordinate change $(u,v)\mapsto(Z_1,Z_2)$. In these period coordinates the triple $B$-periods of $\mathcal W_{0,3}$ determine the first derivatives of $\tau$.

In the strongly parabolic family $y^2=P(z)R(z)$, every puncture is a branch value. The separation hypothesis for the recursion with this decoration fails, but the variation of the period matrix can be calculated directly. Assume $n\geq4$ and choose infinity away from all the branch points. For $R$ squarefree of degree $n-4$ with zeros off $D$, write $\omega_i=f_i(z)\,dz/y$ for the normalized differentials. Multiplying $R$ by a scalar preserves the curve locally up to isomorphism. Let $e$ be one of its zeros, let $\widetilde e$ be the point above $e$, and take the coordinate $\xi^2=z-e$. Keeping the other roots fixed, the Rauch formula in the coordinate $\xi$ gives \cite[\S3.2, equation~(3.12) of the preprint]{Shramchenko}
\begin{equation}\label{eq:betti-rauch}
 \partial_e\tau_{ij}
       =\left.\pi\mathrm i\,\frac{\omega_i}{d\xi}
                           \frac{\omega_j}{d\xi}\right|_{\widetilde e}
       =\frac{4\pi\mathrm i\,f_i(e)f_j(e)}{(PR)'(e)}.
\end{equation}
The polynomials $f_i$ span all polynomials of degree at most $g-1=n-4$. The evaluation functionals at the $n-4$ distinct moving roots are linearly independent by interpolation. The corresponding rank-one symmetric matrices in \eqref{eq:betti-rauch} are therefore linearly independent. Thus the period map has rank $n-4$ on this smooth locus. For four punctures it is locally constant. For five punctures only the sixth branch point varies, and the derivative in that direction has rank one. Rescaling the spectral equation can still act on the homology marking, as the monodromy calculation in Section~\ref{sec:betti-examples} shows.

\section{Polystable pairs and noncoprime degree}\label{sec:noncoprime}

We return to the unweighted moduli space with $t\geq1$ and allow arbitrary degree. Strictly semistable pairs occur precisely when $r$ and $d$ have a common divisor greater than one. Their stable factors determine the local quotient singularities and allow the dimension estimate for the nilpotent cone to extend to the entire coarse space. A closed point of $\mathcal M_t(r,d)$ has a polystable
representative
\[
 P=\bigoplus_{i=1}^{s} P_i\otimes V_i,\qquad
 r_i=\operatorname{rk}P_i,\qquad m_i=\dim V_i,\qquad
 \sum_i m_i r_i=r.
\]
Here the $P_i$ are pairwise nonisomorphic stable pairs of slope $d/r$.
The integers $m_i$ are the Jordan--H\"older multiplicities. The
groups of changes of basis in the $V_i$ account for the local
singularities of the coarse space.

\begin{proposition}[Local quiver]\label{prop:local-quiver}
Set
\[
 G_P=\prod_i\operatorname{GL}(V_i),\qquad
 R_P=\bigoplus_{i,j}
 \operatorname{Hom}(V_i,V_j)^{\oplus(t r_i r_j+\delta_{ij})}.
\]
Here $G_P$ acts by change of basis at each vertex. The coarse space
near $[P]$ and $R_P/\!/G_P$ near the origin have a common pointed
\'etale neighbourhood. The coarse space is normal
and Cohen--Macaulay of dimension $t r^2+1$.
\end{proposition}

\begin{proof}
For pairs $P_i=(E_i,\Phi_i)$ and $P_j=(E_j,\Phi_j)$ the complex
computing morphisms, extensions, and obstructions is
\[
 \mathcal H om(E_i,E_j)
 \xrightarrow{\ u\mapsto\Phi_j u-(u\otimes1)\Phi_i\ }
 \mathcal H om(E_i,E_j)(t).
\]
We use $\operatorname{Ext}^a(P_i,P_j)$ for its hypercohomology.
By Serre duality the degree-two group is dual to the space of morphisms
of pairs $P_j\to P_i(-t-2)$. A nonzero morphism between semistable
pairs forces the slope of the source to be at most that of the target,
by applying the slope inequalities to its image and saturation.
Consequently the degree-two group vanishes for any two semistable pairs
of the same slope. For stable factors Schur's lemma gives
$\dim\operatorname{Hom}(P_i,P_j)=\delta_{ij}$. The Euler characteristic
of the displayed complex is $-t r_i r_j$, proving the arrow count.
The vanishing of $\operatorname{Ext}^2(P,P)$ makes $P$ a smooth point
of the semistable moduli stack. Polystability makes it a closed point
with reductive stabilizer $G_P$. Its tangent representation is
$\operatorname{Ext}^1(P,P)$, which decomposes as
$\bigoplus_{i,j}\operatorname{Ext}^1(P_i,P_j)\otimes
\operatorname{Hom}(V_i,V_j)$. The stack has affine diagonal and
the GIT quotient is its good moduli space. The smooth slice theorem
and Luna's fundamental lemma
\cite[Theorem~1.2 and Proposition~4.13]{AHR} therefore give the
common \'etale neighbourhood of the two good moduli spaces. See also
the local description for twisted Higgs bundles in
\cite[\S2.3]{PTLocal}.

The invariant ring is an integrally closed domain, since the polynomial
ring is integrally closed. It is Cohen--Macaulay by the
Hochster--Roberts theorem \cite{HR}. Both properties pass to the
coarse space by the \'etale model. Its irreducible stable locus is
dense by Proposition~\ref{prop:global-splitting-codimension}, giving
the stated dimension.
\end{proof}

For example, the point represented by $r$ copies of one rank-one pair
has local model $(\operatorname{Mat}_r)^{t+1}/\!/\operatorname{GL}_r$.
Two distinct rank-one factors of multiplicity one give, up to an affine
factor of dimension $2(t+1)$, the cone of $t$-by-$t$ matrices of rank
at most one. In fact the two off-diagonal arrow spaces have opposing
weights for the effective one-dimensional torus. The products $x_i y_j$
generate their invariants and parametrize the rank-one cone. Its
vertex is singular for $t\geq2$.

\subsection{Flatness in every degree}\label{subsec:flat}
\begin{theorem}\label{thm:all-degree-flat}
For $t\geq1$ and arbitrary $r,d$, the Hitchin map on the semistable
coarse space is projective, surjective, and flat with geometrically
connected fibres. Every geometric fibre is
Cohen--Macaulay of pure dimension
\[
 g_{r,t}=1-r+t\binom r2 .
\]
The total space is irreducible. The same assertions hold for its
trace-free version over the trace-free base.
\end{theorem}

\begin{proof}
By the stable-locus application of Maulik--Shen's dimension estimate
in the proof of Theorem~\ref{thm:global-flatness}, stable nilpotent
pairs of rank $n$ and any degree form a coarse locus of dimension at most
$g_{n,t}$. Now a nilpotent polystable representative splits
as stable nilpotent factors, since their monic characteristic polynomials
multiply to a power of the spectral variable. For an ordered list of
ranks $n_1,\ldots,n_\ell$ with sum $r$, the common slope prescribes
the degrees $n_jd/r$, which must be integers. Direct sum induces a
morphism from the product of the corresponding stable nilpotent loci to
the nilpotent cone in the coarse moduli space. Indeed, form the direct sum on the product of the stable
stacks and compose with the good moduli morphism. This map to a scheme
descends through the product of the scalar gerbes. There are finitely
many lists, and their images contain
every closed point of the cone. Allowing repeated factors in this
product only increases the bound on its dimension. Since
\[
 g_{r,t}-\sum_j g_{n_j,t}
 =t\sum_{i<j} n_i n_j-(\ell-1)\ \geq 0,
\]
the nilpotent cone in the coarse moduli space has dimension at most $g_{r,t}$.

Theorem~\ref{thm:global-surface} gives projectivity, so fibre dimensions are upper semicontinuous. The scaling action on fields
induces strictly positive weights on the base coordinates, so that
zero is in the closure of every scaling orbit. All fibres have the
same upper bound. Conversely the base is smooth affine of dimension
$b=r+t\binom{r+1}{2}$. Each closed fibre is cut out by $b$ functions
in a space with local dimension $t r^2+1$ at every closed point.
The dimension theorem gives the lower bound $t r^2+1-b=g_{r,t}$
for every component of every nonempty closed fibre. Miracle flatness
in the Cohen--Macaulay local rings now applies \cite[Tag 00R4]{Stacks}.
Flatness at closed points suffices because the flat locus is open.
The regular parameters of the smooth base pull back to regular
sequences, giving Cohen--Macaulay fibres. The same dimension formula
holds geometrically by flatness and base change.

The source is irreducible by Proposition~\ref{prop:global-splitting-codimension}
and normal by Proposition~\ref{prop:local-quiver}. For any degree the
image contains the nonempty open locus of smooth integral spectral curves,
over which the geometric fibres are Picard varieties. Properness then
gives surjectivity.
As in Theorem~\ref{thm:global-flatness}, the Stein factor is finite
birational over the normal base and hence is the base itself. Stein
factorization gives geometrically connected fibres. The product
decomposition \eqref{eq:global-trace-split}, together with the change of
spectral coordinate on the base, gives the trace-free assertions.
\end{proof}

\subsection{The smoothness exception}\label{subsec:smooth-exception}
\begin{corollary}\label{cor:smooth-criterion}
For $t\geq1$ and $(r,t)\ne(2,1)$ the smooth locus of $\mathcal M_t(r,d)$
is precisely the stable locus. In particular $\mathcal M_t(r,d)$ is smooth if and only if
$\gcd(r,d)=1$ or $(r,t)=(2,1)$. The same criterion holds with zero
trace. When $r=2$, $t=1$, and $d$ is arbitrary, the full Hitchin map is an
isomorphism onto $\mathbb A^5$, and its trace-free restriction is an
isomorphism onto $\mathbb A^3$.
\end{corollary}

\begin{proof}
Coprimality gives stability. Consider a strictly polystable object with
$\ell\geq2$ stable factors of ranks $n_1,\ldots,n_\ell$ counted with
multiplicity. We first treat pairwise nonisomorphic factors, so the
multiplicity spaces are one-dimensional. Put $k_{ij}=t n_i n_j$.
In the slice the loops contribute trivial coordinates. The remaining
arrows form a complete directed graph, with $k_{ij}$ arrows in each
direction for every pair of distinct vertices. The effective torus
has dimension $\ell-1$. The open set where all arrow coordinates are
nonzero has closed orbits and trivial effective stabilizer. Indeed,
the products along two-cycles force all coordinates to stay nonzero in
an orbit closure, and a subtorus orbit in a torus is closed. Thus the
off-diagonal quotient has dimension $2\sum_{i<j}k_{ij}-(\ell-1)$.

A monomial is torus invariant precisely when its incoming and outgoing
arrow multiplicities have equal sum at each vertex. Following occupied
arrows produces a directed cycle. Removing its arrows and iterating
decomposes the monomial into cycle monomials. A simple directed cycle
has no proper nonempty balanced subcollection, so its monomial is
indecomposable. Distinct such monomials give independent classes modulo
the square of the homogeneous maximal ideal. Two- and three-cycles alone
give the embedding-dimension bound
\[
 \sum_{i<j}k_{ij}^2
 +2\sum_{i<j<k} k_{ij}k_{jk}k_{ki}.
\]
Subtract the quotient dimension. Since
$k_{ij}^2-2k_{ij}=(k_{ij}-1)^2-1$ and $k_{ij}\geq1$, the difference
is minimized when every $k_{ij}=1$. For $\ell\geq3$ this minimum is
$(\ell-1)(2\ell-3)(\ell-2)/6>0$. For $\ell=2$ the difference is
$(k_{12}-1)^2$, positive unless $t=n_1=n_2=1$. Thus every point
under consideration is singular except possibly in rank two at twist one.

For repeated stable factors, vary the field on each copy by
$\Phi_i+\epsilon\lambda_i\operatorname{id}$, with $\epsilon\in\mathbb A^1$
and $\lambda_i$ distinct scalar sections of $\mathcal O(t)$.
Choose the sections so that factors of the same rank have distinct
traces for general $\epsilon$. The general direct sum has pairwise
nonisomorphic stable factors; at $\epsilon=0$ it specializes to the
given point. Closedness of the singular locus proves the assertion for
repetitions as well. If $h=\gcd(r,d)>1$, strictly polystable points exist:
take $h$ copies of a stable pair of rank $r/h$ and degree $d/h$, obtained
by pushforward from a smooth integral spectral curve. The exceptional
case above forces $r=2$, $t=1$, and even $d$.

For $r=2$ and $t=1$ the spectral genus is zero. By
Theorem~\ref{thm:all-degree-flat} the map is projective, flat,
and quasi-finite, hence finite locally free. Its geometric generic
fibre is the Picard variety of a smooth genus-zero curve, a reduced
point. The finite algebra therefore has rank one over the connected
base. Its unit generates every fibre, hence gives an isomorphism from
the structure sheaf to the finite algebra. This proves the Hitchin
isomorphism in every degree, and its trace-free version follows by
base change. For the singularity criterion in all other ranks and twists,
the product decomposition \eqref{eq:global-trace-split} on coarse spaces
identifies smoothness of the full moduli space at a point with smoothness
of its trace-free factor.

In even degree one can also see the isomorphism in matrix coordinates.
Tensor the bundle down to degree zero. A nontrivial
splitting has form $\mathcal O(-a)\oplus\mathcal O(a)$ with $a\geq1$,
and the entry taking the positive summand to the negative summand
belongs to $H^0(\mathcal O(1-2a))=0$. Hence every semistable pair has
trivial underlying bundle, and every linear pencil on that bundle is
semistable. The quotient is that of $\Phi=xA+yB$ by simultaneous
conjugation. One may use the classical two-by-two invariant theorem
\cite{Sibirskii,Procesi}. Its generators recover the Hitchin map explicitly.
Set $X=A-\tfrac12\operatorname{tr}(A)I$ and
$Y=B-\tfrac12\operatorname{tr}(B)I$. Write
$u=\tfrac12\operatorname{tr}(X^2)$,
$v=\operatorname{tr}(XY)$, and $w=\tfrac12\operatorname{tr}(Y^2)$.
The identities $X^2=uI$, $Y^2=wI$, and $YX=vI-XY$ reduce any word
in $X,Y$ to a linear combination of $I$, $X$, $Y$, and $XY$ over $\mathbb C[u,v,w]$.
The trace-word theorem therefore gives the five generators
$\operatorname{tr}(A)$, $\operatorname{tr}(B)$, $u$, $v$, and $w$. They are algebraically
independent. For $s^2=u\ne0$, take $X=\operatorname{diag}(s,-s)$ and
$Y=\left(\begin{smallmatrix}p&1\\w-p^2&-p\end{smallmatrix}\right)$
with $p=v/(2s)$ and prescribe both scalar parts freely. These five
coordinates are equivalent by a polynomial change of variables to the
two coefficients of $\operatorname{tr}\Phi$ and the three of
\[
 \det\Phi=\tfrac14(\operatorname{tr}\Phi)^2-(u x^2+vxy+w y^2).
\]
They identify the Hitchin map with the claimed isomorphism.
\end{proof}

\section*{Acknowledgements}
The author acknowledges partial support from the Natural Sciences and Engineering Research Council of Canada (NSERC) through a Discovery Grant.
The author thanks Eloise Hamilton for a number of discussions during 2018--2023 that influenced the perspectives and methods in this work.

\end{document}